\documentclass[11pt]{article}

\usepackage[T1]{fontenc}
\usepackage{lmodern}
\usepackage[utf8]{inputenc}
\usepackage{amsmath,amssymb,amsthm,mathtools,mathrsfs}
\usepackage{aliascnt}
\usepackage[margin=1in]{geometry}
\usepackage{microtype}
\usepackage{needspace}
\usepackage{float}
\usepackage{enumitem}
\usepackage{booktabs,tabularx}
\usepackage{xcolor}
\definecolor{figaccent}{HTML}{8B3428}
\definecolor{figprimary}{HTML}{2F5E6D}
\definecolor{figink}{HTML}{181614}
\definecolor{figmuted}{HTML}{6C655D}
\definecolor{figrule}{HTML}{D5CFC7}
\usepackage{tikz}
\usetikzlibrary{decorations.markings,decorations.pathreplacing}
\usepackage{tikz-cd}
\usepackage{subcaption}
\usepackage[
  colorlinks=true,
  linkcolor=blue!55!black,
  citecolor=blue!55!black,
  urlcolor=blue!55!black,
  pdftitle={The First Plateau for the Vietoris--Rips Coindex of Spheres},
  pdfauthor={Sunhyuk Lim, Facundo M\'emoli, Qingsong Wang}
]{hyperref}
\usepackage[nameinlink,capitalise]{cleveref}

\newtheorem{theorem}{Theorem}[section]
\newaliascnt{lemma}{theorem}
\newtheorem{lemma}[lemma]{Lemma}
\aliascntresetthe{lemma}
\newaliascnt{proposition}{theorem}
\newtheorem{proposition}[proposition]{Proposition}
\aliascntresetthe{proposition}
\newaliascnt{corollary}{theorem}
\newtheorem{corollary}[corollary]{Corollary}
\aliascntresetthe{corollary}
\newaliascnt{remark}{theorem}
\newtheorem{remark}[remark]{Remark}
\aliascntresetthe{remark}
\newaliascnt{definition}{theorem}
\newtheorem{definition}[definition]{Definition}
\aliascntresetthe{definition}
\newaliascnt{example}{theorem}
\newtheorem{example}[example]{Example}
\aliascntresetthe{example}

\newtheorem*{maincorollary}{Main Corollary}

\newtheorem{introtheorem}{Main Theorem}

\newaliascnt{introcorollary}{introtheorem}

\aliascntresetthe{introcorollary}
\crefname{introtheorem}{theorem}{theorems}
\Crefname{introtheorem}{Theorem}{Theorems}
\crefname{introcorollary}{corollary}{corollaries}
\Crefname{introcorollary}{Corollary}{Corollaries}

\newcommand{\Sph}{\mathbb{S}}
\newcommand{\SO}{\mathrm{SO}}
\newcommand{\Spin}{\operatorname{Spin}}
\newcommand{\VRm}{\operatorname{VR}^{\mathrm{met}}}
\newcommand{\coind}{\operatorname{coind}}
\newcommand{\dgh}{d_{\mathrm{GH}}}
\newcommand{\id}{\operatorname{id}}
\newcommand{\Z}{\mathbb{Z}}
\newcommand{\R}{\mathbb{R}}
\newcommand{\Orth}{\mathrm{O}}

\newcommand{\rhoHR}{\rho_{\scriptscriptstyle\mathrm{HR}}}
\newcommand{\swh}{\operatorname{swh}}
\newcommand{\VR}{\operatorname{VR}}
\newcommand{\conn}{\operatorname{conn}}

\title{The First Plateau for the Vietoris--Rips Coindex of Spheres}
\author{%
  Sunhyuk Lim\thanks{Department of Mathematics, Sungkyunkwan University
  (SKKU), Suwon, Republic of Korea.\\ Email:
  \href{mailto:lsh3109@skku.edu}{\texttt{lsh3109@skku.edu}}.}
  \and
  Facundo M\'emoli\thanks{Department of Mathematics, Rutgers, The State
  University of New Jersey, Piscataway, NJ, USA.\\ Email:
  \href{mailto:facundo.memoli@gmail.com}{\texttt{facundo.memoli@gmail.com}}.}
  \and
  Qingsong Wang\thanks{Hal{\i}c{\i}o\u{g}lu Data Science Institute,
  University of California San Diego, La Jolla, CA, USA.\\ Email:
  \href{mailto:qiw072@ucsd.edu}{\texttt{qiw072@ucsd.edu}}.}}
\date{}

\ifdefined\pdfinfoomitdate\pdfinfoomitdate=1\fi
\ifdefined\pdftrailerid\pdftrailerid{}\fi
\ifdefined\pdfsuppressptexinfo\pdfsuppressptexinfo=15\fi
\hypersetup{pdfcreator={},pdfproducer={},pdfsubject={},pdfkeywords={}}

\begin{document}

\maketitle

\begin{abstract}
By the Borsuk--Ulam theorem, there is no continuous odd map
\(\Sph^n\to\Sph^m\) for \(n>m\), yet such maps appear once \(\Sph^m\) is
thickened.  The \emph{coindex} \(\coind(X)\) of a space \(X\) with an
involution is the supremum of \(k\) admitting a continuous odd map
\(\Sph^k\to X\).  For \(0\le m\le n\), the quantity \(c_{m,n}\) of
Adams et al.\ is the infimum of scales \(r\) at which the Vietoris--Rips
metric thickening \(\VRm(\Sph^m;r)\) has coindex at least \(n\); it is
bounded above by twice the Gromov--Hausdorff distance
\(\dgh(\Sph^m,\Sph^n)\).  For \(n>m\),
\(c_{m,n}\ge\zeta_m:=\arccos(-1/(m+1))\), the (spherical) diameter
of an inscribed regular \((m+1)\)-simplex. Equality was known for
\(n=m+1,m+2\).  We prove that, for every \(m\ge1\), \(c_{m,n}=\zeta_m\) if and only if
\(m<n\le q_m\), where \(q_m\) is the coindex of the join \(J_m=\Sph^m*F_m\)
and \(F_m\cong\SO(m+1)/A_{m+2}\) is the space of these simplices.
For some \(\varepsilon_m>0\) and every \(r\in[\zeta_m,\zeta_m+\varepsilon_m]\),
there are odd maps in both directions between \(J_m\) and \(\VRm(\Sph^m;r)\).
Thus the thickening has coindex \(q_m\) throughout this interval, and
\(c_{m,n}\ge\zeta_m+\varepsilon_m\) for all \(n>q_m\).
To bound \(q_m\), we show \(\coind(F_m)=R_m-1\), where \(R_m\) is the largest
value of the Hurwitz--Radon function on \(1,\dots,m+1\), and prove a mod-two
homological lower bound for coindex. For \(m\ge2\) we obtain
\(q_m-m\ge\max\{4,R_m\}\), where \(R_m=2\log_2(m+1)+O(1)\). Together
with upper bounds from Stiefel--Whitney height and a homological obstruction,
this yields \(q_1=3\), \(q_2=6\), \(q_3=7\), \(q_4=8\), and \(q_7=15\).
The join \(J_4\) has coindex \(8\) and height \(9\).  The
homological criterion also gives upper bounds for \(c_{m,n}\) from finite subsets and
answers a question of Daneshpajouh and Meunier on box complexes of
graphs.
\end{abstract}

\clearpage
\setcounter{tocdepth}{2}
\tableofcontents
\clearpage

\section{Introduction and main results}
\label{sec:introduction}

The Borsuk--Ulam theorem says that there is no continuous odd map
\(f:\Sph^n\to\Sph^m\) when \(n>m\); here \emph{odd} means
\(f(-x)=-f(x)\).  Such maps exist once the target sphere is thickened
enough.  Adams et al.\ introduced the infimal scale \(c_{m,n}\) for each pair of dimensions, defined with Vietoris--Rips complexes, and used these quantities to bound Gromov--Hausdorff distances between spheres from below \cite{adams2022gromov}.  Below the (spherical) diameter of a regular \((m+1)\)-simplex inscribed in \(\Sph^m\),
the Vietoris--Rips metric thickening of \(\Sph^m\) admits no odd map from a higher-dimensional sphere.
The first such maps appear at this scale. For \(m\ge1\), we identify the
largest such source dimension with the coindex of a join and compute it
explicitly for \(m=1,2,3,4,7\).

We work with the \emph{Vietoris--Rips metric thickening}
\(\VRm(\Sph^m;r)\) \cite{adamaszek2018metric}, which gives the same
thresholds as the complex (\Cref{sec:preliminaries}).  Its points are
the finitely supported probability measures on \(\Sph^m\) whose support
has geodesic diameter at most \(r\), and its metric is the
\(1\)-Wasserstein distance.  The sphere sits inside the thickening as
the point masses.  Moving every support point to its antipode extends
the antipodal map of \(\Sph^m\) to the thickening.

\begin{definition}[Adams et al.~{\cite[Definition~1.1 and Section~5]{adams2022gromov}}]
For \(0\leq m\leq n\), define
\begin{equation}
\label{eq:c-definition-intro}
 c_{m,n}
 :=
 \inf\bigl\{
 r\geq0:
 \text{there is a continuous odd map }
 \Sph^n\longrightarrow \VRm(\Sph^m;r)
 \bigr\}.
\end{equation}
\end{definition}
We refer to the quantities \(c_{m,n}\) as \emph{thresholds}.  With this definition, the Gromov--Hausdorff bound of Adams et al.\
reads \cite[Main Theorem]{adams2022gromov}
\[
 \tfrac12c_{m,n}\leq \dgh(\Sph^m,\Sph^n)
 \qquad(0\leq m\leq n).
\]

\begin{figure}[!b]
\centering
\begin{subfigure}[b]{0.49\textwidth}
\centering
\begin{tikzpicture}[x=0.5cm,y=0.6cm,font=\scriptsize,
  known/.style={circle,fill=figink,inner sep=1.4pt},
  ours/.style={circle,fill=figprimary,inner sep=1.4pt},
  later/.style={circle,draw=figmuted,fill=white,inner sep=1.2pt}]
 \fill[figaccent!10] (6.45,2.2) rectangle (11,2.9);
 \foreach \y in {2.2,2.9,4.2}
  \draw[figrule,dashed] (-0.5,\y) -- (11,\y);
 \node[anchor=east,figink] at (-0.55,0) {\(0\)};
 \node[anchor=east,figink] at (-0.55,2.2) {\(\zeta_m\)};
 \node[anchor=east,figink] at (-0.55,2.9) {\(\zeta_m+\varepsilon_m\)};
 \node[anchor=east,figink] at (-0.55,4.2) {\(\pi\)};
 \draw[->,figink] (-0.5,0) -- (11.3,0) node[right] {\(n\)};
 \draw[->,figink] (-0.5,0) -- (-0.5,4.7) node[above] {\(c_{m,n}\)};
 \foreach \x/\lab in {0/m,1.5/m+1,3.4/m+2,5.7/q_m,7.2/q_m+1}
  \draw[figink] (\x,0.08) -- (\x,-0.08) node[below] {\(\lab\)};
 \draw[figprimary,line width=1.1pt] (1.5,2.2) -- (5.7,2.2);
 \node[fill=white,inner sep=1pt,text=figprimary] at (4.55,2.2) {\(\cdots\)};
 \node[known] at (0,0) {};
 \node[known] at (1.5,2.2) {};
 \node[known] at (3.4,2.2) {};
 \node[ours] at (5.7,2.2) {};
 \node[figprimary] (qlabel) at (2.9,3.55)
  {\(q_m=\coind(\Sph^m*F_m)\)};
 \draw[->,figprimary] (qlabel.south east) -- (5.6,2.35);
 \draw[figmuted,decorate,decoration={brace,mirror,amplitude=4pt}]
  (1.5,1.85) -- (5.7,1.85) node[midway,below=5pt,figink] {width \(q_m-m\)};
 \node[later] at (7.2,3.15) {};
 \node[later] at (8.5,3.45) {};
 \node[figmuted] at (9.5,3.7) {\(\cdots\)};
 \node[later] at (10.5,4.0) {};
 \draw[<->,figaccent] (7.85,2.2) -- (7.85,2.9)
  node[midway,right] {\(\varepsilon_m\)};
\end{tikzpicture}
\subcaption{The thresholds in row \(m\)}
\label{fig:first-plateau-row-thresholds}
\end{subfigure}\hfill
\begin{subfigure}[b]{0.49\textwidth}
\centering
\begin{tikzpicture}[x=0.3cm,y=0.3cm,font=\scriptsize]
 \def\Wlow{{0,2,4,4,4,4,4,8}}
 \def\Whigh{{0,2,4,4,4,6,8,8}}
 \foreach \m in {1,...,7} {
  \pgfmathtruncatemacro{\a}{\m+1}
  \pgfmathtruncatemacro{\bl}{\m+\Wlow[\m]}
  \pgfmathtruncatemacro{\bh}{\m+\Whigh[\m]}
  \fill[figink!82] (\m,-\m) rectangle ++(1,-1);
  \foreach \n in {\a,...,\bl} \fill[figprimary!24] (\n,-\m) rectangle ++(1,-1);
  \ifnum\bh>\bl
   \pgfmathtruncatemacro{\bu}{\bl+1}
   \foreach \n in {\bu,...,\bh} {
    \fill[figprimary!9] (\n,-\m) rectangle ++(1,-1);
    \node[font=\tiny,text=figmuted] at (\n+0.5,-\m-0.5) {?};
   }
  \fi
  \foreach \n in {\m,...,18}
   \draw[figrule,line width=0.3pt] (\n,-\m) rectangle ++(1,-1);
 }
 \draw[figaccent,line width=1.2pt]
  (4,-1) -- (4,-2) -- (7,-2) -- (7,-3) -- (8,-3) -- (8,-4) -- (9,-4) -- (9,-5);
 \draw[figaccent,line width=1.2pt] (16,-7) -- (16,-8);
 \draw[figaccent,line width=1.0pt,densely dashed]
  (9,-5) -- (10,-5) -- (10,-6) -- (11,-6) -- (11,-7);
 \draw[figaccent,line width=1.0pt,densely dashed]
  (12,-5) -- (12,-6) -- (15,-6) -- (15,-7) -- (16,-7);
 \draw[->,figink] (1,0.8) -- (5,0.8) node[right] {\(n\)};
 \draw[->,figink] (0.2,-1) -- (0.2,-5) node[below] {\(m\)};
 \node[fill=white,inner sep=1.5pt,text=figink] at (14.6,-2.5)
  {\(c_{m,n}\ge\zeta_m+\varepsilon_m\)};
 \node[anchor=east,figink] at (6.9,-7.5) {row \(m\)};
 \draw[figmuted,decorate,decoration={brace,mirror,amplitude=4pt}]
  (8,-8.25) -- (16,-8.25)
  node[midway,below=5pt,align=center,figink]
  {width \(q_m-m\)\\ last index \(q_m=\coind(\Sph^m*F_m)\)};
\end{tikzpicture}
\subcaption{The matrix \((c_{m,n})_{1\le m\le n}\)}
\label{fig:first-plateau-row-matrix}
\end{subfigure}
\caption{The first plateau for \(m\ge1\), schematically.  (a)~For
\(n>m\), no threshold lies below the first critical scale
\(\zeta_m\), and Adams et al.\ showed that
\(c_{m,m+1}=c_{m,m+2}=\zeta_m\) (black).  By
\Cref{thm:geo-intro-cutoff}, the row stays at \(\zeta_m\) exactly for
\(m+1\le n\le q_m\), where \(q_m=\coind(\Sph^m*F_m)\) (teal), and
every later threshold is at least \(\zeta_m+\varepsilon_m\) (open
circles); no threshold lies in the shaded band.  (b)~The rows \(m=1,\dots,7\) in matrix form.  Each row starts with \(c_{m,m}=0\) (black), continues with the plateau \(c_{m,n}=\zeta_m\) (teal) up to the crimson boundary after column \(q_m\), and all entries to the right are at least \(\zeta_m+\varepsilon_m\).  The solid crimson boundary shows the exact cutoffs for \(m=1,2,3,4,7\); for the open rows \(m=5,6\), the undetermined entries between the proved lower and upper bounds are shaded lightly with ``?'' between dashed crimson bounds.
\Cref{thm:geo-intro-radon,thm:homological-coindex,thm:geo-intro-lowdim}
bound the width \(q_m-m\) for every \(m\ge1\) and determine it for
\(m=1,2,3,4,7\).}
\label{fig:first-plateau-row}
\end{figure}
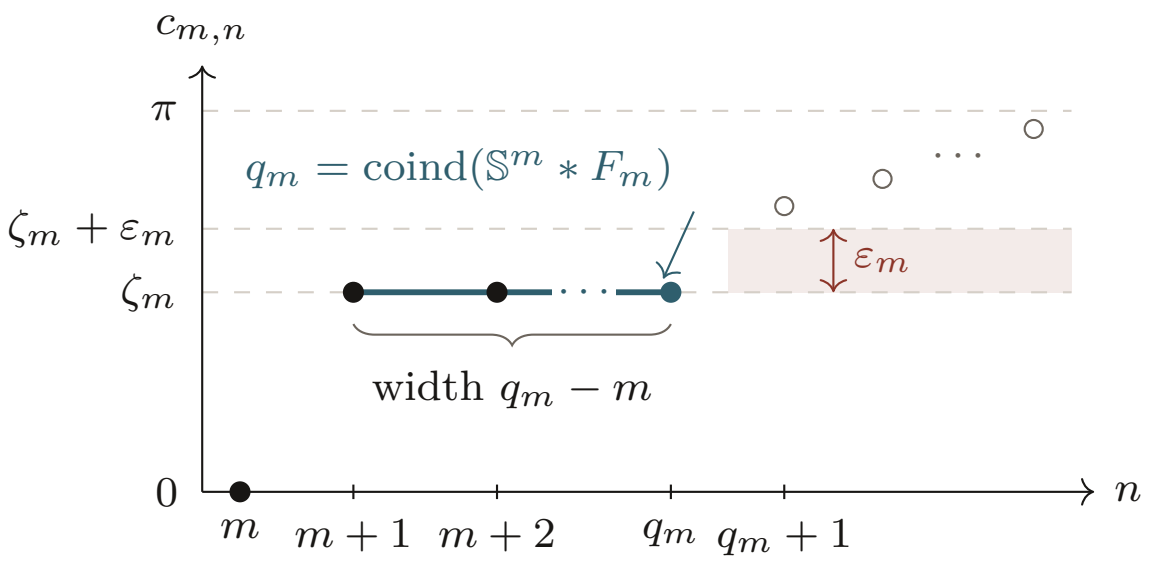
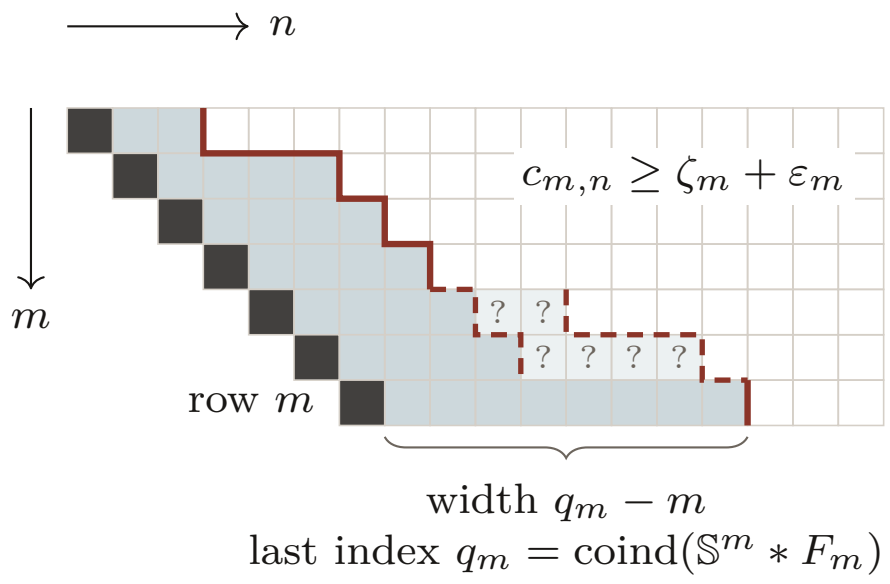

We fix the target dimension \(m\) and let the source dimension \(n\)
grow (\Cref{fig:first-plateau-row}).  The row \((c_{m,n})_{n\ge m}\)
starts at \(c_{m,m}=0\), because the identity of \(\Sph^m\) is odd.  It
is nondecreasing, because an odd map from \(\Sph^{n+1}\) restricts to an
odd map from its equator \(\Sph^n\) (\Cref{sec:preliminaries}).  For
\(m=0\), every later entry equals \(\pi\)
\cite[Section~5, opening paragraphs]{adams2022gromov}, so we assume
\(m\ge1\).  The row then jumps to the diameter
\begin{equation}
\label{eq:zeta-definition}
 \zeta_m:=\arccos\left(-\tfrac1{m+1}\right)
\end{equation}
of a regular \((m+1)\)-simplex inscribed in \(\Sph^m\).  Adams et al.\ proved that the
row stays at this value for at least two steps
\cite[Theorem~5.2]{adams2022gromov}:
\begin{equation}
\label{eq:low-codimension-c-values}
 c_{m,m+1}=c_{m,m+2}=\zeta_m.
\end{equation}

It is easy to see why the row cannot jump to a value below \(\zeta_m\).
An odd map \(\VRm(\Sph^m;r)\to\Sph^m\) would turn every odd map
\(\Sph^n\to\VRm(\Sph^m;r)\) into an odd map \(\Sph^n\to\Sph^m\), which
the Borsuk--Ulam theorem forbids for \(n>m\).  Normalizing the
barycenter \(\int x\,d\mu(x)\in\R^{m+1}\) of a measure \(\mu\) gives
such a map whenever no barycenter vanishes.  If \(r<\zeta_m\), the
origin lies outside the Euclidean convex hull of every support of diameter
at most \(r\) (\Cref{lem:simplex-critical-zero-locus}).
Hence \(c_{m,n}\ge\zeta_m\) for \(n>m\).  The argument stops at
\(\zeta_m\): the uniform measure on the vertices of an inscribed regular
\((m+1)\)-simplex has support diameter \(\zeta_m\) and barycenter zero.  By \Cref{lem:simplex-critical-zero-locus}, such uniform measures are the only measures of support diameter at most \(\zeta_m\) with barycenter zero.
These simplices form a space \(F_m\), with the involution that replaces
every vertex by its antipode.

We call the run of entries equal to \(\zeta_m\) the \emph{first
plateau} of row \(m\), and we ask how long it is.  The row is
nondecreasing, so the plateau consists of the entries with
\(m+1\le n\le q_m\), where the \emph{cutoff}
\[
 q_m:=\sup\{n\ge m+1:c_{m,n}=\zeta_m\}
\]
is its last index, finite by \Cref{thm:geo-intro-cutoff}; its \emph{width} is \(q_m-m\).

We answer this question with the \emph{coindex} of a space with an
involution: the supremum of the \(k\) for which it receives an odd map
from \(\Sph^k\).  In these terms, \(c_{m,n}\) is the infimum of the
scales at which the coindex of the thickening is at least \(n\).  Our
main results are the following.
\begin{itemize}[leftmargin=1.5em,itemsep=0.3em]
 \item \emph{Characterization}
 (\Cref{thm:geo-intro-cutoff}).  The cutoff \(q_m\) is finite and
 equals the coindex of the join \(\Sph^m*F_m\), the union of segments
 from points of \(\Sph^m\) to points of \(F_m\).  The plateau ends with
 a jump: there is \(\varepsilon_m>0\) with
 \(c_{m,n}\ge\zeta_m+\varepsilon_m\) for every \(n>q_m\).
 \item \emph{Lower bounds}
 (\Cref{thm:geo-intro-radon,thm:homological-coindex}).  For \(m\ge2\),
 \(q_m\ge m+\max\{4,R_m\}\), where \(R_m=2\log_2(m+1)+O(1)\) is the largest of the Hurwitz--Radon numbers of \(1,\dots,m+1\).  Hence \(q_m-m\to\infty\) as \(m\to\infty\): the plateau becomes
 arbitrarily long.
 \item \emph{A homological criterion}
 (\Cref{thm:homological-coindex}).  The bound \(q_m\ge m+4\) comes from
 a criterion that produces odd maps from spheres into simply connected spaces with the homotopy type of a finite CW complex whose mod-two homology vanishes in low degrees.  The criterion also gives upper bounds for the thresholds from
 finite point sets and answers a question of Daneshpajouh and Meunier
 on box complexes of graphs.
 \item \emph{Exact values} (\Cref{thm:geo-intro-lowdim}).  We determine
 \(q_1=3\), \(q_2=6\), \(q_3=7\), \(q_4=8\), and \(q_7=15\).  For
 \(m=4\), the cutoff is one less than the Stiefel--Whitney height of the
 join, a cohomological upper bound for its coindex.
\end{itemize}

\paragraph{A geometric characterization of the first plateau.}

To state \Cref{thm:geo-intro-cutoff}, we fix the language of spaces
with involutions.  A \emph{\(C_2\)-space} is a space with a continuous
involution \(x\mapsto\tau x\), where \(C_2=\{1,\tau\}\) is the group of
order two.  An \emph{odd map} between \(C_2\)-spaces is a continuous
map satisfying \(f(\tau x)=\tau f(x)\), that is, a \(C_2\)-equivariant
map.  On spheres and Euclidean spaces the involution is \(x\mapsto-x\).
The involution is \emph{free} if it has no fixed points.

Formally, for a \(C_2\)-space \(Z\),
\[
 \coind(Z):=
 \sup\{k\geq0:\text{there is an odd map }\Sph^k\to Z\},
\]
with the convention \(\coind(\varnothing)=-1\). The Borsuk--Ulam theorem gives \(\coind(\Sph^m)=m\).

A point of \(F_m\) is the unordered vertex set of an inscribed regular
\((m+1)\)-simplex, and we topologize \(F_m\) by the Hausdorff distance
between vertex sets.  Any two such simplices differ by a rotation, so
rotating a fixed simplex identifies
\[
 F_m\cong\SO(m+1)/A_{m+2},
\]
where the alternating group \(A_{m+2}\) acts as the rotations of the
fixed simplex that permute its vertices.  The involution of \(F_m\) is
free, because distinct vertices of a regular simplex are never
antipodal.  The join
\[
 J_m:=\Sph^m*F_m
\]
inherits a free involution from its two factors.

Adamaszek, Adams, and Frick proved
\cite[Theorem~5.4]{adamaszek2018metric} the (non-equivariant) homotopy
equivalence
\[
 \VRm(\Sph^m;\zeta_m)\simeq J_m,
\]
and the existence of an odd map \(\VRm(\Sph^m;\zeta_m)\to J_m\) is noted
in \cite[Section~2, after Equation~(2)]{adams2026quantifying}.
At \(r=\zeta_m\), this map gives
\(\coind(\VRm(\Sph^m;\zeta_m))\le\coind(J_m)\).  Because the thresholds
\(c_{m,n}\) are infima over scales, characterizing the first plateau
requires controlling the thickenings at scales just above \(\zeta_m\); in the following theorem we construct explicit odd maps
comparing \(\VRm(\Sph^m;r)\) with \(J_m\) across
\([\zeta_m,\zeta_m+\varepsilon_m]\).

\begin{introtheorem}[Geometric characterization of the first plateau]
\label{thm:geo-intro-cutoff}
For every \(m\geq1\), one can choose \(\varepsilon_m>0\), with
\(\zeta_m+\varepsilon_m<\pi\), and odd maps
\[
 J_m\xrightarrow{\ \Phi_m\ }\VRm(\Sph^m;\zeta_m)
 \hookrightarrow \VRm(\Sph^m;\zeta_m+\varepsilon_m)
 \xrightarrow{\ \Psi_m\ }J_m.
\]
Consequently \(q_m=\coind(J_m)<\infty\), and
\[
 \coind(\VRm(\Sph^m;r))=q_m
 \qquad(\zeta_m\leq r\leq\zeta_m+\varepsilon_m).
\]
For every \(n\geq q_m+1\),
\(c_{m,n}\geq\zeta_m+\varepsilon_m\).
\end{introtheorem}

The two maps in \Cref{thm:geo-intro-cutoff}, constructed in
\Cref{sec:geo-geometry}, match the two kinds of measures in the
barycenter argument: those with nonzero barycenter and the uniform vertex measures.  Specifically, \(\Phi_m:J_m\to\VRm(\Sph^m;\zeta_m)\)
sends the \(\Sph^m\)-end of the join to point masses and the
\(F_m\)-end to uniform vertex measures, connecting them through
measures of support diameter at most \(\zeta_m\).  In the opposite
direction, \(\Psi_m:\VRm(\Sph^m;\zeta_m+\varepsilon_m)\to J_m\) reads
the sphere coordinate from the barycenter and, when the barycenter is
small, recovers a nearby regular simplex from the third moment tensor
\(\int x^{\otimes3}\,d\mu(x)\) (the lowest moment that distinguishes
simplices), with the join parameter interpolating between the two.
Because neither map involves \(n\), a single \(\varepsilon_m>0\) works
for every source dimension.

\begin{example}[The case \(m=1\)]
\label{ex:circle-row}
For \(m=1\), the join \(J_1\) and the cutoff \(q_1\) can be computed by hand.  The space \(F_1\) consists of the equilateral
triangles inscribed in \(\Sph^1\).  Rotating a triangle by \(2\pi/3\)
permutes its vertices, so \(F_1\cong\SO(2)/A_3\) is a circle of rotation
angles modulo \(2\pi/3\).  Negating the vertices rotates a triangle by
\(\pi\equiv\pi/3\pmod{2\pi/3}\), half of this period, so the involution
on \(F_1\) is antipodal.  Hence
\[
 J_1=\Sph^1*F_1\cong\Sph^1*\Sph^1\cong\Sph^3
\]
with the antipodal involution, and
\(q_1=\coind(J_1)=\coind(\Sph^3)=3\) by \Cref{thm:geo-intro-cutoff}
and the Borsuk--Ulam theorem.  Thus \(c_{1,2}=c_{1,3}=\zeta_1=2\pi/3\)
and \(c_{1,n}\ge2\pi/3+\varepsilon_1\) for \(n\ge4\).  These values
agree with the \(m=1\) calculation of Adams et al., who also found
\(c_{1,4}=c_{1,5}=4\pi/5\) \cite[Theorem~5.1]{adams2022gromov}.
\end{example}

\paragraph{Lower bounds for the plateau width.}
By \Cref{thm:geo-intro-cutoff}, the plateau width is
\(\coind(J_m)-m\).  The simplest lower bound comes from \(F_m\): an odd
map \(\Sph^k\to F_m\), joined with the identity of \(\Sph^m\),
gives an odd map \(\Sph^{m+k+1}\to J_m\), so
\(q_m\ge m+1+\coind(F_m)\).

We compute \(\coind(F_m)\) exactly with the Hurwitz--Radon function
\(\rhoHR\bigl((2b+1)2^{4u+v}\bigr):=8u+2^v\), for integers \(b,u\ge0\)
and \(0\leq v\leq3\).  For each integer \(d\ge1\), J.~F.~Adams's theorem gives
\(\rhoHR(d)-1\) as the largest number of linearly independent vector fields on \(\Sph^{d-1}\)
\cite{adams1962vector}.  Set
\[
 R_m:=\rhoHR\!\left(2^{\lfloor\log_2(m+1)\rfloor}\right).
\]
Thus \(R_m\) is the largest value of \(\rhoHR(d)\) with \(d\le m+1\),
because \(\rhoHR(d)\) depends only on, and increases with, the power of
two dividing \(d\).

\begin{introtheorem}[Coindex of \(F_m\) and lower bound for the plateau width]
\label{thm:geo-intro-radon}
For every \(m\geq1\),
\[
 \coind(F_m)=R_m-1,\qquad
 q_m\geq m+R_m.
\]
In particular,
\[
 c_{m,m+\ell}=\zeta_m\qquad(1\leq\ell\leq R_m),
 \qquad
 R_m=2\log_2(m+1)+O(1).
\]
\end{introtheorem}

In \Cref{sec:geo-simplex-coindex} we construct odd maps
\(\Sph^{R_m-1}\to F_m\) from Hurwitz--Radon matrices and exclude an odd
map \(\Sph^{R_m}\to F_m\) with J.~F.~Adams's real \(K\)-theory
obstruction \cite{adams1962vector}.  Since \(R_m\to\infty\), for every fixed \(\ell\ge1\) we have \(c_{m,m+\ell}=\zeta_m\) for all sufficiently large \(m\), and \Cref{cor:all-fixed-gap-coefficients} gives \((m+1)(c_{m,m+\ell}-\pi/2)\to1\).

For \(m\ge3\), \(R_m\ge4\), so \(q_m\ge m+4\); for \(m=2\) the bound
gives only \(q_2\ge4\).  Mod-two homology improves this to
\(q_2\ge6\), through the following criterion.

Following \cite[Section~4.2]{daneshpajouh2025box}, we define the
\emph{homological connectivity} of \(X\) over \(\mathbb F_2=\Z/2\Z\) by
\[
 \conn_{\mathbb F_2}(X)
 :=\sup\{d\in\Z:\widetilde H_i(X;\mathbb F_2)=0
              \text{ for }-1\le i\le d\}.
\]

\begin{introtheorem}[A homological lower bound for the coindex]
\label{thm:homological-coindex}
Let \(X\) be a simply connected \(C_2\)-space whose underlying space has
the homotopy type of a finite CW complex, and let \(n\ge2\).  If
\[
 \widetilde H_i(X;\mathbb F_2)=0
 \qquad(0<i<n),
\]
then there is an odd map \(\Sph^n\to X\).  In particular,
\[
 \coind(X)\ge \conn_{\mathbb F_2}(X)+1.
\]
\end{introtheorem}

We say that a space has \emph{finite CW type} if it has the homotopy type of a finite CW complex, as in \Cref{thm:homological-coindex}.  We prove \Cref{thm:homological-coindex} in \Cref{sec:homological-bound} by extending odd maps over hemispheres, as in the classical bound
\(\coind(X)\ge k+1\) for \(k\)-connected \(X\)
\cite[Proposition~5.3.2(iv)]{matousek2003using}.  The homology
hypothesis forces each homotopy group \(\pi_j(X)\) (\(1<j<n\)) to be annihilated by some odd integer \(d_j\).  Precomposing an odd map \(\Sph^j\to X\) with an odd self-map of \(\Sph^j\) of degree \(d_j\) yields an odd map that is nullhomotopic as an ordinary map. It therefore extends over the upper hemisphere of \(\Sph^{j+1}\), and the involution extends it over the lower hemisphere.

To apply \Cref{thm:homological-coindex} to the join, we need the first
and second homology groups of \(F_m\).  The space \(F_m\) is connected, as a quotient of
\(\SO(m+1)\), and \(H_1(F_m;\mathbb F_2)=H_2(F_m;\mathbb F_2)=0\) for
\(m\ge2\) (\Cref{lem:frame-homology}).  The join has the homotopy type of
the \((m+1)\)-fold unreduced suspension \(\Sigma^{m+1}F_m\), so it is
simply connected and of finite CW type, and its reduced mod-two homology
vanishes in degrees \(0<i<m+4\).
\Cref{thm:geo-intro-cutoff,thm:homological-coindex} therefore give
\(q_m\ge m+4\) (\Cref{thm:rips-spheres}), which combines with
\Cref{thm:geo-intro-radon} to give
\[
 q_m\ge m+\max\{4,R_m\}\qquad(m\ge2).
\]
For \(m=2\), this answers a question of Adams et al.\
\cite[Remark~5.7]{adams2022gromov}.  They asked whether their lower
bound \(c_{2,7}\ge\arccos(-1/\sqrt5)\), obtained from the icosahedron,
also holds for \(c_{2,5}\) and \(c_{2,6}\); it does not, since both
equal \(\zeta_2=\arccos(-1/3)\).

\paragraph{Upper bounds and exact values.}

For a free \(C_2\)-space \(X\), let
\(\omega(X)\in H^1(X/C_2;\mathbb F_2)\) be the characteristic class
of the double cover \(X\to X/C_2\), that is, the first Stiefel--Whitney
class of its associated real line bundle \cite[Section~12]{milnor1974characteristic}.
For \(n\ge1\), an odd map \(\Sph^n\to X\) induces a
map \(\mathbb{RP}^n\to X/C_2\) that pulls \(\omega(X)\) back to the
generator of \(H^1(\mathbb{RP}^n;\mathbb F_2)\), whose \(n\)th power is
nonzero, so \(\omega(X)^n\ne0\).  Hence \(\coind(X)\) is at most the
\emph{Stiefel--Whitney height} \(\swh(X)\), the supremum of the
integers \(j\ge0\) with \(\omega(X)^j\ne0\)
\cite[Section~8.3.2]{kozlov2008combinatorial}.  By a classical formula
(\Cref{prop:joined-height}), joining with \(\Sph^m\) raises the height
by \(m+1\), so
\[
 q_m\le\swh(J_m)=m+1+\swh(F_m).
\]
In \Cref{sec:geo-height} we bound \(\swh(F_m)\) from above in terms of the binary expansion of \(m+2\), and in dimension four we rule out an odd map \(\Sph^9\to J_4\) by combining \(\omega(J_4)^{10}=0\) with the vanishing of \(H_9(J_4;\mathbb Z_{(2)})\) via the Gysin sequence.
With the lower bounds, this gives the following values.

\begin{introtheorem}[Exact cutoffs and a strict height--coindex gap]
\label{thm:geo-intro-lowdim}
The first plateau ends at
\[
 q_1=3,\qquad q_2=6,\qquad q_3=7,\qquad q_4=8,\qquad q_7=15.
\]
For \(m=4\), the coindex and Stiefel--Whitney height of the join differ:
\[
 \coind(J_4)=8<9=\swh(J_4).
\]
\end{introtheorem}

The proofs of the general upper bound on \(\swh(F_m)\) and the dimension-four calculations are given in \Cref{app:height-cutoff-proofs}.  The exact cutoffs \(q_m\) for the remaining dimensions, beginning with \(q_5\) and \(q_6\), remain open (\Cref{sec:open-questions}).

\paragraph{Further consequences of the homological criterion.}

Finite point sets bound the thresholds from above.
Let \(A\subset\Sph^m\) be finite and centrally symmetric (\(A=-A\)), and let \(0<r<\pi\).
The Vietoris--Rips complex of \(A\) at scale \(r\) triangulates the metric thickening \(\VRm(A;r)\), an invariant subspace of \(\VRm(\Sph^m;r)\).  If \(2\le m\le n\) and this complex is simply
connected with vanishing reduced mod-two homology in degrees
\(0<i<n\), then \Cref{thm:homological-coindex} gives an odd map from
\(\Sph^n\) into it, so \(c_{m,n}\le r\) (\Cref{cor:c-certificates}).

For a finite loopless graph \(G\), the box complex \(B_0(G)\) is a simplicial
complex on two copies of the vertex set of \(G\), with the free
involution exchanging the copies.  Daneshpajouh and Meunier asked
whether \(\coind(B_0(G))\) can be smaller than
\(\conn_{\mathbb F_2}(B_0(G))+1\)
\cite[Question~3]{daneshpajouh2025box}.  It cannot:

\begin{maincorollary}[Box complexes]
Every finite loopless graph \(G\) satisfies
\[
 \coind(B_0(G))\ge\conn_{\mathbb F_2}(B_0(G))+1.
\]
\end{maincorollary}

For every finite loopless graph \(G\) with an edge, \(B_0(G)\) is
\(C_2\)-equivariantly homotopy equivalent to the suspension of its
subcomplex \(B(G)\) \cite[Theorem~3.1]{daneshpajouh2025box}.
Csorba proved this equivalence for connected graphs
\cite[Lemmas~3.3 and~3.4]{csorba2007}.
When \(B(G)\) is connected, its suspension is simply connected and
\Cref{thm:homological-coindex} applies. For disconnected \(B(G)\),
the suspension has nonzero first mod-two homology and admits an odd map
from \(\Sph^1\) (\Cref{cor:suspensions-box}).  For the graph with no vertices, we use the
conventions \(\coind(\varnothing)=-1\) and
\(\conn_{\mathbb F_2}(\varnothing)=-2\).

\paragraph{Related work.}
Adams, Bush, and Frick applied metric thickenings of spheres to
quantitative Borsuk--Ulam theorems \cite{adams2020metric} and used
packings and coverings of real projective space to bound the thresholds
from both sides \cite[Theorems~2 and~3]{adams2024projective}; asymptotic
estimates for the thresholds and Gromov--Hausdorff bounds are studied in
\cite{LMW26}.

\paragraph{Acknowledgements.}
S.~Lim gratefully acknowledges support from the National Research
Foundation of Korea (NRF) through grants funded by the Korean government
(MSIT, RS-2025-23324186). F.~M\'emoli gratefully acknowledges support
from the National Science Foundation through grants CCF-2523653 and
DMS-2524362. During the preparation of this manuscript, the authors used
OpenAI's ChatGPT for exploratory calculations and editorial assistance.
The authors take full responsibility for the manuscript.

\section{Regular simplices and the first plateau}
\label{sec:geo-geometry}

In this section we prove \Cref{thm:geo-intro-cutoff}.  After recording
preliminaries (including the boundary case \(m=0\)) in
\Cref{sec:preliminaries}, we fix \(m\ge1\) and call
\(\zeta_m=\arccos(-1/(m+1))\) the \emph{critical scale}.
Adamaszek, Adams, and Frick proved that, up to ordinary homotopy,
\(\VRm(\Sph^m;r)\) is the sphere \(\Sph^m\) for \(r<\zeta_m\) and the
join \(J_m=\Sph^m*F_m\) for \(r=\zeta_m\)
\cite[Proposition~5.3 and Theorem~5.4]{adamaszek2018metric}.  To pin
down the infimal thresholds, we control the thickenings across an entire
interval \([\zeta_m,\zeta_m+\varepsilon_m]\) via the odd maps of
\Cref{thm:geo-intro-cutoff}.
\Cref{lem:critical-simplex-join-map} gives
\(\Phi_m\colon J_m\to\VRm(\Sph^m;\zeta_m)\), and
\Cref{prop:near-critical-reverse-map} gives
\(\Psi_m\colon\VRm(\Sph^m;\zeta_m+\varepsilon_m)\to J_m\).  Composing them
with odd maps from spheres determines the cutoff
(\Cref{thm:first-plateau-exact-cutoff}).  We begin with the thickenings
and with coordinates on \(F_m\).

\Needspace{8\baselineskip}
\subsection{Thickenings, involutions, and thresholds}
\label{sec:preliminaries}

\begin{definition}[Vietoris--Rips metric thickening~{\cite{adamaszek2018metric,adams2020metric}}]
\label{def:vr-metric-thickening}
Let \((X,d_X)\) be a metric space and let \(r\geq0\).  The \emph{Vietoris--Rips metric thickening} \(\VRm(X;r)\) is the set of finitely supported probability measures on \(X\) of the form
\[
 \mu=\sum_{i=0}^k t_i\delta_{x_i},
\]
for an integer \(k\geq0\), distinct points \(x_0,\dots,x_k\in X\), and weights \(t_0,\dots,t_k>0\) with \(\sum_{i=0}^k t_i=1\), whose support \(\operatorname{supp}\mu=\{x_0,\dots,x_k\}\) has diameter at most \(r\).  It is equipped with the \(1\)-Wasserstein metric \(W_1\): for \(\mu=\sum_{i=0}^k t_i\delta_{x_i}\) and \(\nu=\sum_{j=0}^\ell s_j\delta_{y_j}\) in \(\VRm(X;r)\),
\[
 W_1(\mu,\nu)
 :=\inf\left\{
   \sum_{i=0}^k\sum_{j=0}^\ell \pi_{ij}\,d_X(x_i,y_j)
   :
   \pi_{ij}\geq0,\quad
   \sum_{j=0}^\ell \pi_{ij}=t_i,\quad
   \sum_{i=0}^k \pi_{ij}=s_j
 \right\}.
\]
\end{definition}

An isometric involution \(x\mapsto\tau x\) of \(X\) preserves support
diameters, so it acts on \(\VRm(X;r)\) by pushforward:
\[
 \tau\mu:=\sum_{i=0}^k t_i\delta_{\tau x_i}.
\]

For \(m\geq1\), the sphere \(\Sph^m\) is the unit round sphere with its
geodesic metric
\[
 d_{\Sph^m}(x,x'):=\arccos(x\cdot x'),
 \qquad x,x'\in\Sph^m,
\]
and antipodal involution \(\tau x=-x\).  For the boundary values
\(c_{0,n}\) below, we model the zero-sphere as
\(\Sph^0=\{-\tfrac\pi2,\tfrac\pi2\}\), with its two points at distance
\(\pi\) and the same involution.  Every sphere then has diameter
\(\pi\), the distance between antipodal points.  The induced involution
on \(\VRm(\Sph^m;r)\) is free when \(r<\pi\): a fixed measure would have
antipodally invariant support, of diameter \(\pi\).  At \(r=\pi\),
fixed measures exist, and constant maps to them are odd, so
\(\coind(\VRm(\Sph^m;\pi))=\infty\).

The original definition of \(c_{m,n}\)
\cite[Definition~1.1]{adams2022gromov} uses the Vietoris--Rips complex
in place of the metric thickening.  For a metric space \((X,d_X)\), let
\(\VR(X;r)\) be the geometric realization of the abstract simplicial
complex whose simplices are the nonempty finite subsets of \(X\) of
diameter at most \(r\).  The realization and the metric thickening
have the same points, viewed as finitely supported probability measures.
Their topologies can differ. On spheres they give the same thresholds,
since for every \(r\ge0\) and every \(\varepsilon>0\), there are odd maps \(\VR(\Sph^m;r)\to\VRm(\Sph^m;r+\varepsilon)\) and \(\VRm(\Sph^m;r)\to\VR(\Sph^m;r+\varepsilon)\)
\cite[Section~5, opening paragraphs]{adams2022gromov}.
Thus the original definition is equivalent to
\eqref{eq:c-definition-intro}:
\begin{equation}
\label{eq:c-metric-equality}
 c_{m,n}
 =\inf\{r\geq0:\text{there is an odd map }
                   \Sph^n\to\VR(\Sph^m;r)\}.
\end{equation}

Two boundary cases follow directly from the definitions.  The map
\(x\mapsto\delta_x\) is an odd map \(\Sph^m\to\VRm(\Sph^m;0)\).
For \(\Sph^0\), the thickening remains a two-point space, which receives
no odd map from a connected sphere, until scale \(\pi\), when it
acquires an invariant measure.  These observations give the boundary
values
\[
 c_{m,m}=0\quad(m\geq0),
 \qquad
 c_{0,n}=\pi\quad(n\geq1).
\]

The thresholds are monotone in each index:
\begin{equation}
\label{eq:c-coordinate-monotonicities}
 c_{m,n}\leq c_{m,n+1},
 \qquad
 c_{m+1,n}\leq c_{m,n},
\end{equation}
whenever the displayed entries are defined.  The first follows by
restricting an odd map \(\Sph^{n+1}\to\VRm(\Sph^m;r)\) to the equator
\(\Sph^n\subset\Sph^{n+1}\).  The second follows by composing an odd map
\(\Sph^n\to\VRm(\Sph^m;r)\) with the odd inclusion
\(\VRm(\Sph^m;r)\hookrightarrow\VRm(\Sph^{m+1};r)\)
induced by the equatorial inclusion of spheres.

\subsection{\texorpdfstring{The space of inscribed regular \((m+1)\)-simplices in \(\Sph^m\) and its involution}{The space of inscribed regular (m+1)-simplices in the m-sphere and its involution}}
\label{app:first-regular-simplex-plateau}

We write every regular simplex as a rotation of one reference simplex.
This identifies \(F_m\) with \(\SO(m+1)/A_{m+2}\) and shows that its
involution is smooth.

To make permutations of the \(m+2\) vertices act linearly, put
\(\mathbf 1=(1,\ldots,1)\in\R^{m+2}\) and
\[
 H:=\mathbf 1^\perp
 =\left\{(x_1,\ldots,x_{m+2})\in\mathbb R^{m+2}:
          \sum_i x_i=0\right\}
 \cong\mathbb R^{m+1}.
\]
We fix a linear isometry \(\R^{m+1}\cong H\), which identifies
\(\Sph^m\) with the unit sphere \(\Sph(H)\).  We center and normalize the
standard coordinate vectors \(e_1,\ldots,e_{m+2}\):
\[
 v_i:=\sqrt{\frac{m+2}{m+1}}
 \left(e_i-\frac1{m+2}\mathbf 1\right),
 \qquad
 P_0:=\{v_1,\ldots,v_{m+2}\}\subset\Sph(H).
\]
Then \(P_0\) is a regular \((m+1)\)-simplex.

Write \(\sigma_m:S_{m+2}\to\Orth(H)\) for the action of the symmetric group \(S_{m+2}\) on \(H\) by coordinate permutations, and set
\(G_m=\sigma_m(A_{m+2})\).  The representation \(\sigma_m\) is the
reduced permutation representation: the complementary line
\(\R\mathbf 1\) is fixed, and \(\sigma_m(\pi)v_i=v_{\pi(i)}\).
In particular, \(\det\sigma_m(\pi)=\operatorname{sgn}(\pi)\).  An
orthogonal map of \(H\) that preserves \(P_0\) permutes its vertices,
which span \(H\), so it equals some \(\sigma_m(\pi)\).  Hence the
stabilizer of \(P_0\) in \(\SO(H)\) is exactly \(G_m\).

Every regular simplex is an orthogonal image \(gP_0\) of \(P_0\).  We
can take \(g\in\SO(H)\), because if \(g\in\Orth(H)\) reverses orientation, we can replace \(g\) by \(g\sigma_m(\pi)\in\SO(H)\) for an odd permutation \(\pi\in S_{m+2}\) without changing the image \(gP_0\).  This rotation is unique up to right multiplication by the
stabilizer \(G_m\).  Hence
\[
 F_m\cong\SO(H)/G_m
 \cong\SO(m+1)/A_{m+2}
\]
is a compact smooth homogeneous space.  The coset \([g]\)
represents the unordered vertex set \(gP_0\); this identification
agrees with the Hausdorff topology on vertex sets used in the
introduction.

We associate to each \(P\in F_m\) its uniform measure
\[
 \operatorname{emp}(P):=\frac1{m+2}\sum_{v\in P}\delta_v.
\]
Write
\[
 \operatorname{bar}(\mu):=\int_{\Sph^m}x\,d\mu(x)
 \in H
\]
for the Euclidean barycenter of a measure \(\mu\) on \(\Sph^m\).  The vertices of a regular
simplex satisfy
\begin{equation}
\label{eq:regular-simplex-frame-identities}
 \sum_{v\in P}v=0,
 \qquad
 \sum_{v\in P}v\otimes v=\frac{m+2}{m+1}I_H,
 \qquad
 \langle v,w\rangle=-\frac1{m+1}
 \quad(v,w\in P,\ v\ne w),
\end{equation}
where \(I_H\) is the identity on \(H\).  By the first and third
identities, \(\operatorname{emp}(P)\) has zero barycenter and support
diameter \(\zeta_m\): it lies exactly where normalization of the
barycenter first fails.

The antipodal action on measures sends
\(\operatorname{emp}(P)\) to \(\operatorname{emp}(-P)\), so the
corresponding involution on \(F_m\) is
\[
 \tau P=-P:=\{-v:v\in P\}.
\]
It is free: if \(P=-P\), then \(P\) contains an antipodal pair,
whereas distinct vertices have inner product \(-1/(m+1)>-1\).

In the quotient model, this involution is smooth.  Choose a vertex
permutation \(\pi\) with \(\operatorname{sgn}(\pi)=(-1)^{m+1}\), so that
\(h=-\sigma_m(\pi)\) lies in \(\SO(H)\).  Then \(hP_0=-P_0\), and \(h\)
normalizes \(G_m\) because \(A_{m+2}\) is normal in \(S_{m+2}\).  Thus
antipodal negation is the smooth map \([g]\mapsto[gh]\) on
\(\SO(H)/G_m\).  Hence \(F_m/C_2\) is a compact smooth manifold.

The two ends of the join now have concrete meanings:
\(x\in\Sph^m\) represents the point mass \(\delta_x\), and
\(P\in F_m\) represents \(\operatorname{emp}(P)\).
A join point \([x,P,t]\) is the equivalence class of \((x,P,t)\in\Sph^m\times F_m\times[0,1]\), where
\[
 (x,P,0)\sim(x,P',0),
 \qquad
 (x,P,1)\sim(x',P,1).
\]
Thus the \(F_m\)-coordinate is collapsed at \(t=0\), the sphere
coordinate is collapsed at \(t=1\), and we write
\([x,P,0]=x\) and \([x,P,1]=P\).
The diagonal involution negates both factors:
\[
 \tau[x,P,t]=[-x,-P,t].
\]
It is free because the involutions on both factors are free.

\subsection{Mapping the join to the thickening at the critical scale}
\label{sec:geo-forward}

We construct \(\Phi_m\) along affine paths from \(\delta_x\) to
\(\operatorname{emp}(P)\).  The direct path need not remain in
\(\VRm(\Sph^m;\zeta_m)\), because \(x\) can lie farther than \(\zeta_m\)
from some vertices of \(P\).  We therefore pass through a measure
\(\eta(x,P)\) supported on the vertices within distance \(\zeta_m\) of
\(x\):
\[
 \delta_x\longrightarrow\eta(x,P)
 \longrightarrow\operatorname{emp}(P).
\]
Each of the two paths keeps the support diameter at most \(\zeta_m\).

\begin{lemma}[An odd map from the join to the thickening at the critical scale]
\label{lem:critical-simplex-join-map}
There is an odd map
\[
 \Phi_m:\Sph^m*F_m\longrightarrow\VRm(\Sph^m;\zeta_m).
\]
On the two ends of the join,
\[
 \Phi_m(x)=\delta_x,
 \qquad
 \Phi_m(P)=\operatorname{emp}(P).
\]
\end{lemma}

\begin{proof}
A vertex may receive mass from \(x\) only when it lies
within distance \(\zeta_m\).  Since this condition is
\(\langle x,v\rangle\ge-1/(m+1)\), the positive part of
\(\langle x,v\rangle+1/(m+1)\) is a continuous weight that
vanishes at the distance bound.  Writing \(s_+=\max\{s,0\}\),
we define
\[
 \eta\colon\Sph^m\times F_m\longrightarrow\VRm(\Sph^m;\zeta_m)
\]
by normalizing these weights:
\[
 \eta(x,P):=
 \frac{\displaystyle\sum_{v\in P}
  \left(\langle x,v\rangle+\frac1{m+1}\right)_+\delta_v}
 {\displaystyle\sum_{v\in P}
  \left(\langle x,v\rangle+\frac1{m+1}\right)_+}.
\]
The denominator is positive, since
\[
 \sum_{v\in P}
 \left(\langle x,v\rangle+\frac1{m+1}\right)_+
 \geq
 \sum_{v\in P}
 \left(\langle x,v\rangle+\frac1{m+1}\right)
 =\frac{m+2}{m+1}.
\]
Here the last equality uses
\(\sum_{v\in P}v=0\) from
\eqref{eq:regular-simplex-frame-identities}.
To see that \(\eta\) is continuous, write \(P=gP_0\) with
\(g\in\SO(H)\).  The same formula then defines a map on
\(\Sph^m\times\SO(H)\); since the denominator is everywhere positive,
its weights and support points depend continuously on \((x,g)\), so
this map is continuous.  It is invariant under the right
action of \(G_m\), which only permutes the vertices, and therefore
descends to the continuous map
\(\eta:\Sph^m\times F_m\to\VRm(\Sph^m;\zeta_m)\).

By construction, every vertex in \(\operatorname{supp}\eta(x,P)\) lies
within distance \(\zeta_m\) of \(x\), and distinct vertices of \(P\)
are at distance \(\zeta_m\).  Hence
\(\{x\}\cup\operatorname{supp}\eta(x,P)\) has diameter at most
\(\zeta_m\); in particular, \(\eta\) takes values in
\(\VRm(\Sph^m;\zeta_m)\).

Parametrize the two affine paths by
\[
 \Phi_m[x,P,t]:=
 \begin{cases}
  (1-2t)\delta_x+2t\eta(x,P),
       &0\leq t\leq\tfrac12,\\[1mm]
  (2-2t)\eta(x,P)+(2t-1)\operatorname{emp}(P),
       &\tfrac12\leq t\leq1.
 \end{cases}
\]
At \(t=0\) the value is independent of \(P\) and at \(t=1\) it is
independent of \(x\), as the identifications of the join require, and
the two formulas agree at \(t=1/2\).
Thus the formula defines a continuous map on the join.  For
\(0\leq t\leq\tfrac12\), its support is contained in
\(\{x\}\cup\operatorname{supp}\eta(x,P)\); for
\(\tfrac12\leq t\leq1\), its support is contained in \(P\).
Both sets have diameter at most \(\zeta_m\), so the image lies in
\(\VRm(\Sph^m;\zeta_m)\).  Finally, the coefficients in the displayed
formula for \(\eta\) are unchanged when \((x,P)\) is replaced by
\((-x,-P)\), because \(\langle-x,-v\rangle=\langle x,v\rangle\), and
hence
\[
 \eta(-x,-P)=\tau\eta(x,P),
 \qquad \operatorname{emp}(-P)=\tau\operatorname{emp}(P),
\]
so \(\Phi_m\) is odd.
\end{proof}

\subsection{Mapping the thickening back to the join just above the critical scale}
\label{sec:geo-reverse}

We now construct the map
\(\Psi_m:\VRm(\Sph^m;\zeta_m+\varepsilon_m)\to J_m\) back to the join.  At a uniform vertex measure, the barycenter direction does not extend continuously.
Indeed, moving a little of the mass of \(\operatorname{emp}(P)\) to a
vertex \(v\) gives
\[
 \operatorname{bar}\bigl((1-s)\operatorname{emp}(P)+s\delta_v\bigr)
 =sv
 \qquad(v\in P,\ 0<s<1).
\]
As \(s\to0\), these measures tend to \(\operatorname{emp}(P)\), but their
barycenter direction is \(v\), which differs from vertex to vertex.
Accordingly, we design \(\Psi_m\) to send \(\operatorname{emp}(P)\) to
the \(F_m\)-end of the join, where the sphere coordinate is collapsed
and only the simplex is recorded.  We construct \(\Psi_m\) in
three steps: we identify the measures with zero barycenter at the
critical scale (\Cref{lem:simplex-critical-zero-locus}), recover a
simplex near them (\Cref{lem:cubic-moment-retraction}), and combine the
recovered simplex with the barycenter direction at scales slightly above
\(\zeta_m\) (\Cref{lem:join-near-zero-set,prop:near-critical-reverse-map}).

\paragraph{Measures with zero barycenter.}
The third step takes limits as the scale decreases to \(\zeta_m\), so we
work in the space \(\mathcal P(\Sph^m)\) of Borel probability measures
on \(\Sph^m\).  It is compact in the weak topology, which here agrees
with the \(1\)-Wasserstein topology, and it contains every thickening
\(\VRm(\Sph^m;r)\).  Let
\[
 \mathcal Z_m
 :=\left\{\mu\in\mathcal P(\Sph^m):
  \operatorname{diam}(\operatorname{supp}\mu)\leq\zeta_m,
  \ \operatorname{bar}(\mu)=0\right\}.
\]

\begin{lemma}[Classification of zero-barycenter measures up to the critical scale]
\label{lem:simplex-critical-zero-locus}
Let \(\mu\in\mathcal P(\Sph^m)\).
\begin{enumerate}[label=\textup{(\roman*)},leftmargin=2.4em,itemsep=0.2em]
 \item If
 \(\operatorname{diam}(\operatorname{supp}\mu)<\zeta_m\), then
 \(\operatorname{bar}(\mu)\neq0\).

 \item If
 \(\operatorname{diam}(\operatorname{supp}\mu)\leq\zeta_m\) and
 \(\operatorname{bar}(\mu)=0\), then there is a unique \(P\in F_m\)
 such that \(\mu=\operatorname{emp}(P)\).
\end{enumerate}
Consequently,
\[
 \mathcal Z_m=\{\operatorname{emp}(P):P\in F_m\}.
\]
Moreover,
\[
 \operatorname{emp}:F_m\longrightarrow\mathcal Z_m
\]
is an odd homeomorphism.
\end{lemma}

\begin{proof}
We show that a zero barycenter forces every pair of distinct points in
\(\operatorname{supp}\mu\) to attain the limiting inner product
\(-1/(m+1)\).  Put \(D=m+1\), and suppose that
\(\operatorname{bar}(\mu)=0\) and
\(\operatorname{diam}(\operatorname{supp}\mu)\leq\zeta_m\).
By the spherical distance formula, the diameter bound is equivalent to
\(\langle x,y\rangle\ge-1/D\) for all \(x,y\in\operatorname{supp}\mu\).
The second-moment matrix \(T_2(\mu)=\int xx^{\mathsf T}\,d\mu(x)\) is positive
semidefinite with trace one, so \(\operatorname{tr}(T_2(\mu)^2)\geq1/D\)
by the Cauchy--Schwarz inequality for its eigenvalues.
Since \(\operatorname{bar}(\mu)=0\),
\[
 \iint\langle x,y\rangle\,d\mu(x)d\mu(y)=0,
 \qquad
 \iint\langle x,y\rangle^2\,d\mu(x)d\mu(y)=\operatorname{tr}(T_2(\mu)^2).
\]
Hence
\[
 0\leq\iint\bigl(1-\langle x,y\rangle\bigr)
          \bigl(\langle x,y\rangle+1/D\bigr)\,d\mu(x)d\mu(y)
   =\frac1D-\operatorname{tr}(T_2(\mu)^2)\leq0.
\]
The integrand is continuous and nonnegative on
\(\operatorname{supp}\mu\times\operatorname{supp}\mu\), so its vanishing
integral forces it to vanish at every pair
\((x,y)\in\operatorname{supp}\mu\times\operatorname{supp}\mu\).
For distinct support points the factor \(1-\langle x,y\rangle\) is
positive, and hence their inner product is \(-1/D\).
For any \(x\in\operatorname{supp}\mu\), the zero-barycenter
identity therefore gives
\[
 0=\int\langle x,y\rangle\,d\mu(y)
   =\mu(\{x\})-\frac{1-\mu(\{x\})}{D},
 \qquad \mu(\{x\})=\frac1{D+1}.
\]
Since every support point has mass \(1/(D+1)\) and the
total mass is one, the support consists of exactly \(D+1=m+2\) points,
forming a regular simplex, and \(\mu\) is its uniform measure; the
simplex is unique because it is the support of \(\mu\).
Its diameter is \(\zeta_m\), so a zero barycenter is impossible below
that scale.  This proves~(i) and~(ii).
Finally, by~(ii), \(\operatorname{emp}\) is a continuous odd bijection
from the compact space \(F_m\) to the Hausdorff space \(\mathcal Z_m\),
and is therefore a homeomorphism.
\end{proof}

\noindent The regular simplex attains equality in Jung's bound for the
Euclidean circumradius in \(\R^{m+1}\) \cite[Theorem~1]{dekster1995jung}.
At scale \(\zeta_m\), the proof of \cite[Proposition~5.3]{adamaszek2018metric}
shows that a finitely supported measure with barycenter zero must be
supported on the vertices of an inscribed regular \((m+1)\)-simplex. Its
masses are the barycentric coordinates of the origin, so they are all
equal. \Cref{lem:simplex-critical-zero-locus} gives this characterization
for all Borel probability measures with support diameter at most \(\zeta_m\).

\paragraph{Recovering the vertices from directional third moments.}
To extend \(\operatorname{emp}^{-1}\) from \(\mathcal Z_m\) to nearby
measures, we need a function of the measure that varies continuously and
still determines the vertex set.  The first two moments,
\(\int x\,d\operatorname{emp}(P)=0\) and
\(\int x\otimes x\,d\operatorname{emp}(P)=I_H/(m+1)\), do not depend on
\(P\), by \eqref{eq:regular-simplex-frame-identities}.  We therefore
average the cubes of the projections of the vertices onto a direction
\(y\).  This average is largest exactly in the vertex directions
(\Cref{lem:cubic-simplex-recovery}), where one projection is \(1\) and
all the others are \(-1/(m+1)\).

\begin{lemma}[The vertex directions are the maximizers of the third moment]
\label{lem:cubic-simplex-recovery}
For every \(P\in F_m\), the third moment of its uniform vertex measure in direction \(y\) is
\[
 f_P(y):=\frac1{m+2}\sum_{v\in P}\langle y,v\rangle^3,
 \qquad y\in\Sph^m.
\]
The maximum of \(f_P\) is \(m/(m+1)^2\), and its maximizers are
precisely the vertices:
\[
 \operatorname*{argmax}_{y\in\Sph^m}f_P(y)=P.
\]
\end{lemma}

\begin{proof}
Fix \(y\in\Sph^m\), put \(a_v:=\langle y,v\rangle\) for \(v\in P\),
and set \(\beta:=1/(m+1)\).
The regular-simplex identities
\eqref{eq:regular-simplex-frame-identities} give
\[
 \sum_{v\in P}a_v=0,
 \qquad
 \sum_{v\in P}a_v^2
 =\left\langle
    \left(\sum_{v\in P}v\otimes v\right)y,y
  \right\rangle
 =\frac{m+2}{m+1}.
\]
At a vertex \(y\in P\), the inner products \(a_v\)
take only the values \(1\) and \(-\beta\).  To obtain an upper bound
with precisely these equality cases, use
\((1-a_v)(a_v+\beta)^2\ge0\), valid for \(a_v\in[-1,1]\).
After expansion and summation, the inequality becomes
\begin{align*}
 0
 &\leq\sum_{v\in P}(1-a_v)(a_v+\beta)^2\\
 &=-\sum_{v\in P}a_v^3
   +(1-2\beta)\sum_{v\in P}a_v^2
   +(2\beta-\beta^2)\sum_{v\in P}a_v
   +(m+2)\beta^2\\
 &=-\sum_{v\in P}a_v^3
   +\frac{m(m+2)}{(m+1)^2}.
\end{align*}
Therefore \(f_P(y)\leq m/(m+1)^2\).
Equality holds precisely when every nonnegative summand vanishes,
equivalently when every \(a_v\) belongs to
\(\{1,-1/(m+1)\}\).  The identity \(\sum_v a_v=0\) then forces
exactly one \(a_v\) to equal \(1\).  Since \(y\) and \(v\) are unit
vectors, \(\langle y,v\rangle=1\) implies \(y=v\).
Conversely, if \(y\in P\), the regular-simplex inner products give
equality.  Hence
\[
 \operatorname*{argmax}_{y\in\Sph^m}f_P(y)=P.
\]
\end{proof}

A measure near \(\operatorname{emp}(P)\) need not have the same third
moment tensor as any uniform vertex measure. The tensors of the uniform
vertex measures form a compact smooth submanifold, so a nearby tensor has a unique
nearest point on it, which depends continuously on the tensor.
\Cref{lem:cubic-simplex-recovery} recovers the simplex from that point.

\begin{lemma}[An odd neighborhood retraction onto \(\mathcal Z_m\)]
\label{lem:cubic-moment-retraction}
The set \(\mathcal Z_m\) has an invariant open neighborhood
\(U_m\) in \(\mathcal P(\Sph^m)\) and an odd retraction
\[
 r_m:U_m\longrightarrow\mathcal Z_m.
\]
\end{lemma}

\begin{proof}
For \(\mu\in\mathcal P(\Sph^m)\), define its third moment tensor by
\[
 T_3:\mathcal P(\Sph^m)\longrightarrow\operatorname{Sym}^3(H),
 \qquad
 T_3(\mu):=\int_{\Sph^m}x^{\otimes3}\,d\mu(x).
\]
Here \(\operatorname{Sym}^3(H)\) is the symmetric third tensor power,
equipped with the inner product induced by the Euclidean structure
of \(H\). The third moment in direction \(y\in\Sph^m\) is the scalar
\(\langle T_3(\mu),y^{\otimes3}\rangle
=\int_{\Sph^m}\langle y,x\rangle^3\,d\mu(x)\).
Each coordinate of \(T_3(\mu)\) is the integral of a
bounded continuous cubic monomial, so \(T_3\) is continuous.
It also commutes with orthogonal transformations; in particular,
\(T_3(\tau\mu)=-T_3(\mu)\).

On uniform vertex measures, write
\(M_{3,m}(P):=T_3(\operatorname{emp}(P))\).  Then
\[
 f_P(y)=\left\langle M_{3,m}(P),y^{\otimes3}\right\rangle,
\]
so \Cref{lem:cubic-simplex-recovery} implies that \(M_{3,m}\) is
injective: the tensor \(M_{3,m}(P)\) determines the cubic function \(f_P\), and \(f_P\) determines the vertex set \(P\).  Moreover, for \(g\in\Orth(H)\),
\begin{equation}
\label{eq:cubic-moment-equivariance}
 M_{3,m}(gP)=g^{\otimes3}M_{3,m}(P).
\end{equation}

To recover a simplex by nearest-point projection, we need the image
\(M_{3,m}(F_m)\) to be a smooth embedded submanifold.  Since every
regular simplex is \(gP_0\) for some \(g\in\SO(H)\),
Equation~\eqref{eq:cubic-moment-equivariance} identifies this image
as the \(\SO(H)\)-orbit of \(M_{3,m}(P_0)\).
By injectivity, an element of \(\SO(H)\) fixes \(M_{3,m}(P_0)\)
exactly when it preserves \(P_0\), so its stabilizer is \(G_m\), the
stabilizer of \(P_0\).
Thus the orbit map \(g\mapsto g^{\otimes3}M_{3,m}(P_0)\) descends to a smooth embedding \(M_{3,m}:F_m\cong\SO(H)/G_m\to\operatorname{Sym}^3(H)\), identifying \(F_m\) diffeomorphically with the compact embedded submanifold \(M_{3,m}(F_m)\subset\operatorname{Sym}^3(H)\)
\cite[Proposition~4.22 and Theorem~7.25]{lee2013smooth}.

By the tubular-neighborhood theorem and compactness, there is a \(\kappa>0\) such that every
tensor in
\[
 N_m:=\{T\in\operatorname{Sym}^3(H):
          \operatorname{dist}(T,M_{3,m}(F_m))<\kappa\}
\]
has a unique nearest point on the orbit.  The nearest-point map
\[
 p_m:N_m\longrightarrow M_{3,m}(F_m)
\]
is a continuous retraction
\cite[Theorem~6.24, Proposition~6.25, and Problem~6-5]{lee2013smooth}.
Negation acts isometrically on the tensor space and preserves the
orbit, because \(-P\in F_m\) and \(M_{3,m}(-P)=-M_{3,m}(P)\).  It
therefore preserves \(N_m\) and commutes with \(p_m\), by uniqueness of
the nearest point: \(p_m(-T)=-p_m(T)\).

To recover a uniform vertex measure, first take the
third moment tensor \(T_3(\mu)\), project it to the orbit \(M_{3,m}(F_m)\), and
then recover its vertex set.  Since \(T_3\) is continuous and odd and
maps \(\mathcal Z_m\) onto this orbit, the preimage
\(U_m:=T_3^{-1}(N_m)\) is an invariant open neighborhood of
\(\mathcal Z_m\), and the retraction is
\[
 r_m:=\operatorname{emp}\circ M_{3,m}^{-1}\circ p_m\circ T_3
 :U_m\longrightarrow\mathcal Z_m.
\]
The construction is summarized by
\[
\begin{tikzpicture}[baseline=(current bounding box.center),every node/.style={text=figink},every path/.style={draw=figink}]
 \node (U) at (0,1.35) {$U_m$};
 \node (N) at (5.2,1.35) {$N_m$};
 \node (Z) at (0,0) {$\mathcal Z_m$};
 \node (F) at (2.35,0) {$F_m$};
 \node (I) at (5.2,0) {$M_{3,m}(F_m)$};
 \draw[->] (U) -- node[above] {$T_3$} (N);
 \draw[->] (N) -- node[right] {$p_m$} (I);
 \draw[->] (I) -- node[below] {$M_{3,m}^{-1}$} (F);
 \draw[->] (F) -- node[below] {$\operatorname{emp}$} (Z);
 \draw[->,figprimary] (U) -- node[left,text=figprimary] {$r_m$} (Z);
\end{tikzpicture}
\]
Every map in the composition is continuous and odd.
For \(\mu=\operatorname{emp}(P)\), the tensor \(T_3(\mu)\)
already lies on the orbit, so \(p_m\) fixes it and
\(r_m(\mu)=\mu\).  Thus \(r_m\) is a retraction.
\end{proof}

\begin{remark}[Related constructions]
Anderson, Goyal, and Rademacher recover the vertex directions of an
isotropic simplex by maximizing the directional third moment of the
uniform volume measure on the simplex
\cite[Theorem~11]{anderson2013efficient}. After rescaling the simplex
with vertex set \(P\) to isotropic position, this directional moment is
a positive multiple of \(f_P\), which averages over the vertices. In the tetrahedral case
\(m=2\), Hielscher and Lippert use the tensor \(M_{3,2}(P)\), up to normalization, to embed
\(\SO(3)/A_4\) and project nearby tensors back to the orbit
\cite[Definitions~2.1--2.2, Table~1, Section~2.4, and
Theorem~3.10]{hielscher2021locally}, and Golovaty, Kurzke, Montero, and
Spirn identify the same tensor orbit and the vertex directions that
maximize the associated cubic form
\cite[Equations~(1.1), (3.8), Theorem~4.2, and
Remark~4.3]{golovaty2023tetrahedral}.

Murayama's theorem \cite[Theorem~8.8]{murayama1983ganr} also gives an
odd neighborhood retraction, because \(F_m\) is compact, its involution
is smooth, and \(\operatorname{emp}\) embeds it as the closed invariant
subset \(\mathcal Z_m\) of the metrizable space \(\mathcal P(\Sph^m)\).
The construction using the third moment tensor gives an explicit retraction.

\end{remark}

\begin{figure}[htbp]
\centering
\begin{tikzpicture}[font=\small,>=stealth]
 \foreach \h in {-4.7,0,4.7} {
  \begin{scope}[shift={(\h,0)}]
   \draw[figmuted!60] (0,0) circle[radius=0.78];
   \draw[figmuted!45] (0.78,0) -- (-0.39,0.6755)
       -- (-0.39,-0.6755) -- cycle;
   \fill[figmuted] (0,0) circle[radius=0.025];
  \end{scope}
 }
 \begin{scope}[shift={(-4.7,0)}]
  \node[figink] at (0,1.3) {$\|b\|\ge\delta$};
  \fill[figprimary] (0.78,0) circle[radius=0.25];
  \fill[figprimary] (-0.39,0.6755) circle[radius=0.07];
  \fill[figprimary] (-0.39,-0.6755) circle[radius=0.07];
  \draw[->,figaccent,line width=1.05pt] (0,0) -- (0.42,0);
  \node[figaccent] at (0.2,-0.24) {$b$};
  \node[figink] at (0,-1.3) {$u=b/\|b\|$};
  \node[figmuted] at (0,-1.75) {sphere coordinate};
 \end{scope}
 \begin{scope}
  \node[figink] at (0,1.3) {$0<\|b\|<\delta$};
  \fill[figprimary] (0.78,0) circle[radius=0.18];
  \fill[figprimary] (-0.39,0.6755) circle[radius=0.12];
  \fill[figprimary] (-0.39,-0.6755) circle[radius=0.12];
  \draw[->,figaccent,line width=1.05pt] (0,0) -- (0.2,0);
  \node[figaccent] at (0.1,-0.25) {$b$};
  \node[figink] at (0,-1.3) {$[u,\widehat P(\mu),\rho]$};
  \node[figmuted] at (0,-1.75) {both coordinates};
 \end{scope}
 \begin{scope}[shift={(4.7,0)}]
  \node[figink] at (0,1.3) {$b=0$};
  \foreach \p in {(0.78,0),(-0.39,0.6755),(-0.39,-0.6755)}
   \fill[figprimary] \p circle[radius=0.14];
  \fill[figaccent] (0,0) circle[radius=0.045];
  \node[figink] at (0,-1.3) {$\widehat P(\mu)$};
  \node[figmuted] at (0,-1.75) {simplex coordinate};
 \end{scope}
 \draw[->,figmuted,line width=0.9pt] (-4.7,-2.45) -- (4.7,-2.45);
 \node[above,figink] at (2.6,-2.45) {decreasing $\|b\|$};
 \node[below,figink] at (-4.7,-2.55) {$\rho=0$};
 \node[below,figink] at (0,-2.55) {join parameter $\rho$};
 \node[below,figink] at (4.7,-2.55) {$\rho=1$};
\end{tikzpicture}
\caption{How the map \(\Psi_m\) uses the join.  The circles
show measures on an inscribed regular triangle in \(\Sph^1\);
marker sizes indicate weights schematically.  As the weights
approach equality, the barycenter \(b=\operatorname{bar}(\mu)\)
tends to zero.  The map uses the direction \(u=b/\|b\|\), the
recovered simplex \(\widehat P(\mu)\), or both.  The join parameter is
\(\rho=\max\{0,1-\|b\|/\delta\}\).}
\label{fig:geo-join-coordinates}
\end{figure}
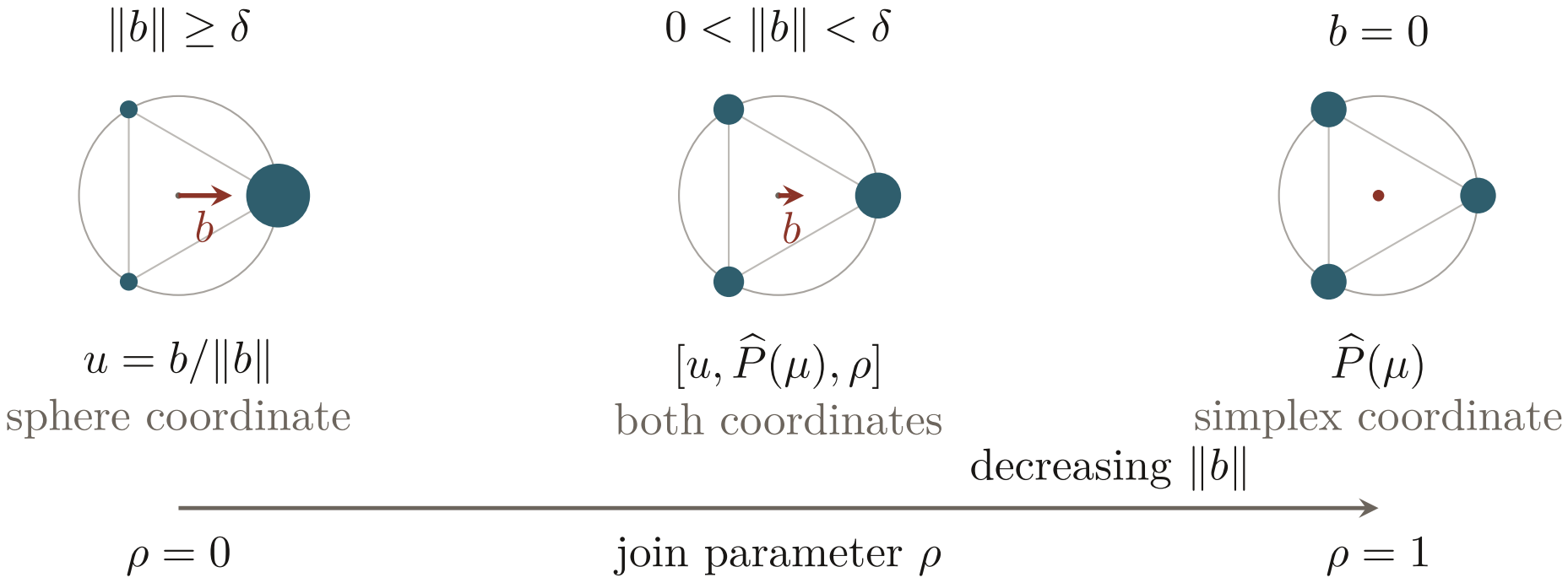

\paragraph{Combining the recovered simplex with the barycenter direction.}
For a small radius \(\delta>0\), the map \(\Psi_m\) uses only the
barycenter direction when \(\|\operatorname{bar}(\mu)\|\ge\delta\), only
the recovered simplex when \(\operatorname{bar}(\mu)=0\), and
interpolates between them for \(0<\|\operatorname{bar}(\mu)\|<\delta\);
this is continuous because the join collapses the unused coordinate at
each end (\Cref{fig:geo-join-coordinates}).  To ensure that the
recovered simplex \(\widehat P(\mu):=\operatorname{emp}^{-1}(r_m(\mu))\) is
defined wherever it is needed, a barycenter of norm at most \(\delta\)
must force \(\mu\) into \(U_m\) at all scales up to some
\(\zeta_m+\varepsilon_m\).  This follows from compactness and
\Cref{lem:simplex-critical-zero-locus}: if the support diameters approach
\(\zeta_m\) and the barycenters tend to zero, every limit is a uniform vertex measure, and so lies in the open set \(U_m\).  We construct this map for a general compact
\(C_2\)-space and apply the construction to measures in
\Cref{prop:near-critical-reverse-map}.

\begin{lemma}[Constructing an odd map into a join from a map near a zero set]
\label{lem:join-near-zero-set}
Let \(B\) be a compact metrizable \(C_2\)-space and
\(b:B\to\mathbb R^d\) a continuous odd map, with \(d\ge1\).
Let \(K_t\subset B\), \(0\le t\le t_0\), be invariant closed
sets, where \(t_0>0\), satisfying
\[
 K_s\subset K_t\quad(s\le t),
 \qquad \bigcap_{t>0}K_t=K_0.
\]
Let \(Y\) be a nonempty compact \(C_2\)-space, and let \(\theta:U\to Y\) be
an odd map on an invariant open neighborhood \(U\) of
\(Z:=K_0\cap b^{-1}(0)\) in \(B\).   Then there are
\(0<\varepsilon\le t_0\) and \(\delta>0\) such that
\[
 K_\varepsilon\cap\{\lVert b\rVert\le\delta\}\subset U,
\]
and the formula
\[
 \Psi(z)=
 \begin{cases}
  \theta(z),&b(z)=0,\\
  \bigl[b(z)/\lVert b(z)\rVert,\ \theta(z),\
        1-\lVert b(z)\rVert/\delta\bigr],
     &0<\lVert b(z)\rVert<\delta,\\
  b(z)/\lVert b(z)\rVert,&\lVert b(z)\rVert\ge\delta,
 \end{cases}
\]
defines an odd map \(\Psi:K_\varepsilon\to\Sph^{d-1}*Y\).
In particular, if \(Z=\varnothing\) we may take \(U=\varnothing\), in
which case \(\lVert b(z)\rVert>\delta\) on \(K_\varepsilon\) and
\(\Psi(z)=b(z)/\lVert b(z)\rVert\) takes values in \(\Sph^{d-1}\).
\end{lemma}

\begin{proof}
The formula uses \(\theta\) only where \(b\) is small, so we
first choose \(\varepsilon\) and \(\delta\).
By compactness, there are \(0<\varepsilon\le t_0\) and \(\delta>0\) such that
\[
 K_\varepsilon\cap\{\lVert b\rVert\le\delta\}\subset U.
\]
Indeed, otherwise choose \(z_j\in K_{t_0/j}\setminus U\) with
\(\lVert b(z_j)\rVert\le1/j\).  A convergent subsequence has limit
outside \(U\), in every \(K_t\), and with \(b=0\).  Its limit
therefore belongs to \(Z\), a contradiction.

It remains to show that \(\Psi\) is well defined, continuous, and odd.
In the first case of the formula, \(\Psi\) takes values at the \(Y\)-end of the join, and in the third case at the sphere end.  The map \(\theta\) is used
only where \(\lVert b\rVert<\delta\), hence inside \(U\); the
normalized vector is used only where \(b\ne0\).  So each case is
defined and continuous on its own set, and continuity needs checking
only where the cases meet.  As
\(\lVert b(z)\rVert\to0\), the join parameter tends to \(1\), so
the sphere coordinate is collapsed, while \(\theta\) is continuous
near the limit point.  As \(\lVert b(z)\rVert\to\delta\), the join
parameter tends to \(0\), so the \(Y\)-coordinate is collapsed.
Since both join factors are compact, by the tube lemma any neighborhood of a point at either end of the join contains all points whose surviving coordinate lies sufficiently close to that point and whose join parameter is sufficiently close to \(0\) or \(1\), regardless of the collapsed coordinate; thus \(\Psi\) is continuous.  The join
parameter is invariant and the other two coordinates are
odd, so \(\Psi\) is odd.
\end{proof}

\begin{proposition}[An odd map from a thickening just above the critical scale to the join]
\label{prop:near-critical-reverse-map}
For every \(m\ge1\), there are \(\varepsilon_m>0\), with
\(\zeta_m+\varepsilon_m<\pi\), and a continuous odd map
\[
 \Psi_m:\VRm(\Sph^m;\zeta_m+\varepsilon_m)
 \longrightarrow\Sph^m*F_m.
\]
\end{proposition}

\begin{proof}
To apply \Cref{lem:join-near-zero-set}, fix \(t_0\in(0,\pi-\zeta_m)\) and, for \(0\leq t\leq t_0\), impose the varying
diameter bound in the compact space \(B=\mathcal P(\Sph^m)\) of Borel
probability measures:
\[
 K_t=\{\mu\in B:
       \operatorname{diam}(\operatorname{supp}\mu)\leq\zeta_m+t\}.
\]
These sets are nested, and they are invariant because the antipodal
map preserves support diameters.  They are closed because the
support-diameter condition is equivalent to
\[
 \iint\bigl(d_{\Sph^m}(x,y)-\zeta_m-t\bigr)_+
                  \,d\mu(x)d\mu(y)=0;
\]
the kernel is continuous and nonnegative, and integration against
\(\mu\otimes\mu\) is continuous in the weak topology.
Also \(\bigcap_{t>0}K_t=K_0\).
The zero set \(K_0\cap\operatorname{bar}^{-1}(0)\) is the set
\(\mathcal Z_m\), identified with \(F_m\) by
\Cref{lem:simplex-critical-zero-locus}.
Let \(r_m:U_m\to\mathcal Z_m\) be the odd retraction of
\Cref{lem:cubic-moment-retraction}. The odd map
\(\widehat P=\operatorname{emp}^{-1}\circ r_m:U_m\to F_m\) then agrees
with \(\operatorname{emp}^{-1}\) on \(\mathcal Z_m\).
Thus \Cref{lem:join-near-zero-set} applies with \(b=\operatorname{bar}\),
\(d=m+1\), \(Y=F_m\), and \(\theta=\widehat P\), and there are
\(0<\varepsilon_m\le t_0\) and \(\delta>0\) such that
\[
 K_{\varepsilon_m}\cap\{\|\operatorname{bar}\|\le\delta\}
 \subset U_m.
\]

The resulting map on \(K_{\varepsilon_m}\) has join parameter
\[
 \rho(\mu)=\max\{0,1-\|\operatorname{bar}(\mu)\|/\delta\}.
\]
Restricting this odd map to finitely supported measures defines
\(\Psi_m\), since the weak and
\(1\)-Wasserstein topologies agree on \(\mathcal P(\Sph^m)\).
Finally, \(\zeta_m+\varepsilon_m\le\zeta_m+t_0<\pi\).
\end{proof}

\subsection{The exact cutoff}
\label{sec:geo-cutoff}

We now compose \(\Phi_m\) and \(\Psi_m\) with odd maps from spheres to
determine the cutoff.  Together with
\Cref{lem:critical-simplex-join-map,prop:near-critical-reverse-map}, the
following theorem proves \Cref{thm:geo-intro-cutoff}.

\begin{theorem}[Exact first-plateau cutoff]
\label{thm:first-plateau-exact-cutoff}
For every \(m\geq1\), the first plateau is finite, and its cutoff is
\[
 q_m=\coind(J_m).
\]
More precisely, for the \(\varepsilon_m>0\) of
\Cref{prop:near-critical-reverse-map},
\[
 \coind\bigl(\VRm(\Sph^m;r)\bigr)=q_m
 \qquad
 \text{for every }r\in[\zeta_m,\zeta_m+\varepsilon_m].
\]
Consequently,
\[
 c_{m,n}=\zeta_m
 \quad\Longleftrightarrow\quad
 m+1\leq n\leq q_m.
\]
The same \(\varepsilon_m\) separates the next entry and all later entries
from the critical scale:
\[
 c_{m,n}\geq\zeta_m+\varepsilon_m>\zeta_m
 \qquad(n\geq q_m+1).
\]
\end{theorem}

\begin{proof}
Set \(Q=\coind(J_m)\), and let
\(\zeta_m\le r\le\zeta_m+\varepsilon_m\).  The map \(\Phi_m\) of
\Cref{lem:critical-simplex-join-map}, followed by the inclusion
\(\VRm(\Sph^m;\zeta_m)\subset\VRm(\Sph^m;r)\), and the restriction
of \(\Psi_m\) from \Cref{prop:near-critical-reverse-map} give odd maps
\[
 J_m\longrightarrow\VRm(\Sph^m;r)\longrightarrow J_m.
\]
Since coindex is monotone under odd maps,
\(Q\le\coind(\VRm(\Sph^m;r))\le Q\).

For \(r<\zeta_m\), no measure in \(\VRm(\Sph^m;r)\) has zero barycenter
(\Cref{lem:simplex-critical-zero-locus}), so normalizing the barycenter
is an odd map \(\VRm(\Sph^m;r)\to\Sph^m\), and
\(\coind(\VRm(\Sph^m;r))\le m\) by the Borsuk--Ulam theorem.

To show that the cutoff is finite, we also need
\(m+1\le Q<\infty\).  The space \(J_m\)
is a compact finite-dimensional free \(C_2\)-CW complex: a finite
triangulation of the compact smooth quotient \(F_m/C_2\) lifts to an
invariant triangulation of \(F_m\), and joining with the antipodal sphere
gives the cell structure.  By the coindex--height inequality
\cite[Section~8.3.2]{kozlov2008combinatorial}, \(Q\) is at most the
Stiefel--Whitney height \(\swh(J_m)\), the supremum of the \(j\) with
\(\omega(J_m)^j\ne0\).  The height is at most the dimension of the
quotient, above which cohomology vanishes:
\[
 Q\leq\swh(J_m)\leq\dim(J_m/C_2)<\infty.
\]
For the lower bound, choose \(P\in F_m\) and send the two points of
\(\Sph^0\) to \(P\) and \(-P\).  Joining this odd map with the identity
of \(\Sph^m\) defines an odd map
\(\Sph^{m+1}\to J_m\), so \(Q\ge m+1\).  Because restricting an odd map \(\Sph^k\to J_m\) (\(k\ge 1\)) to an equator produces an odd map \(\Sph^{k-1}\to J_m\), the set of integers \(k\ge 0\) admitting an odd map \(\Sph^k\to J_m\) is downward closed; its finite supremum \(Q\) is therefore attained, and such maps exist precisely for \(0\le k\le Q\).

If \(m+1\le n\le Q\), composing an odd map \(\Sph^n\to J_m\) with
\(\Phi_m\) defines an odd map \(\Sph^n\to \VRm(\Sph^m;\zeta_m)\).  No such map
exists at smaller scales, where the coindex is at most \(m\), so
\(c_{m,n}=\zeta_m\).  If \(n>Q\), the
preceding bounds exclude odd maps \(\Sph^n\to \VRm(\Sph^m;r)\) for every
\(r\le\zeta_m+\varepsilon_m\), so \(c_{m,n}\ge\zeta_m+\varepsilon_m\).
Since \(q_m\) is the last index \(n\) with \(c_{m,n}=\zeta_m\), these
two conclusions identify \(q_m=Q\) and prove the assertions.
\end{proof}

\begin{remark}
By \eqref{eq:c-metric-equality}, the threshold conclusions of
\Cref{thm:first-plateau-exact-cutoff} also hold for the original
Vietoris--Rips complex.  With the
Gromov--Hausdorff bound \(\tfrac12c_{m,n}\le\dgh(\Sph^m,\Sph^n)\) of
Adams et al., the theorem gives
\(\dgh(\Sph^m,\Sph^n)\ge\tfrac12(\zeta_m+\varepsilon_m)\) for every
\(n\ge q_m+1\).
\end{remark}

\section{Coindex of the space of inscribed regular simplices}
\label{sec:geo-simplex-coindex}

In this section we prove \Cref{thm:geo-intro-radon}.  By
\Cref{thm:geo-intro-cutoff}, the cutoff \(q_m\) is the coindex of the
join \(J_m=\Sph^m*F_m\).  Joining an odd map \(f:\Sph^k\to F_m\) with
the identity of \(\Sph^m\) gives the odd map
\[
 \Sph^{m+k+1}\cong\Sph^m*\Sph^k
 \longrightarrow J_m,
 \qquad [x,z,t]\longmapsto[x,f(z),t],
\]
so \(q_m\ge m+k+1\).  We construct such maps for \(k=R_m-1\) from
Hurwitz--Radon matrices (\Cref{sec:geo-families}) and show that none
exists for \(k=R_m\) (\Cref{sec:geo-simplex-upper}).  Together these
give \(\coind(F_m)=R_m-1\) (\Cref{thm:simplex-moduli-exact-coindex}).
In \Cref{sec:geo-plateau-gaps} we derive the consequences for the
thresholds.

\subsection{\texorpdfstring{Odd maps from spheres to \(F_m\)}{Odd maps from spheres to F\_m}}
\label{sec:geo-families}

We now construct odd maps \(\Sph^{R_m-1}\to F_m\).  Recall that the
Hurwitz--Radon function is \(\rhoHR(d)=8u+2^v\) for
\(d=(2b+1)2^{4u+v}\) with \(0\leq v\leq3\)
\cite[Chapter~12, Theorem~8.2]{husemoller1966fibre}.

We rotate the reference simplex \(P_0\) in the unit sphere
\(\Sph(H)\cong\Sph^m\).  A map \(z\mapsto g(z)P_0\) with
\(g(z)\in\SO(H)\) is odd when \(g(-z)=g(z)h\) for an involution
\(h\in\SO(H)\) with \(hP_0=-P_0\).  We take \(g(z)\) to be an odd
family of orthogonal matrices on the negative eigenspace of \(h\) and
the identity on its positive eigenspace.  When the negative eigenspace is two-dimensional, such a family is
\[
 C(z_0,z_1)=\begin{pmatrix}z_0&-z_1\\z_1&z_0\end{pmatrix},
 \qquad (z_0,z_1)\in\Sph^1.
\]
In general, Hurwitz--Radon matrices give such a family on
\(\Sph^{\rhoHR(d)-1}\) when the negative eigenspace has dimension \(d\)
\cite[Equation~(2.2)]{steer1967radon}
\cite[Chapter~12, Theorems~2.4 and~8.2]{husemoller1966fibre}.

By the formula for \(\rhoHR\), this sphere is largest when \(d\) is the
largest power of two at most \(\dim H=m+1\),
\[
 k_m:=2^{\lfloor\log_2(m+1)\rfloor},
\]
and then it is \(\Sph^{R_m-1}\) with \(R_m=\rhoHR(k_m)\).
Thus, if \(\lfloor\log_2(m+1)\rfloor=4u+v\) with \(0\leq v\leq3\), then
\(R_m=8u+2^v\), and the inequalities \(2v\le2^v\le2v+2\) give
\[
 2\log_2(m+1)-2
 <2\lfloor\log_2(m+1)\rfloor
 \leq R_m
 \leq2\lfloor\log_2(m+1)\rfloor+2
 \leq2\log_2(m+1)+2,
\]
so \(R_m=2\log_2(m+1)+O(1)\).

\begin{theorem}[Coindex of the space of regular \((m+1)\)-simplices inscribed in \(\Sph^m\)]
\label{thm:simplex-moduli-exact-coindex}
For every \(m\geq1\),
\[
 \coind(F_m)=R_m-1.
\]
The first values are
\[
\begin{array}{c|c|c|c}
 m&k_m&R_m=\rhoHR(k_m)&\coind(F_m)\\ \hline
 1,2&2&2&1\\
 3,\ldots,6&4&4&3\\
 7,\ldots,14&8&8&7\\
 15,\ldots,30&16&9&8\\
 31,\ldots,62&32&10&9\\
 63,\ldots,126&64&12&11.
\end{array}
\]
\end{theorem}

Dai and Lam compute the \emph{colevel} of \(\Orth(d)\) with the
involution \(A\mapsto-A\) as \(\rhoHR(d)\)
\cite[(2.6) and Corollary~8.3(2)]{dai1984levels}.
Their colevel is the largest \(k\) admitting an odd map from
\(\Sph^{k-1}\) to this space, so \(\coind(\Orth(d))=\rhoHR(d)-1\).  Our
construction transfers the Hurwitz--Radon odd map
\(\Sph^{R_m-1}\to\Orth(k_m)\) to \(F_m\), whose involution negates
vertex sets.

\begin{proof}[Construction for \Cref{thm:simplex-moduli-exact-coindex}]
Recall from \Cref{app:first-regular-simplex-plateau} the hyperplane
\(H=\mathbf1^\perp\subset\R^{m+2}\), the regular simplex
\(P_0\subset\Sph(H)\) of normalized centered coordinate vectors, and the
representation \(\sigma_m\) of \(S_{m+2}\) on \(H\) by coordinate
permutations, with \(\sigma_m(\pi)v_i=v_{\pi(i)}\) and
\(\det\sigma_m(\pi)=\operatorname{sgn}(\pi)\).
We seek an involution \(h_m\in\SO(H)\) that takes \(P_0\) to
\(-P_0\) and has a \(k_m\)-dimensional negative eigenspace.
The Hurwitz--Radon family will act on this eigenspace and act
as the identity on its orthogonal complement.

A permutation consisting of \(t\) disjoint transpositions has
a \(t\)-dimensional negative eigenspace on \(H\), spanned by
the differences of the transposed coordinate vectors.
The negative of this permutation operator is therefore an
involution whose negative eigenspace has dimension \(m+1-t\).
To make this dimension \(k_m\), set \(t=m+1-k_m\) and choose
\[
 \pi=(1\,2)(3\,4)\cdots(2t-1\,\,2t)\in S_{m+2},
\]
with \(\pi=\id\) when \(t=0\).
There are enough vertices for these pairs: since
\(\tfrac12(m+1)<k_m\le m+1\), one has
\(t\ge0\) and \(2t<m+1<m+2\).

Set \(h_m=-\sigma_m(\pi)\).  Since \(\pi\) is an involution and
\(\sigma_m(\pi)\) permutes the vertices of \(P_0\), we have
\(h_m^2=I_H\) and \(h_mP_0=-P_0\).
Moreover, \(k_m\ge2\) is a power of two, hence even, so
\[
 \det h_m=(-1)^{m+1}\operatorname{sgn}(\pi)
          =(-1)^{m+1+t}=(-1)^{k_m}=1.
\]
Thus \(h_m\in\SO(H)\), and the dimensions of its negative and positive eigenspaces \(H_-(h_m)\) and \(H_+(h_m)\), computed above, give
\[
 H=H_-(h_m)\oplus H_+(h_m),\qquad
 \dim H_-(h_m)=k_m,\qquad
 h_m=(-I_{H_-(h_m)})\oplus I_{H_+(h_m)}.
\]

On the negative eigenspace, the family comes from the Hurwitz--Radon
construction, which supplies real \(k_m\times k_m\)
matrices \(\mathsf E_1,\ldots,\mathsf E_{R_m-1}\) satisfying
\[
 \mathsf E_i^{\mathsf T}=-\mathsf E_i,\qquad
 \mathsf E_i\mathsf E_j+\mathsf E_j\mathsf E_i
       =-2\delta_{ij}I_{k_m}.
\]
For these relations and the number of matrices, see
\cite[Chapter~12, Theorems~2.4 and~8.2]{husemoller1966fibre}
and \cite[Equation~(2.2)]{steer1967radon}.
For \(z=(z_0,\ldots,z_{R_m-1})\in\Sph^{R_m-1}\), set
\[
 \mathsf C_m(z):=z_0I_{k_m}
                  +\sum_{i=1}^{R_m-1}z_i\mathsf E_i.
\]
The matrix relations give
\(\mathsf C_m(z)^{\mathsf T}\mathsf C_m(z)
 =(z_0^2+\cdots+z_{R_m-1}^2)I_{k_m}=I_{k_m}\),
and \(\mathsf C_m(-z)=-\mathsf C_m(z)\).
The parameter sphere is connected because \(R_m\geq2\).  The
determinant, a continuous function with values \(\pm1\), is therefore
constant, equal to its value \(1\) at \((1,0,\ldots,0)\).  Hence
\(\mathsf C_m(z)\in\SO(k_m)\).

Choose an isometry
\(\iota:\mathbb R^{k_m}\to H_-(h_m)\) and define
\[
 g_m(z):=
 \bigl(\iota\,\mathsf C_m(z)\,\iota^{-1}\bigr)
       \oplus I_{H_+(h_m)}\in\SO(H).
\]
This continuous family satisfies \(g_m(-z)=g_m(z)h_m\), because
\(\mathsf C_m(-z)=-\mathsf C_m(z)\) and \(h_m=-I\) on \(H_-(h_m)\), while
both sides are the identity on \(H_+(h_m)\).
Consequently, the continuous map
\[
 \Sph^{R_m-1}\longrightarrow F_m,\qquad z\longmapsto g_m(z)P_0
\]
is odd, because
\[
 g_m(-z)P_0=g_m(z)h_mP_0=-g_m(z)P_0.
\]
This proves \(\coind(F_m)\geq R_m-1\).
\end{proof}

\subsection{\texorpdfstring{The upper bound for \(\coind(F_m)\)}{The upper bound for coind(F\_m)}}
\label{sec:geo-simplex-upper}

We now show that there is no odd map \(\Sph^{R_m}\to F_m\); odd maps
from larger spheres would restrict to one.  Such a map would lift to
rotations \(A(z)\in\SO(H)\) with \(A(-z)=A(z)h\) for a fixed
involution \(h\), the relation satisfied by \(g_m\).  These rotations
would trivialize a sum of tautological line bundles and a trivial
bundle over \(\mathbb{RP}^{R_m}\), which the following classical fact
forbids.

\begin{lemma}[Divisibility obstruction for stably trivial multiples of the tautological line bundle over \(\mathbb{RP}^n\)]
\label{lem:projective-bundle-obstruction}
Let \(\lambda_n\) be the tautological line bundle over
\(\mathbb{RP}^n\), and let \(\underline{\R}^{\,s}\) denote a trivial
rank-\(s\) bundle.  If
\(\lambda_n^{\oplus d}\oplus\underline{\R}^{\,s}\) is trivial, then
\[
 2^{\phi(n)}\mid d,\qquad
 \phi(n)=\#\{1\le j\le n:j\equiv0,1,2,4\pmod8\}.
\]
\end{lemma}

\begin{proof}
The assumed triviality implies
\(d([\lambda_n]-[\underline{\R}])=0\) in the reduced real \(K\)-group
of \(\mathbb{RP}^n\), the group of virtual real vector bundles of rank
zero \cite[Chapter~9, Definitions~3.4 and~3.5]{husemoller1966fibre}.
Adams computes the exact order of
\([\lambda_n]-[\underline{\R}]\) in this group as
\(2^{\phi(n)}\) \cite[Theorem~7.4]{adams1962vector}, so \(2^{\phi(n)}\)
divides \(d\).
\end{proof}

\begin{proof}[Upper bound in \Cref{thm:simplex-moduli-exact-coindex}]
Put \(D=m+1\), \(a=\lfloor\log_2D\rfloor\), and \(R=R_m\).
Suppose that an odd map \(f:\Sph^R\to F_m\) exists.  The sphere \(\Sph^R\) is simply connected because \(R\ge2\).
Hence \(f\) lifts through the covering
\(\SO(H)\to\SO(H)/G_m=F_m\), where \(G_m\) is the finite stabilizer
of \(P_0\), to a continuous map \(A:\Sph^R\to\SO(H)\) with
\(A(z)P_0=f(z)\)
\cite[Propositions~1.14, 1.33, and~1.40(a)]{hatcher2002algebraic}.
Oddness says that \(A(z)^{-1}A(-z)\) takes \(P_0\) to \(-P_0\).
The rotations with this property form a single coset of \(G_m\), so
this continuous function is constant on the connected sphere.  Write its value as \(h\).  Then
\(A(-z)=A(z)h\), and applying this relation twice gives \(h^2=I_H\).
The involution \(h\) is not the identity, because
\(hP_0=-P_0\ne P_0\).  Hence its negative eigenspace has dimension
\(d\) with \(0<d\le D\).

The quotient bundle
\[
 E:=\bigl(\Sph^R\times H\bigr)\big/
       \bigl((z,v)\sim(-z,hv)\bigr)\longrightarrow\mathbb{RP}^R
\]
splits as \(\lambda_R^{\oplus d}\oplus\underline{\R}^{\,D-d}\) along the
negative and positive eigenspaces of \(h\), on which \(h\) acts as
\(-1\) and as \(1\).  The lifted rotation family \(A(z)\) defines the
trivialization:
\[
 [z,v]\longmapsto([z],A(z)v).
\]
It is well defined because \(A(-z)hv=A(z)v\), and is a linear
isomorphism on every fiber.  Thus
\Cref{lem:projective-bundle-obstruction} forces
\(2^{\phi(R)}\mid d\).

It remains to compute \(\phi(R)\).  Write \(a=4u+v\), with
\(0\le v\le3\); then \(R=8u+2^v\) by the formula for \(R_m\).  Each
block of eight consecutive integers in \(1,\ldots,8u\) contains four
integers congruent to \(0,1,2,4\pmod8\), and the remaining integers
\(8u+1,\ldots,8u+2^v\) contain \(v+1\) of them.  Hence
\[
 \phi(R)=4u+v+1=a+1.
\]
The divisibility \(2^{\phi(R)}\mid d\) therefore says that the
positive integer \(d\) is divisible by \(2^{a+1}\), contradicting
\(d\le D<2^{a+1}\).  Thus no odd map
\(\Sph^R\to F_m\) exists, which completes the proof.

\end{proof}

\subsection{\texorpdfstring{The width of the first plateau and the asymptotics of \(c_{m,m+\ell}\) for fixed \(\ell\)}{The width of the first plateau and the asymptotics of c(m,m+l) for fixed l}}
\label{sec:geo-plateau-gaps}

Joining an odd map \(\Sph^{R_m-1}\to F_m\) with the identity on \(\Sph^m\) and composing with \(\Phi_m:J_m\to\VRm(\Sph^m;\zeta_m)\) from \Cref{lem:critical-simplex-join-map} turns the lower bound \(\coind(F_m)\ge R_m-1\) into equalities for the thresholds.

\begin{corollary}[Hurwitz--Radon lower bound on the width of the first plateau]
\label{thm:radon-hurwitz-c-plateau}
For every \(m\geq1\),
\begin{equation}
\label{eq:radon-hurwitz-c-plateau}
 c_{m,m+\ell}=\zeta_m
 \qquad(1\leq\ell\leq R_m).
\end{equation}
Since \(R_m\to\infty\), these equalities give arbitrarily long first
plateaus as \(m\to\infty\).
\end{corollary}

\begin{proof}
By \Cref{thm:simplex-moduli-exact-coindex}, there is an odd
map \(\Sph^{R_m-1}\to F_m\).  Joining it with the identity of \(\Sph^m\)
and composing with \(\Phi_m\) defines
\[
 \Sph^{m+R_m}
 \cong\Sph^m*\Sph^{R_m-1}
 \longrightarrow\Sph^m*F_m
 \xrightarrow{\ \Phi_m\ }\VRm(\Sph^m;\zeta_m).
\]
Thus \(q_m\geq m+R_m\), and
\Cref{thm:first-plateau-exact-cutoff} proves
\eqref{eq:radon-hurwitz-c-plateau}.
\end{proof}

Since \(R_m>2\log_2(m+1)-2\), the plateau width satisfies
\[
 q_m-m\ge R_m>2\log_2(m+1)-2.
\]

\begin{corollary}[How the thresholds approach \(\pi/2\) at a fixed difference in dimensions]
\label{cor:all-fixed-gap-coefficients}
For every fixed \(\ell\geq1\),
\[
 \lim_{m\to\infty}(m+1)
 \left(c_{m,m+\ell}-\frac\pi2\right)=1.
\]
\end{corollary}

\begin{proof}
Since \(R_m\to\infty\), eventually \(\ell\le R_m\), and
\Cref{thm:radon-hurwitz-c-plateau} implies
\(c_{m,m+\ell}=\zeta_m\).  By the definition of \(\zeta_m\),
\[
 \zeta_m-\frac\pi2
 =\arcsin\left(\frac1{m+1}\right).
\]
The result follows because \(x^{-1}\arcsin x\to1\) as \(x\to0\).
\end{proof}

\section{Homological lower bounds for the plateau width}
\label{sec:homological-bound}

In this section we prove that \(q_m\ge m+4\) for every \(m\ge2\)
(\Cref{thm:rips-spheres}).  For \(m=2\), this improves the
Hurwitz--Radon bound \(q_2\ge2+R_2=4\) of
\Cref{sec:geo-simplex-coindex} to \(q_2\ge6\).  The integral groups \(H_1(F_m;\Z)\) and \(H_2(F_m;\Z)\) can
contain odd torsion, which \Cref{thm:homological-coindex} tolerates.  We prove
\Cref{thm:homological-coindex} in \Cref{sec:homological-criterion},
show in \Cref{sec:rips-application} that \(H_1(F_m;\mathbb F_2)\) and
\(H_2(F_m;\mathbb F_2)\) vanish, and then combine the two results.  In
\Cref{sec:connectivity-comparison} we compare \Cref{thm:rips-spheres}
with the classical connectivity bound.

\subsection{From mod-two homology to odd maps from spheres}
\label{sec:homological-criterion}

We now prove the homological lower bound for the coindex
(\Cref{thm:homological-coindex}), following the outline after its
statement in \Cref{sec:introduction}.  We first show that each
homotopy group \(\pi_i(X)\) with \(1<i<n\) has finite odd exponent.
\Needspace{8\baselineskip}
\begin{lemma}[Homotopy groups of finite odd exponent]
\label{lem:homology-to-homotopy}
Let \(X\) be simply connected and of finite CW type, and let \(n\ge2\) be an integer.  If
\[
 \widetilde H_i(X;\mathbb F_2)=0
 \qquad(0<i<n),
\]
then, for every \(1<i<n\), the group \(\pi_i(X)\) is killed by
an odd positive integer.
\end{lemma}

\begin{proof}
We first determine what the homology hypothesis says over the integers.
The universal coefficient theorem takes the form
\[
 0\longrightarrow H_i(X;\Z)\otimes\mathbb F_2
 \longrightarrow H_i(X;\mathbb F_2)
 \longrightarrow
 \operatorname{Tor}_1^{\Z}(H_{i-1}(X;\Z),\mathbb F_2)
 \longrightarrow0.
\]
For \(0<i<n\), the middle group vanishes, so
\(H_i(X;\Z)\otimes\mathbb F_2=0\).  Finite CW type makes
\(H_i(X;\Z)\) finitely generated.  In a decomposition of a finitely
generated abelian group into cyclic summands, each free summand and
each summand of even order contributes a copy of \(\mathbb F_2\) to the tensor
product, while a summand of odd order contributes nothing.
Consequently,
\[
 H_i(X;\Z)\text{ is finite of odd order}
 \qquad(0<i<n).
\]

We next pass from homology to homotopy.  Let \(\mathcal O\) be the
class of abelian groups killed by an odd positive integer; that integer
may depend on the group.  The class \(\mathcal O\) satisfies the hypotheses of
Mosher and Tangora's
Hurewicz theorem
modulo a class \cite[Chapter~10, Example~3 and Theorem~1]{mosher1968cohomology}.  In the form needed
here, it says that for a simply connected CW complex \(Y\),
\[
 \pi_i(Y)\in\mathcal O\ (1<i<j)
 \quad\Longrightarrow\quad
 \ker h_j,\ \operatorname{coker}h_j\in\mathcal O,
\]
where \(h_j:\pi_j(Y)\to H_j(Y;\Z)\) is the Hurewicz map.  Replacing
\(X\) by a homotopy-equivalent CW complex preserves both homotopy and
homology groups, so the implication applies to \(X\).

If \(n\le2\), there is nothing to prove.  Otherwise,
the ordinary Hurewicz theorem gives
\(\pi_2(X)\cong H_2(X;\Z)\in\mathcal O\).  Now let
\(3\le j<n\), and suppose inductively that
\(\pi_i(X)\in\mathcal O\) for \(1<i<j\).  The displayed implication
puts \(\ker h_j\) in \(\mathcal O\), and
\(\operatorname{im}h_j\), being a subgroup of the finite odd-order
group \(H_j(X;\Z)\), also lies in \(\mathcal O\).  The exact sequence
\[
 0\longrightarrow\ker h_j\longrightarrow\pi_j(X)
 \longrightarrow\operatorname{im}h_j\longrightarrow0
\]
therefore puts \(\pi_j(X)\) in \(\mathcal O\).  Explicitly, if odd
integers \(a\) and \(b\) kill the kernel and image, respectively, then
\(b\pi_j(X)\subseteq\ker h_j\), so \(ab\pi_j(X)=0\).
This proves the claim for \(1<i<n\).
\end{proof}

\begin{proof}[Proof of \Cref{thm:homological-coindex}]
We construct odd maps \(f_j:\Sph^j\to X\) for
\(2\le j\le n\) by induction on \(j\).  Simple connectivity starts the
induction at \(\Sph^2\), and \Cref{lem:homology-to-homotopy} makes each
later extension possible by odd-degree precomposition.  Each step uses
the following hemisphere construction.

\smallskip\noindent
\emph{Extending a nullhomotopic odd map.}
Write
\[
 \Sph^{j+1}=D^{j+1}_+\cup D^{j+1}_-,
 \qquad D^{j+1}_+\cap D^{j+1}_-=\Sph^j,
\]
where \(D^{j+1}_+\) and \(D^{j+1}_-\) are the closed upper and lower
hemispheres.  The antipodal map interchanges them.  Let
\(h:\Sph^j\to X\) be odd and nullhomotopic.  A nullhomotopy of \(h\) defines a continuous extension
\(E:D^{j+1}_+\to X\), because the upper hemisphere is a cone on its
equator.  Define
\begin{equation}
\label{eq:odd-hemisphere-gluing}
 F(y)=
 \begin{cases}
   E(y),&y\in D^{j+1}_+,\\
   \tau E(-y),&y\in D^{j+1}_-.
 \end{cases}
\end{equation}
For \(u\) on the equator, oddness of \(h\) implies
\[
 \tau E(-u)=\tau h(-u)=\tau^2h(u)=h(u)=E(u).
\]
Thus the formulas agree on the intersection, and the pasting lemma
proves continuity.  The formula
satisfies \(F(-y)=\tau F(y)\) on both hemispheres because \(\tau\) is
an involution.  Hence \(F\) is an odd extension of \(h\).
\Cref{fig:odd-hemisphere-gluing} illustrates the construction in the
initial case \(j=1\).

\smallskip\noindent
\emph{Starting with \(\Sph^2\).}
Since \(X\) is path connected, we may choose \(x\in X\) and a path
\(\gamma:[0,1]\to X\) from \(x\)
to \(\tau x\).  Identify \(\Sph^1\) with \(\mathbb R/2\Z\), so
that its antipodal map is \(t\mapsto t+1\).  Set
\[
 f_1(t)=
 \begin{cases}
   \gamma(t),&0\le t\le1,\\
   \tau\gamma(t-1),&1\le t\le2.
 \end{cases}
\]
The two formulas agree at \(t=1\), where both give \(\tau x\), and
\(f_1(0)=x=f_1(2)\).  Thus \(f_1\) is a continuous loop with
\(f_1(t+1)=\tau f_1(t)\).  Simple connectivity makes this odd
loop nullhomotopic.  Applying \eqref{eq:odd-hemisphere-gluing} with
\(j=1\) gives an odd map \(f_2:\Sph^2\to X\).  This already
proves the assertion when \(n=2\).  In
\Cref{fig:odd-hemisphere-gluing}, the two colored curves form the
equatorial loop \(f_1\); its nullhomotopy defines the filling \(E\).

\begin{figure}[htbp]
\centering
\begin{tikzpicture}[x=1cm,y=1cm,
  every node/.style={font=\small,inner sep=2pt},
  directed/.style={line width=0.9pt,
    postaction={decorate},decoration={markings,
      mark=at position 0.5 with {\arrow{>}}}},
  chosen/.style={figprimary},
  transported/.style={figaccent},
  leader/.style={thin,figmuted}]
  \node[figink] at (0,2.0) {(a) The odd loop in \(X\)};
  \draw[chosen,directed] (-1.45,0)
    .. controls (-0.9,1.1) and (0.9,1.1) .. (1.45,0);
  \draw[transported,directed] (1.45,0)
    .. controls (0.9,-1.1) and (-0.9,-1.1) .. (-1.45,0);
  \node[chosen,anchor=south] at (0,1.02) {\(\gamma\)};
  \node[transported,anchor=north] at (0,-1.02) {\(\tau\circ\gamma\)};
  \fill[figink] (-1.45,0) circle[radius=1.7pt];
  \fill[figink] (1.45,0) circle[radius=1.7pt];
  \node[anchor=east,figink] at (-1.60,0) {\(x\)};
  \node[anchor=west,figink] at (1.60,0) {\(\tau x\)};
  \node[align=center,figink] at (0,-2.05)
    {\(f_1\): \(\gamma\), then \(\tau\circ\gamma\)\\[2pt]
     nullhomotopic since \(\pi_1(X)=0\)};

  \begin{scope}[shift={(7.6,0)}]
    \node[figink] at (0.55,2.0) {(b) The odd map \(f_2:\Sph^2\to X\)};
    \fill[figprimary!11] (-1.4,0)
      arc[start angle=180,end angle=0,radius=1.4]
      arc[start angle=0,end angle=-180,x radius=1.4,y radius=0.3];
    \fill[figaccent!10] (-1.4,0)
      arc[start angle=180,end angle=360,radius=1.4]
      arc[start angle=0,end angle=-180,x radius=1.4,y radius=0.3];
    \draw[figink] (0,0) circle[radius=1.4];
    \draw[transported,directed,dashed] (1.4,0)
      arc[start angle=0,end angle=180,x radius=1.4,y radius=0.3];
    \draw[chosen,directed] (-1.4,0)
      arc[start angle=180,end angle=360,x radius=1.4,y radius=0.3];
    \node[figink] at (-0.20,0.76) {\(D^2_+\)};
    \node[figink] at (-0.20,-0.79) {\(D^2_-\)};
    \fill[figink] (-1.4,0) circle[radius=1.7pt];
    \fill[figink] (1.4,0) circle[radius=1.7pt];
    \node[anchor=east,figink] at (-1.55,0) {\(u\)};
    \node[anchor=west,figink] at (1.55,0) {\(-u\)};
    \draw[leader] (0.62,0.76) -- (1.75,1.12) -- (2.05,1.12);
    \node[anchor=west,figink] at (2.10,1.12) {\(E(y)\)};
    \draw[leader] (0.62,-0.76) -- (1.75,-1.12) -- (2.05,-1.12);
    \node[anchor=west,figink] at (2.10,-1.12) {\(\tau E(-y)\)};
    \node[align=center,figink] at (0.55,-2.05)
      {equator \(\Sph^1\), with map \(f_1\)\\[2pt]
       \(f_1(u)=x,\quad f_1(-u)=\tau x\)};
  \end{scope}
\end{tikzpicture}
\caption{The initial \(\Sph^2\) construction.  (a) The path
\(\gamma:x\to\tau x\) and its translate \(\tau\circ\gamma\),
drawn schematically in \(X\), form the odd loop \(f_1\).
(b) Teal marks the chosen path \(\gamma\) and filling \(E\), crimson their images under \(\tau\); the matching colors mark the two equatorial semicircles.  Fill the upper hemisphere by \(E\), and define the map on the lower
hemisphere by \(\tau E(-y)\).
On the equator, \(\tau E(-u)=\tau f_1(-u)=f_1(u)=E(u)\), so the
maps glue to an odd map \(f_2:\Sph^2\to X\).}
\label{fig:odd-hemisphere-gluing}
\end{figure}
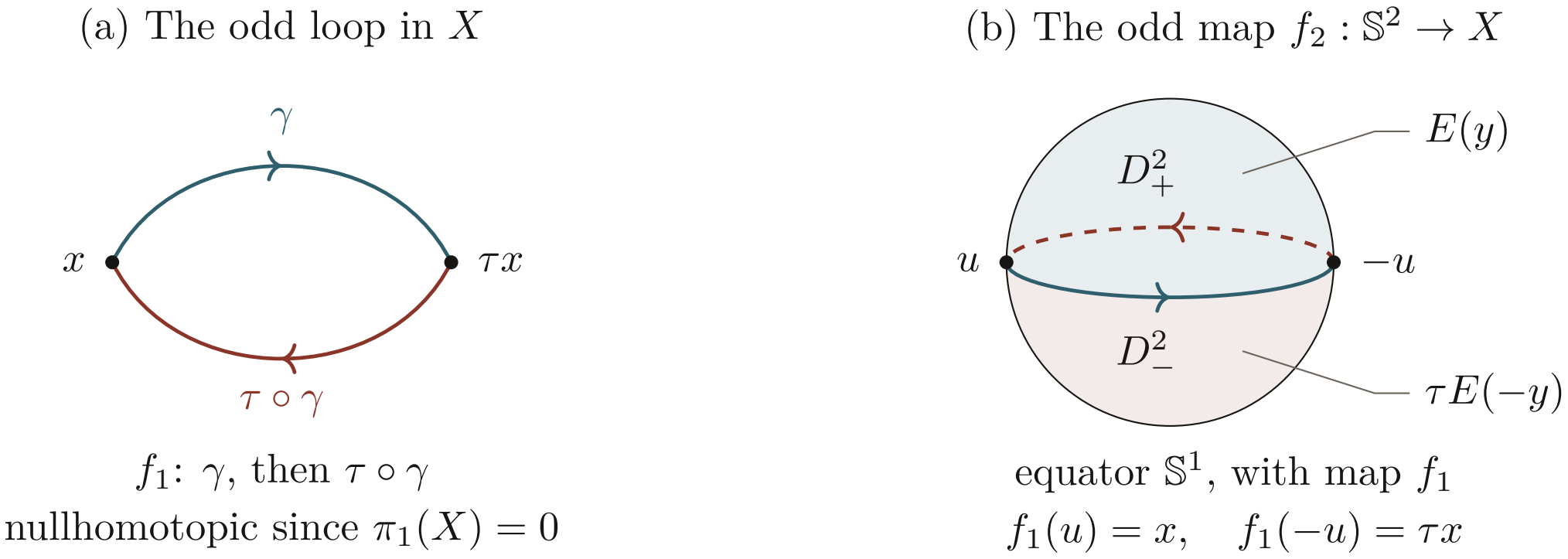

\smallskip\noindent
\emph{Passing from \(\Sph^j\) to \(\Sph^{j+1}\).}
Suppose \(2\le j<n\) and an odd map \(f_j:\Sph^j\to X\) has
been constructed.  Take the north pole \(v\) as the basepoint of
\(\Sph^j\), and put \(x_0=f_j(v)\).  Since \(2\le j<n\), the odd-torsion conclusion of
\Cref{lem:homology-to-homotopy} applies to \(\pi_j(X,x_0)\).
Choose an odd positive integer \(d_j\) that kills this group,
and hence \([f_j]\).

We realize multiplication by \(d_j\) using an odd self-map of the
sphere.  On \(\Sph^1\subset\mathbb C\), the map \(z\mapsto z^{d_j}\)
has degree \(d_j\) and, since \(d_j\) is odd, satisfies \((-z)^{d_j}=-z^{d_j}\).
Suspend it \(j-1\) times to obtain \(\alpha_j:\Sph^j\to\Sph^j\).
Suspension preserves oddness: in suspension coordinates \([u,t]\),
where \(-1\le t\le1\) and each end is collapsed to a pole, the
suspension \(\Sigma \alpha\) of an odd map \(\alpha:\Sph^k\to\Sph^k\) and the
antipodal map of \(\Sph^{k+1}\) are given by
\[
 (\Sigma \alpha)[u,t]=[\alpha(u),t],
 \qquad -[u,t]=[-u,-t].
\]
Thus \((\Sigma \alpha)[-u,-t]=[-\alpha(u),-t]=-(\Sigma \alpha)[u,t]\), so \(\Sigma \alpha\)
is odd.
Suspension also preserves degree
\cite[Example~2.32 and Proposition~2.33]{hatcher2002algebraic}, so
\(\alpha_j\) is odd of degree \(d_j\) and fixes the north pole \(v\).

Since \(\alpha_j\) has degree \(d_j\) and fixes \(v\), the degree isomorphism
\(\pi_j(\Sph^j,v)\cong\Z\) gives
\([\alpha_j]=d_j[\mathrm{id}_{\Sph^j}]\).  Applying the homomorphism
\((f_j)_*:\pi_j(\Sph^j,v)\to\pi_j(X,x_0)\) implies
\begin{equation}
\label{eq:odd-degree-kills-obstruction}
 [f_j\circ \alpha_j]=(f_j)_*[\alpha_j]
   =d_j(f_j)_*[\mathrm{id}_{\Sph^j}]
   =d_j[f_j]=0.
\end{equation}
The map \(h=f_j\circ \alpha_j\) is therefore both odd and nullhomotopic,
and \eqref{eq:odd-hemisphere-gluing} extends it to an odd map
\(f_{j+1}:\Sph^{j+1}\to X\) whose restriction to the equator is \(h\).
Repeating this step through \(j=n-1\) produces the required odd map
\(\Sph^n\to X\).

Finally, recall that \(\conn_{\mathbb F_2}(X)\) is the supremum of the integers \(d\) with \(\widetilde H_i(X;\mathbb F_2)=0\) for \(-1\le i\le d\); simple
connectivity gives \(\conn_{\mathbb F_2}(X)\ge1\).  If this number is
finite, taking \(n=\conn_{\mathbb F_2}(X)+1\) gives the inequality
\(\coind(X)\ge\conn_{\mathbb F_2}(X)+1\) of
\Cref{thm:homological-coindex}.  If it is infinite, the argument applies
for every finite \(n\ge2\), so \(\coind(X)=\infty\).
\end{proof}

For \(k\)-connected \(X\), the same extension gives the classical bound
\(\coind(X)\ge k+1\), as in Conner and Floyd
\cite[discussion preceding item~(3.9)]{conner1960fixed}, whose
``index'' is our coindex.  For simply connected \(X\) of finite CW
type, the classical bound is the case of
\Cref{thm:homological-coindex} with vanishing integral homology in
degrees \(0<i<n\); the theorem also allows finite groups of odd order
there.  Homological Borsuk--Ulam theorems instead obstruct odd maps
from \(X\) to spheres \cite{walker1983homology,matousek2003using}.

\subsection{Homology of the space of inscribed regular simplices}
\label{sec:rips-application}

We now compute the first and second homology groups of \(F_m\), which we need to apply
\Cref{thm:homological-coindex} to the join and the metric thickening at
scale \(\zeta_m\). The underlying spaces are both homotopy equivalent
to the \((m+1)\)-fold suspension of \(F_m\) by the theorem of Adamaszek, Adams, and Frick recalled in \Cref{sec:geo-geometry} and the homeomorphism \(\Sph^m*Y\cong\Sigma^{m+1}Y\):
\begin{equation}
\label{eq:aaf-model}
 \VRm(\Sph^m;\zeta_m)\simeq J_m=\Sph^m*F_m\simeq\Sigma^{m+1}F_m
\end{equation}
\cite[Theorem~5.4]{adamaszek2018metric}, where \(\Sigma^{m+1}\) is the
\((m+1)\)-fold unreduced suspension.  Because the hypotheses of
\Cref{thm:homological-coindex}---simple connectivity, finite CW type,
and vanishing mod-two homology---depend only on the underlying homotopy
type, these non-equivariant equivalences suffice to transfer them from
\(\Sigma^{m+1}F_m\).

Suspension shifts reduced homology, so the criterion gives odd maps
from \(\Sph^{m+4}\) to both spaces once \(H_1(F_m;\mathbb F_2)\) and
\(H_2(F_m;\mathbb F_2)\) vanish.  We compute the integral groups, which
we use again in \Cref{sec:connectivity-comparison}.

\begin{lemma}[Low-degree homology of \(F_m\)]
\label{lem:frame-homology}
For every \(m\ge2\),
\[
 H_1(F_m;\Z)\cong
 \begin{cases}
  \Z/3,&m=2,\\
  0,&m\ge3,
 \end{cases}
 \qquad
 H_2(F_m;\Z)\cong
 \begin{cases}
  \Z/3,&m=4,5,\\
  0,&m=2,3\text{ or }m\ge6.
 \end{cases}
\]
Consequently,
\[
 H_1(F_m;\mathbb F_2)=H_2(F_m;\mathbb F_2)=0.
\]
\end{lemma}

\begin{proof}
We treat \(m=2\) separately because the argument for \(m\ge3\) uses that \(A_{m+2}\) is perfect, which fails for \(A_4\).  In this case
\(F_2\cong\Sph^3/(2T)\), where the binary tetrahedral group \(2T\) is
the inverse image of \(A_4\) under the double cover \(\Sph^3\to\SO(3)\).
The group \(2T\) has abelianization \(\Z/3\)
\cite[Remark~5.6]{adamaszek2018metric}, so
\[
 H_1(F_2;\Z)\cong\pi_1(F_2)_{\mathrm{ab}}\cong\Z/3.
\]
Since \(F_2\) is a closed orientable \(3\)-manifold, Poincar\'e duality
and the universal coefficient theorem give
\[
 H_2(F_2;\Z)\cong H^1(F_2;\Z)
 \cong\operatorname{Hom}(H_1(F_2;\Z),\Z)=0.
\]

For \(m\ge3\), write \(N=m+2\ge5\) for the number of simplex vertices.
To compute \(H_2(F_m;\Z)\) from the fundamental group of \(F_m\), we use
a simply connected cover whose second homology also vanishes.
The spin group \(\Spin(m+1)\) is the simply connected double
cover of \(\SO(m+1)\).  If \(\widetilde A_N\) denotes the
inverse image of \(A_N\) under this cover, then the composite
\[
 \Spin(m+1)\longrightarrow\SO(m+1)\longrightarrow F_m
\]
is the universal covering map of \(F_m\), with deck group
\(\widetilde A_N\).

By \cite[Theorem~VI.4.17(1)]{mimura1991topology},
\(\pi_2(\Spin(m+1))=0\).  Simple connectivity and the Hurewicz
theorem therefore give \(H_2(\Spin(m+1);\Z)=0\).
For a group \(\Gamma\), write
\(H_i(\Gamma;\Z)=H_i(B\Gamma;\Z)\), where \(B\Gamma\)
is its classifying space.  Because the universal cover \(\Spin(m+1)\) has vanishing
second homology, Hopf's exact sequence for \(F_m\)
\cite[Theorem~F.1.4]{davis2008geometry} reduces to
\[
 0\longrightarrow H_2(F_m;\Z)
 \longrightarrow H_2(\widetilde A_N;\Z)\longrightarrow0.
\]
Since \(H_1(F_m;\Z)\) is the abelianization of the fundamental
group \(\widetilde A_N\), we obtain
\begin{equation}
\label{eq:frame-group-homology}
 H_1(F_m;\Z)\cong H_1(\widetilde A_N;\Z),
 \qquad
 H_2(F_m;\Z)\cong H_2(\widetilde A_N;\Z).
\end{equation}

It remains to compute the group homology
\(H_1(\widetilde A_N;\Z)\) and \(H_2(\widetilde A_N;\Z)\).
The central double cover
\(1\to\Z/2\to\widetilde A_N\to A_N\to1\)
relates these groups to the Schur multiplier of \(A_N\).
For \(N\ge5\), the group \(A_N\) is perfect and has a
universal central extension \(E_N\to A_N\).  Its kernel is
the Schur multiplier
\[
 M(A_N):=H_2(A_N;\Z),
\]
and \(E_N\) is superperfect:
\(H_1(E_N;\Z)=H_2(E_N;\Z)=0\)
\cite[Corollary~6.9.8]{weibel1994introduction}.
It suffices to write
the group \(\widetilde A_N\) as a quotient \(E_N/K_N\) by a central subgroup
\(K_N\).  Because \(E_N\) is superperfect, the five-term homology sequence then identifies \(H_2(\widetilde A_N;\Z)\) with \(K_N\) and makes \(H_1(\widetilde A_N;\Z)\) vanish.

Recall that
\(M(A_N)\cong\Z/6\) for \(N=6,7\) and
\(M(A_N)\cong\Z/2\) otherwise
\cite[Example~6.9.10]{weibel1994introduction}.
The subgroup \(K_N\) will be the kernel of a map from this
multiplier to the kernel \(\Z/2\) of \(\widetilde A_N\to A_N\), so if that map is
onto, \(K_N\) is \(\Z/3\) in the two exceptional cases and zero
otherwise.

To prove that the map is onto, we first show that this central extension
does not split.  Recall that \(A_N\) acts on
\(H=\mathbf1^\perp\subset\mathbb R^N\), where \(N=m+2\), by coordinate
permutations.
The permutation \(g=(12)(34)\) negates the orthonormal vectors
\[
 u=(e_1-e_2)/\sqrt2,\qquad v=(e_3-e_4)/\sqrt2
\]
and fixes their orthogonal complement in \(H\).
It is therefore rotation through \(\pi\) in their span.
In the Clifford model of the double cover \(\Spin(m+1)\to\SO(m+1)\), the product of two
orthonormal vectors \(u,v\) lifts the rotation through \(\pi\)
in their plane.  Thus the two lifts are \(\pm uv\).
Here \(uv\) denotes Clifford multiplication, with
\(u^2=v^2=-1\) and \(uv=-vu\), so
\[
 (uv)^2=-u^2v^2=-1.
\]
Both lifts consequently have order four.
A group-theoretic section would have to send the order-two
element \(g\) to an element whose square is the identity,
which is impossible.

Since \(\widetilde A_N\to A_N\) is a central extension of \(A_N\), the universal
property \cite[Theorem~6.9.5]{weibel1994introduction}
gives a homomorphism \(\phi_N:E_N\to\widetilde A_N\) over \(A_N\).
It maps the kernel \(M(A_N)\) of \(E_N\to A_N\) into the kernel
\(\Z/2\) of \(\widetilde A_N\to A_N\).  This restriction
\(M(A_N)\to\Z/2\) is nonzero: otherwise \(\phi_N\) would factor
through \(E_N/M(A_N)=A_N\) and define a section of \(\widetilde A_N\to A_N\).
Hence \(M(A_N)\to\Z/2\) is onto.  The image of \(\phi_N\) therefore
contains the central \(\Z/2\) and projects onto \(A_N\), so \(\phi_N\)
is onto.  An element of \(\ker\phi_N\) maps to the identity of \(A_N\),
so \(\ker\phi_N\) lies in the central subgroup \(M(A_N)\) and equals
\[
 K_N=\ker\bigl(M(A_N)\to\Z/2\bigr)
 \cong
 \begin{cases}
  \Z/3,&N=6,7,\\
  0,&N=5\text{ or }N\ge8.
 \end{cases}
\]
Thus \(\widetilde A_N\cong E_N/K_N\) with \(K_N\) central.  For
every \(N\ge5\) we use the five-term homology sequence of the central
extension
\(1\to K_N\to E_N\xrightarrow{\phi_N}\widetilde A_N\to1\)
\cite[Low Degree Terms~6.8.3]{weibel1994introduction}.
Since \(K_N\) is central in \(E_N\), the quotient \(\widetilde A_N\)
acts trivially on \(H_1(K_N;\Z)=K_N\). Its group of coinvariants is
therefore \(K_N\), and the sequence reads
\[
 H_2(E_N;\Z)\longrightarrow H_2(\widetilde A_N;\Z)
 \longrightarrow K_N
 \longrightarrow H_1(E_N;\Z)
 \longrightarrow H_1(\widetilde A_N;\Z)\longrightarrow0.
\]
Since \(H_1(E_N;\Z)=H_2(E_N;\Z)=0\), exactness implies
\(H_1(\widetilde A_N;\Z)=0\) and
\(H_2(\widetilde A_N;\Z)\cong K_N\).
Substituting the computed kernel \(K_N\) into
\eqref{eq:frame-group-homology} proves the integral formulas for
\(F_m\).
The mod-two formulas follow from the
universal coefficient theorem, since
\[
 (\Z/3)\otimes\mathbb F_2=0
 \qquad\text{and}\qquad
 \operatorname{Tor}^{\Z}_1(\Z/3,\mathbb F_2)=0.
\]

\end{proof}

\subsection{\texorpdfstring{At least four entries on the first plateau for \(m\ge 2\)}{At least four entries on the first plateau for m >= 2}}

We now combine \Cref{lem:frame-homology} with
\Cref{thm:homological-coindex}.

\begin{corollary}[Homological lower bound on the plateau width]
\label{thm:rips-spheres}
For every \(m\ge2\),
\[
 q_m\ge m+4.
\]
Consequently,
\[
 c_{m,m+\ell}=\zeta_m \qquad(m\ge2,\ 1\le\ell\le4).
\]
\end{corollary}

\begin{proof}
Let \(X\) be either \(J_m\) with its diagonal involution or
\(\VRm(\Sph^m;\zeta_m)\) with its induced involution.
The space \(F_m\) is a connected closed manifold, so
\(\Sigma^{m+1}F_m\) is simply connected and has finite CW type.
By \eqref{eq:aaf-model}, the same holds for \(X\), and
\[
 \widetilde H_i(X;\mathbb F_2)
 \cong \widetilde H_{i-m-1}(F_m;\mathbb F_2).
\]
The reduced group on the right vanishes in every degree below \(3\):
in negative degrees by convention, in degree zero because \(F_m\) is
connected, and in degrees one and two by \Cref{lem:frame-homology}.
It follows that
\[
 \widetilde H_i(X;\mathbb F_2)=0
 \qquad(0<i<m+4).
\]
Applied with \(n=m+4\) to \(X\),
\Cref{thm:homological-coindex} gives an odd map
\(\Sph^{m+4}\to X\), so both coindices are at least \(m+4\).
\Cref{thm:first-plateau-exact-cutoff} identifies both with \(q_m\)
and gives \(c_{m,m+\ell}=\zeta_m\) for \(1\le\ell\le4\).
\end{proof}

The restriction \(m\ge2\) is necessary: for \(m=1\), the first plateau has width two
(\Cref{ex:circle-row} and \cite[Theorem~5.1]{adams2022gromov}).

\subsection{Comparison with the classical connectivity bound}
\label{sec:connectivity-comparison}

We now compare \Cref{thm:rips-spheres} with the classical bound
\(\coind(X)\ge\conn(X)+1\)
\cite[Proposition~5.3.2(iv)]{matousek2003using}, where \(\conn(X)\) is
the supremum of the integers \(k\) for which \(X\) is \(k\)-connected.
For the simply connected thickening \(\VRm(\Sph^m;\zeta_m)\), the
degree of the first nonzero reduced integral homology group determines this bound.
Consequently the odd torsion in \Cref{lem:frame-homology} can weaken it.
To compare the two bounds, we first show that \(H_3(F_m;\mathbb F_2)\ne0\)
by proving that \(H_3(F_m;\Z)\) has positive rank.

For \(m\ge2\), let \(p:\SO(m+1)\to F_m\) be the quotient cover.
Its homological transfer
\[
 p^!:H_i(F_m;\Z)\longrightarrow H_i(\SO(m+1);\Z)
\]
sums the lifts of a chain over all sheets of the cover.
Every deck transformation is right translation by an element
of \(A_{m+2}\).  A path from that element to the identity in
the connected group \(\SO(m+1)\) defines a homotopy from the
translation to the identity, so deck transformations act trivially on
homology.  The cover has \(|A_{m+2}|\) sheets, so
\[
 p_*\circ p^!=|A_{m+2}|\,\id,
 \qquad
 p^!\circ p_*=\sum_{g\in A_{m+2}}g_*
                    =|A_{m+2}|\,\id.
\]

These identities make \(p_*\) an isomorphism over \(\mathbb Q\), in
which \(|A_{m+2}|\) is invertible
\cite[Section~3.G]{hatcher2002algebraic}.  The group
\(H_3(\SO(m+1);\Z)\) has a free summand
\cite[Proposition~3D.4]{hatcher2002algebraic}, so
\(H_3(F_m;\mathbb Q)\ne0\) and \(H_3(F_m;\Z)\) has positive rank.
The universal coefficient theorem then gives
\[
 H_3(F_m;\mathbb F_2)\ne0.
\]
By \eqref{eq:aaf-model}, the group
\(\widetilde H_{m+4}(\VRm(\Sph^m;\zeta_m);\mathbb F_2)\) is nonzero too, so
\(m+4\) is the largest source dimension supplied by
\Cref{thm:homological-coindex}.  The Hurwitz--Radon construction of
\Cref{thm:radon-hurwitz-c-plateau} exceeds it when \(R_m>4\), that is,
from \(m=7\) on.

The space \(\VRm(\Sph^m;\zeta_m)\) is simply connected and of finite CW
type, so by the Hurewicz theorem \(\conn(\VRm(\Sph^m;\zeta_m))+1\) is
the degree of its first nonzero reduced integral homology group.  By
\eqref{eq:aaf-model}, this degree is \(m+1\) more than the
corresponding degree for \(F_m\).  The classical bound then gives an
odd map from the sphere of that dimension:
\begin{center}
\begin{tabularx}{0.94\textwidth}{@{}cXccc@{}}
\toprule
\(m\) & first nonzero reduced integral homology of \(F_m\)
& connectivity bound & \Cref{thm:rips-spheres} & gain \\
\midrule
\(2\) & \(H_1(F_2)=\Z/3\)
& \(\Sph^{m+2}\) & \(\Sph^{m+4}\) & \(2\) \\
\(3\) & \(H_3(F_3)\) has positive rank
& \(\Sph^{m+4}\) & \(\Sph^{m+4}\) & \(0\) \\
\(4,5\) & \(H_2(F_m)=\Z/3\)
& \(\Sph^{m+3}\) & \(\Sph^{m+4}\) & \(1\) \\
\(m\ge6\) & \(H_3(F_m)\) has positive rank
& \(\Sph^{m+4}\) & \(\Sph^{m+4}\) & \(0\) \\
\bottomrule
\end{tabularx}
\end{center}
For \(m=2\), the gain of two dimensions gives
\(c_{2,5}=c_{2,6}=\zeta_2\), which answers the question of Adams et al.\
\cite[Remark~5.7]{adams2022gromov} recalled in
\Cref{sec:introduction}.

\section{Upper bounds and exact cutoffs}
\label{sec:geo-height}
\label{sec:exact-cutoffs}

In this section we bound \(q_m=\coind(J_m)\) from above.  Recall from
\Cref{sec:introduction} the characteristic class
\(\omega(X)\in H^1(X/C_2;\mathbb F_2)\) of the double cover
\(X\to X/C_2\) of a free \(C_2\)-space \(X\), and the Stiefel--Whitney
height \(\swh(X)\), the supremum of the \(j\ge0\) with
\(\omega(X)^j\ne0\).  The inequality
\begin{equation}
\label{eq:coindex-swh-index-sandwich}
 \coind(X)\leq\swh(X)
\end{equation}
of \cite[Section~8.3.2]{kozlov2008combinatorial} holds for every such
\(X\).  We reduce the height of \(J_m\) to that of \(F_m\)
(\Cref{prop:joined-height}) and bound the latter from above in terms of the binary expansion of \(m+2\) (\Cref{prop:simplex-moduli-binary-height}).  With the
lower bounds of \Cref{sec:geo-simplex-coindex,sec:homological-bound},
the resulting upper bound determines \(q_m\) for \(m=1,2,3,7\)
(\Cref{sec:geo-lowdim}).  For \(m=4\) it is not attained:
\(\omega(J_4)^9\ne0\), but a transfer argument excludes an odd map
\(\Sph^9\to J_4\) (\Cref{sec:geo-gap}).

\subsection{\texorpdfstring{Stiefel--Whitney height and bounds on \(q_m\)}{Stiefel-Whitney height and bounds on q(m)}}
\label{sec:geo-covering-class}
\label{sec:geo-binary-height}

We compute heights through vector bundles.  For a free \(C_2\)-space
\(X\), we use the associated real line bundle
\[
 \lambda(X):=X\times_{C_2}\mathbb R
 = (X\times\mathbb R)/\bigl((x,t)\sim(\tau x,-t)\bigr)
 \longrightarrow X/C_2,\qquad [x,t]\longmapsto[x],
\]
and for a real vector bundle \(E\) we write \(w_j(E)\) for its \(j\)th
Stiefel--Whitney class, with \(\mathbb F_2\)-coefficients.  The class \(w_1(\lambda(X))\) evaluates nontrivially on a loop in \(X/C_2\) exactly when lifting the loop to \(X\) exchanges the two sheets, so
\[
 \omega(X)=w_1(\lambda(X)).
\]

An odd map \(f:X\to Y\) between free \(C_2\)-spaces induces
\(\bar f:X/C_2\to Y/C_2\) with \(\bar f^{\,*}\omega(Y)=\omega(X)\),
because the double cover \(Y\to Y/C_2\) pulls back along \(\bar f\) to the double cover \(X\to X/C_2\).  Height
is therefore monotone under odd maps.  Applied to the odd maps
\(\Phi_m:J_m\to\VRm(\Sph^m;\zeta_m)\) and
\(\Psi_m:\VRm(\Sph^m;\zeta_m+\varepsilon_m)\to J_m\) of
\Cref{lem:critical-simplex-join-map,prop:near-critical-reverse-map},
monotonicity gives \(\swh(\VRm(\Sph^m;r))=\swh(J_m)\) for
\(\zeta_m\leq r\leq\zeta_m+\varepsilon_m\).  These thickenings thus
share with \(J_m\) both coindex and height.

By \Cref{thm:first-plateau-exact-cutoff} and
\eqref{eq:coindex-swh-index-sandwich},
\[
 q_m=\coind(J_m)\leq\swh(J_m),
\]
and we compute the right-hand side from \(\swh(F_m)\).

\begin{proposition}[Stiefel--Whitney height shift under joining with \(\Sph^m\)]
\label{prop:joined-height}
For every \(m\geq1\),
\begin{equation}
\label{eq:joined-height}
 \swh(J_m)=m+1+\swh(F_m).
\end{equation}
\end{proposition}

\begin{proof}
For any compact free \(C_2\)-space \(X\), Conner and Floyd showed that
suspension raises the Stiefel--Whitney height by one,
\(\swh(\Sph^0*X)=\swh(X)+1\) \cite{conner1960fixed} (see also
\cite[Proposition~4.3 and Remark~4.4]{fadell1978generalized}).  Since
\(\Sph^m\) with its antipodal involution is the \((m+1)\)-fold join of
\(\Sph^0\), iterating this identity \(m+1\) times for \(X=F_m\) yields
\eqref{eq:joined-height}. The same conclusion follows from the join
formula for free \(C_2\)-polyhedra in
\cite[Definition~2.2 and Theorem~2.4]{daneshpajouh2023hedetniemi}.
For \(C_2\), the invariant called the homological index there is the
Stiefel--Whitney height used here.
\end{proof}

It remains to bound \(\swh(F_m)\).  For \(N\ge3\), let \(s_2(N)\) be
the number of ones in the binary expansion of \(N\), and put
\[
 \kappa_{\mathrm{bin}}(N):=
 \min\left(
  \{N\}\cup
  \left\{j:
   N-s_2(N)<j<N,\quad
   \binom{N-1}{j}\equiv1\pmod2
  \right\}
 \right).
\]
The minimum is \(N\) exactly when \(N\) is a power of two; otherwise
\(j=N-1\) belongs to the second set.

\begin{proposition}[General bounds on \(\swh(F_m)\)]
\label{prop:simplex-moduli-binary-height}
For every \(m\geq1\),
\[
 R_m-1\leq\swh(F_m)\leq\kappa_{\mathrm{bin}}(m+2)-1.
\]
In particular,
\[
 \swh(F_1)=1,\qquad \swh(F_3)=3,\qquad \swh(F_7)=7.
\]
\end{proposition}

\Cref{app:binary-height-proof} proves the proposition, and we sketch
the upper bound.  Write \(N=m+2\) and \(u=\omega(F_m)\), and let
\(\xi_m\) be the rank-\((N-1)\) vector bundle over \(F_m/C_2\) whose
fiber over a pair \(\{P,-P\}\) consists of the real functions with sum
zero on the \(N\) vertex pairs \(\{p,-p\}\), \(p\in P\).  Let \(\widehat G_m\subset\SO(H)\) be the finite group of rotations preserving the unordered pair \(\{P_0,-P_0\}\) of reference simplices, so that \(F_m/C_2=\SO(H)/\widehat G_m\).  Because
the bundle \(\SO(H)\times_{\widehat G_m}H\to\SO(H)/\widehat G_m\)
associated to the defining action of \(\widehat G_m\) on \(H\) is trivial as a real vector bundle,
tensoring it with the line bundle \(\lambda(F_m)\)
associated to \(F_m\to F_m/C_2\) gives
\(\xi_m\cong\lambda(F_m)^{\oplus(N-1)}\) (\Cref{lem:frame-bundle-trivialization}).  With
\(w_1(\lambda(F_m))=u\), the Whitney product formula gives
\[
 w_j(\xi_m)=\binom{N-1}{j}u^j.
\]
A Sylow \(2\)-subgroup of \(\widehat G_m\) defines a cover of
\(F_m/C_2\) of odd degree.  This \(2\)-group permutes the \(N\) vertex
pairs in orbits whose sizes are powers of two, so there are at least
\(s_2(N)\) orbits.  On the cover, the functions with sum zero that are
constant on each orbit split off from the pullback of \(\xi_m\) a
trivial summand of rank at least \(s_2(N)-1\), whose complement has
rank at most \(N-s_2(N)\).  Pulling back to a cover of odd degree is
injective on mod-two cohomology; hence
\[
 w_j(\xi_m)=0\qquad\text{when }j>N-s_2(N),
\]
and for such \(j\) with an odd binomial coefficient, the two displayed
relations force \(u^j=0\).  If no such \(j<N\) is available, a separate
transfer argument gives \(u^N=0\).  Either way,
\(u^{\kappa_{\mathrm{bin}}(N)}=0\).

By Lucas's theorem \cite[Theorem~6.5.6]{sagan2020combinatorics},
\(\binom{N-1}{j}\) is odd precisely when every power of two appearing in the binary expansion of \(j\) also appears in that of \(N-1\).  For example, \(N=6\) has
\(s_2(N)=2\) and \(\binom55=1\), so \(\kappa_{\mathrm{bin}}(6)=5\) and
\(u^5=0\) for \(m=4\).

Combining \Cref{prop:joined-height,prop:simplex-moduli-binary-height}
with the Hurwitz--Radon and homological lower bounds for \(q_m\) gives
the following estimates.

\begin{corollary}[Two-sided bounds for the exact cutoff]
\label{cor:joined-coindex-bounds}
\label{cor:four-entry-plateau}
For every \(m\geq1\),
\begin{equation}
\label{eq:joined-coindex-bounds}
 m+R_m
 \leq q_m
 \leq \swh(J_m)=m+1+\swh(F_m)
 \leq m+\kappa_{\mathrm{bin}}(m+2).
\end{equation}
For \(m\ge2\), the lower bound improves to
\(q_m\ge m+\max\{4,R_m\}\).  In particular,
\[
 c_{m,m+\ell}=\zeta_m \qquad(m\ge2,\ 1\le\ell\le\max\{4,R_m\}).
\]
\end{corollary}

\begin{proof}
By \Cref{thm:first-plateau-exact-cutoff},
\(q_m=\coind(J_m)\).  The left inequality is the join
construction in the proof of \Cref{thm:radon-hurwitz-c-plateau}.
The middle inequality is
\(\coind(J_m)\leq\swh(J_m)\), followed by
\Cref{prop:joined-height}; the last inequality is
\Cref{prop:simplex-moduli-binary-height}.
For \(m\ge2\), \Cref{thm:rips-spheres} also gives
\(q_m\ge m+4\).  Combining the lower bounds and applying
\Cref{thm:first-plateau-exact-cutoff} proves the remaining assertions.
\end{proof}

\subsection{Exact cutoffs in dimensions one, two, three, and seven}
\label{sec:geo-lowdim}

The bounds of \Cref{cor:joined-coindex-bounds} determine the cutoffs
for \(m=1,2,3,7\): the Hurwitz--Radon lower bound is sharp for
\(m=1,3,7\) (\Cref{prop:easy-low-dimensional-cutoffs}), and the
homological lower bound for \(m=2\) (\Cref{thm:self-contained-m2-cutoff}).

\begin{proposition}[The cases \(m=1,3,7\)]
\label{prop:easy-low-dimensional-cutoffs}
One has
\[
 q_1=3,\qquad q_3=7,\qquad q_7=15.
\]
Consequently,
\[
\begin{array}{ll}
 c_{1,n}=\zeta_1& (2\leq n\leq3),\\
 c_{3,n}=\zeta_3& (4\leq n\leq7),\\
 c_{7,n}=\zeta_7& (8\leq n\leq15),
\end{array}
\]
whereas \(c_{1,n}>\zeta_1\) for \(n\geq4\),
\(c_{3,n}>\zeta_3\) for \(n\geq8\), and
\(c_{7,n}>\zeta_7\) for \(n\geq16\).
\end{proposition}

\begin{proof}
For \(m=1,3,7\), respectively,
\[
 (R_m,\swh(F_m))=(2,1),(4,3),(8,7).
\]
The lower and upper bounds in
\eqref{eq:joined-coindex-bounds} coincide and give the three values of
\(q_m\).  The cutoff statements follow from
\Cref{thm:first-plateau-exact-cutoff}.
\end{proof}

For \(m=2\), the six-dimensional quotient \(J_2/C_2\) already supplies
the matching upper bound directly, without requiring
\Cref{prop:simplex-moduli-binary-height}: together with the odd map
\(\Sph^6\to J_2\) from \Cref{thm:rips-spheres}, this pins the plateau cutoff to \(q_2=6\).

\begin{theorem}[The \(m=2\) cutoff and height]
\label{thm:self-contained-m2-cutoff}
For the join \(J_2:=\Sph^2*F_2\),
\[
 q_2=\coind(J_2)=6.
\]
Moreover,
\[
 \coind(F_2)=1,\qquad \swh(F_2)=3,\qquad
 \swh(J_2)=6.
\]
Hence
\[
 c_{2,3}=c_{2,4}=c_{2,5}=c_{2,6}=\zeta_2,
 \qquad
 c_{2,7}\geq\zeta_2+\varepsilon_2>\zeta_2.
\]
More generally,
\(c_{2,n}\geq\zeta_2+\varepsilon_2\) for every \(n\geq7\), where
\(\varepsilon_2\) is the constant supplied by
\Cref{thm:first-plateau-exact-cutoff}.
\end{theorem}

\begin{proof}
The \(m=2\) case of \Cref{thm:rips-spheres} gives
\(\coind(J_2)\ge6\).

The join \(J_2\) has a finite \(C_2\)-CW structure
of dimension six, since \(F_2\) is a compact three-manifold with
a smooth free involution.  Its quotient therefore has dimension six,
so \(\omega(J_2)^7=0\).  Consequently
\[
 6\leq\coind(J_2)
 \leq\swh(J_2)\leq6.
\]
\Cref{prop:joined-height} now gives
\(\swh(F_2)=6-3=3\), while
\Cref{thm:simplex-moduli-exact-coindex} gives \(\coind(F_2)=1\).
Finally, \Cref{thm:first-plateau-exact-cutoff} gives the asserted
thresholds and positive gap.
\end{proof}

\subsection{\texorpdfstring{Coindex and Stiefel--Whitney height of \(J_4\)}{Coindex and Stiefel-Whitney height of J4}}
\label{sec:geo-gap}

For \(m=4\), \Cref{cor:joined-coindex-bounds} gives
\[
 8\leq\coind(J_4)\leq\swh(J_4)\leq9.
\]
We show \(q_4=8\) although \(\swh(J_4)=9\): transfer excludes an odd map
\(\Sph^9\to J_4\) (\Cref{lem:transfer-obstruction}), while a separate
construction proves \(\omega(J_4)^9\ne0\)
(\Cref{prop:simplex-moduli-m4-height}).

\begin{theorem}[Coindex \(8\) and height \(9\) for \(J_4\)]
\label{thm:joined-m4-gap}
One has
\[
 q_4=\coind(J_4)=8<9=\swh(J_4).
\]
Consequently,
\[
 c_{4,5}=c_{4,6}=c_{4,7}=c_{4,8}=\zeta_4,
 \qquad
 c_{4,n}\geq\zeta_4+\varepsilon_4>\zeta_4\quad(n\geq9),
\]
where \(\varepsilon_4\) is supplied by
\Cref{thm:first-plateau-exact-cutoff}.
\end{theorem}

\paragraph{A homological obstruction at the height bound.}
We exclude an odd map \(\Sph^9\to J_4\) by combining the height bound
\(\omega(J_4)^{10}=0\) with the vanishing of
\(H_9(J_4;\mathbb Z_{(2)})\), where
\[
 \mathbb Z_{(2)}=\{r/s\in\mathbb Q:s\text{ is odd}\}
\]
denotes the integers localized at \(2\)
\cite[Section~10.9]{kirk2001lecture}.  We state the argument for every
free \(C_2\)-CW complex.

\begin{lemma}\label{lem:transfer-obstruction}
Let \(X\) be a free \(C_2\)-CW complex and let \(n\geq 1\). Suppose that \(\omega(X)^{n+1}=0\).
Then every odd map \(f:\Sph^n\to X\) induces a nonzero homomorphism
\[
  f^*:H^n(X;\mathbb F_2)\longrightarrow H^n(\Sph^n;\mathbb F_2).
\]
In particular, if
\[
  H_n(X;\mathbb Z_{(2)})=0,
\]
then there is no odd map \(\Sph^n\to X\).
\end{lemma}

The first assertion of \Cref{lem:transfer-obstruction} is due to Conner
and Floyd \cite[(4.6)]{conner1960fixed}; we include the transfer proof.
Its last step uses the coefficient map \(r/s\mapsto r\bmod2\), which
reduces a localized integral fundamental class modulo two.

\begin{proof}
Use \(\mathbb F_2\)-coefficients until the last paragraph.
For \(p:X\to\bar X=X/C_2\), let
\(\operatorname{tr}_p\) denote cohomological transfer, dual
to summing lifts of chains.  The Gysin sequence of the double
cover contains
\[
 H^n(X)\xrightarrow{\operatorname{tr}_p}H^n(\bar X)
        \xrightarrow{\smile\omega(X)}H^{n+1}(\bar X)
\]
\cite[p.~438]{hatcher2002algebraic}.
Cup product with \(\omega(X)\) sends \(\omega(X)^n\) to
\(\omega(X)^{n+1}=0\), so by exactness there is \(a\in H^n(X)\) with
\(\operatorname{tr}_p(a)=\omega(X)^n\).
An odd map \(f:\Sph^n\to X\) induces
\(\bar f:\mathbb{RP}^n\to\bar X\), and the antipodal cover
\(q:\Sph^n\to\mathbb{RP}^n\) is the pullback of \(p\).
Naturality of transfer and the identity
\(\bar f^{\,*}\omega(X)=\omega(\Sph^n)\) give
\[
 \operatorname{tr}_q(f^*a)
   =\bar f^{\,*}\operatorname{tr}_p(a)
   =\bar f^{\,*}\omega(X)^n=z^n\ne0,
\]
where \(z\) generates \(H^1(\mathbb{RP}^n;\mathbb F_2)\);
see \cite[Section~3.2 and Section~3.G]{hatcher2002algebraic}.
Thus \(f^*a\ne0\).

If \(H_n(X;\mathbb Z_{(2)})=0\), every continuous map
\(f:\Sph^n\to X\) sends the localized integral fundamental class
to zero.  Naturality of reduction modulo two gives
\(f_*[\Sph^n]_{\mathbb F_2}=0\).
For every \(b\in H^n(X;\mathbb F_2)\), the Kronecker pairing then gives
\[
 \langle f^*b,[\Sph^n]_{\mathbb F_2}\rangle
   =\langle b,f_*[\Sph^n]_{\mathbb F_2}\rangle=0.
\]
Since evaluation on the fundamental class detects
\(H^n(\Sph^n;\mathbb F_2)\), the map \(f^*\) is zero.  The first
assertion therefore excludes odd maps.
\end{proof}

\paragraph{Degree-four homology and the coindex.}
The vanishing of \(H_9(J_4;\mathbb Z_{(2)})\) reduces to the following degree-four
calculation.

\begin{lemma}[Vanishing of \(H_4(F_4;\mathbb Z_{(2)})\)]
\label{lem:frame-four-homology}
One has \(H_4(F_4;\mathbb Z_{(2)})=0\).
\end{lemma}

\Cref{app:frame-four-homology-proof} proves \Cref{lem:frame-four-homology}
using the Serre exact sequence for the classifying map of the universal covering \(\Spin(5)\to F_4\).

\begin{proof}[Coindex and cutoff assertions of \Cref{thm:joined-m4-gap}]
By \Cref{cor:joined-coindex-bounds}, \(\coind(J_4)\ge8\) and \(\swh(J_4)\le9\), so \(\omega(J_4)^{10}=0\).
By \Cref{lem:transfer-obstruction}, the vanishing of
\(H_9(J_4;\mathbb Z_{(2)})\) will imply \(\coind(J_4)\leq8\).
Since \(J_4\simeq\Sigma^5F_4\), the suspension isomorphism gives
\[
 H_9(J_4;\mathbb Z_{(2)})
 \cong H_4(F_4;\mathbb Z_{(2)}).
\]
The last group vanishes by \Cref{lem:frame-four-homology}.
Hence \(\coind(J_4)=8\), and the conclusions for \(c_{4,n}\) follow from
\Cref{thm:first-plateau-exact-cutoff}.
\end{proof}

\paragraph{The exact height and the strict gap.}
For \(m=4\), \Cref{prop:simplex-moduli-binary-height} leaves two
possible values for the height of \(F_4\):
\[
 3=R_4-1\leq\swh(F_4)
 \leq\kappa_{\mathrm{bin}}(6)-1=4.
\]
We show that the upper value holds.

\begin{proposition}[Exact Stiefel--Whitney height of \(F_4\)]
\label{prop:simplex-moduli-m4-height}
If \(u=\omega(F_4)\), then
\[
 u^4\ne0,
 \qquad
 u^5=0.
\]
In particular, \(\swh(F_4)=4\).
\end{proposition}

\Cref{app:frame-four-height-proof} proves \(u^4\ne0\) through a closed
four-manifold \(X\) with a free involution and odd maps
\(f:X\to F_4\) and \(g:X\to\Sph^4\).
By naturality, \(\bar f^{\,*}u=\omega(X)=\bar g^{\,*}\omega(\Sph^4)\).
Since \(\bar g\) has mod-two degree one,
\(\bar f^{\,*}u^4=\bar g^{\,*}\omega(\Sph^4)^4\ne0\).

\begin{proof}[Completion of the proof of \Cref{thm:joined-m4-gap}]
By \Cref{prop:simplex-moduli-m4-height}, \(\swh(F_4)=4\), so
\(\swh(J_4)=5+4=9\) by \Cref{prop:joined-height}.
With \(\coind(J_4)=8\), proved above, this is the strict gap.
\end{proof}

\paragraph{Low-dimensional summary.}
Together with \Cref{thm:joined-m4-gap}, the following corollary proves
\Cref{thm:geo-intro-lowdim}.

\begin{corollary}[Low-dimensional summary]
\label{cor:low-dimensional-cutoff-summary}
For \(m=1,2,3,4,7\), these invariants take the following values:
\[
\begin{array}{c|c|c|c|c|c}
 m&R_m&\coind(F_m)&\swh(F_m)&q_m&\swh(J_m)\\ \hline
 1&2&1&1&3&3\\
 2&2&1&3&6&6\\
 3&4&3&3&7&7\\
 4&4&3&4&8&9\\
 7&8&7&7&15&15
\end{array}
\]
In each row, \(c_{m,n}=\zeta_m\) exactly for
\(m+1\leq n\leq q_m\), and \(c_{m,n}>\zeta_m\) for
\(n\geq q_m+1\).
\end{corollary}

\begin{proof}
\Cref{thm:simplex-moduli-exact-coindex} computes \(\coind(F_m)\).  The
Stiefel--Whitney heights \(\swh(F_m)\) for \(m=1,3,7\) are in
\Cref{prop:simplex-moduli-binary-height}; the remaining
heights are in
\Cref{thm:self-contained-m2-cutoff,prop:simplex-moduli-m4-height}.
The heights \(\swh(J_m)\) follow from \Cref{prop:joined-height}.
The cutoffs are proved in
\Cref{prop:easy-low-dimensional-cutoffs,thm:self-contained-m2-cutoff,thm:joined-m4-gap},
and \Cref{thm:first-plateau-exact-cutoff} converts them into
the corresponding conclusions for \(c_{m,n}\).
\end{proof}

\section{\texorpdfstring{Upper bounds for \(c_{m,n}\) and lower bounds for the coindex of box complexes}{Upper bounds for c(m,n) and lower bounds for the coindex of box complexes}}
\label{sec:further-applications}

In this section we apply \Cref{thm:homological-coindex} to finite
complexes, whose homology is computable.  We obtain upper bounds on the thresholds from finite centrally symmetric subsets of \(\Sph^m\) (\Cref{cor:c-certificates}) and a lower bound for the coindex of suspensions and box complexes (\Cref{cor:suspensions-box}).

Let \(A\subset\Sph^m\) be a finite set with \(A=-A\), and let \(0<r<\pi\).
The measures supported on \(A\) with support diameter at most \(r\) form
\(K=\VRm(A;r)\), which is homeomorphic to the realization of the Rips
complex of \(A\) at scale \(r\) \cite[Proposition~6.2]{adamaszek2018metric}.
Because \(A=-A\), the inclusion is an odd map
\[
 K\hookrightarrow\VRm(\Sph^m;r).
\]
For \(n\ge m\), an odd map \(\Sph^n\to K\) therefore implies \(c_{m,n}\le r\).
\Cref{thm:homological-coindex} provides one under the following
conditions.

\begin{corollary}[Homological upper bounds on \(c_{m,n}\) from finite subsets]
\label{cor:c-certificates}
Let \(2\le m\le n\).  Suppose that \(A\subset\Sph^m\) is finite with \(A=-A\),
and let \(0<r<\pi\).  If \(K=\VRm(A;r)\) is simply connected and
\[
 \widetilde H_i(K;\mathbb F_2)=0\qquad(0<i<n),
\]
then \(c_{m,n}\le r\).
\end{corollary}

\begin{proof}
The space \(K\) is homeomorphic to the geometric realization of a finite simplicial complex, so it has
finite CW type.  Since \(n\ge m\ge2\), \Cref{thm:homological-coindex}
gives an odd map \(\Sph^n\to K\), which implies \(c_{m,n}\le r\).
\end{proof}

For the second application, let \(G\) be a finite loopless graph.  Its
box complex \(B_0(G)\) has two copies \(v^+\) and \(v^-\) of each
vertex.  A simplex is a set \(U^+\sqcup W^-\), where \(U\) and \(W\)
are disjoint sets of vertices, either of which may be empty, and every
vertex of \(U\) is adjacent to every vertex of \(W\).
Exchanging \(v^+\) and \(v^-\) defines the free involution
\cite[Section~3.1]{daneshpajouh2025box}.  For
example, if \(G\) consists of one edge with endpoints \(a,b\), then
\(B_0(G)\) is the four-cycle with successive vertices
\(a^+,b^+,a^-,b^-\); the involution is a half-turn.

For a \(C_2\)-complex \(K\) with involution \(\tau\), write \(\Sigma K\) for the unreduced suspension, with points \([x,t]\) for \(x\in K\) and \(-1\le t\le1\), and with the involution \([x,t]\mapsto[\tau x,-t]\), which exchanges the two cone points; set \(\Sigma\varnothing=\varnothing\).
Recall that \(\conn_{\mathbb F_2}(X)\) is the supremum of the integers \(d\)
with \(\widetilde H_i(X;\mathbb F_2)=0\) for \(-1\le i\le d\), and that
\(\conn_{\mathbb F_2}(\varnothing)=-2\) and \(\coind(\varnothing)=-1\).

\begin{corollary}[Suspensions and box complexes]
\label{cor:suspensions-box}
For every finite \(C_2\)-complex \(K\),
\[
 \coind(\Sigma K)
 \ge \conn_{\mathbb F_2}(\Sigma K)+1.
\]
Consequently, every finite loopless graph \(G\) satisfies
\[
 \coind(B_0(G))
 \ge \conn_{\mathbb F_2}(B_0(G))+1.
\]
\end{corollary}

The second assertion answers the question of Daneshpajouh and Meunier
\cite[Question~3]{daneshpajouh2025box} stated in
\Cref{sec:introduction}. If \(G\) has an edge, the first assertion with
\(K=B(G)\) gives the second because \(B_0(G)\simeq_{C_2}\Sigma B(G)\)
\cite[Theorem~3.1]{daneshpajouh2025box}.

\Cref{app:finite-certificates} explains how to check the hypotheses of \Cref{cor:c-certificates}, and \Cref{app:suspensions-box} proves \Cref{cor:suspensions-box},
including the cases where \(K\) is disconnected or empty, or \(G\) has no edges.

\section{Open questions}
\label{sec:open-questions}

Our results determine the first plateau cutoff \(q_m=\coind(J_m)\) for
\(m\in\{1,2,3,4,7\}\) and establish a positive gap
\(c_{m,q_m+1}>\zeta_m\), leaving several natural questions:
\begin{enumerate}[label=\textbf{\arabic*.},leftmargin=2em,itemsep=0.4em]
 \item Determine the cutoff \(q_m\) for \(m\notin\{1,2,3,4,7\}\).
 The first unknown exact plateau values are \(q_5\) and \(q_6\).
 These are the largest source dimensions \(n\) for which \(c_{5,n}=\zeta_5\)
 and \(c_{6,n}=\zeta_6\), respectively. Here \(R_5=R_6=4\),
 \(\kappa_{\mathrm{bin}}(7)=6\), and \(\kappa_{\mathrm{bin}}(8)=8\), so
 \Cref{cor:joined-coindex-bounds} gives
 \[
  9\le q_5\le11,
  \qquad
  10\le q_6\le14.
 \]
 \item For which \(m\) is \(\coind(J_m)<\swh(J_m)\)?  Among the
 dimensions \(m=1,2,3,4,7\), this happens only for \(m=4\)
 (\Cref{cor:low-dimensional-cutoff-summary}).
 \item How fast does the plateau width \(q_m-m\) grow?  For
 \(m\ge2\), \Cref{cor:joined-coindex-bounds} places it between
 \(\max\{4,R_m\}=2\log_2(m+1)+O(1)\) and
 \(\kappa_{\mathrm{bin}}(m+2)\le m+2\).
 \item Determine the first threshold after the plateau,
 \(c_{m,q_m+1}\), or give an explicit lower bound for
 \(c_{m,q_m+1}-\zeta_m\).  The proof of \Cref{thm:geo-intro-cutoff}
 obtains \(\varepsilon_m\) by compactness and gives no explicit value.
 For \(m=1\), the answer is \(c_{1,4}=4\pi/5\) (\Cref{ex:circle-row});
 for \(m=2\), Adams et al.\ give the explicit bound
 \(c_{2,7}\ge\arccos(-1/\sqrt5)\) \cite[Remark~5.7]{adams2022gromov}.
\end{enumerate}

\appendix
\crefalias{section}{appendix}
\crefalias{subsection}{appendix}
\crefname{appendix}{appendix}{appendices}
\Crefname{appendix}{Appendix}{Appendices}

\section{Height bounds and the dimension-four calculations}
\label{app:height-cutoff-proofs}

In this appendix we prove three results of \Cref{sec:geo-height}.
\Cref{app:binary-height-proof} proves the general height bounds of \Cref{prop:simplex-moduli-binary-height}.
For \(m=4\), the join formula of \Cref{prop:joined-height} then gives
\(\swh(J_4)=5+\swh(F_4)\le9\), so \(\omega(J_4)^{10}=0\).
\Cref{app:frame-four-homology-proof} proves
\(H_4(F_4;\mathbb Z_{(2)})=0\).
Since \(J_4\simeq\Sigma^5 F_4\), the suspension isomorphism gives
\(H_9(J_4;\mathbb Z_{(2)})=0\) as well.  Together with \(\omega(J_4)^{10}=0\),
this vanishing rules out an odd map \(\Sph^9\to J_4\) by \Cref{lem:transfer-obstruction}.
\Cref{app:frame-four-height-proof} proves \(\omega(F_4)^4\ne0\), which
gives \(\swh(J_4)=9\).

\subsection{\texorpdfstring{Proof of the general bounds on \(\swh(F_m)\)}{Proof of the general bounds on swh(F\_m)}}
\label{app:binary-height-proof}

In this subsection we prove \Cref{prop:simplex-moduli-binary-height}.
Its upper bound amounts to \(u^{\kappa_{\mathrm{bin}}(m+2)}=0\) for
\(u=\omega(F_m)\), the characteristic class of the double cover
\(F_m\to F_m/C_2\). The action on the simplex vertices defines a vector
bundle that we identify with a direct sum of copies of the associated
real line bundle \(\lambda(F_m)\). We then show which of the higher
Stiefel--Whitney classes of this sum must vanish.

\begin{lemma}[Bundle associated to the defining representation]
\label{lem:frame-bundle-trivialization}
Let \(\Gamma\leq\SO(V)\) be finite, where \(V\) is a
\(D\)-dimensional Euclidean space.  The bundle over
\(\SO(V)/\Gamma\) associated to the defining representation is
trivial.  If \(\chi:\Gamma\to\{\pm1\}\) is a character and
\(\rho(g)=\chi(g)g\), then the bundle associated to \(\rho\)
is \(\lambda_\chi^{\oplus D}\), where \(\lambda_\chi\) is the
line bundle associated to \(\chi\).
\end{lemma}

\begin{proof}
The vector bundle associated to the defining representation of
\(\Gamma\) on \(V\) has the trivialization
\[
 \SO(V)\times_\Gamma V\longrightarrow(\SO(V)/\Gamma)\times V,
 \qquad [g,v]\longmapsto(g\Gamma,gv).
\]
The formula respects \((g\gamma,v)\sim(g,\gamma v)\) and is a
linear isomorphism on each fiber.  The representation \(\rho\) is
the defining representation tensored with \(\chi\).  Associated
bundles preserve tensor products
\cite[Section~1.1]{hatcher2003vector}, so twisting
this trivial rank-\(D\) bundle by \(\chi\) gives
\(\lambda_\chi^{\oplus D}\).
\end{proof}

\paragraph{The double cover as a homogeneous space.}
Recall from
\Cref{app:first-regular-simplex-plateau} that
\(H=\mathbf1^\perp\subset\mathbb R^{m+2}\), \(P_0\subset\Sph(H)\)
is the standard regular simplex, \(S_{m+2}\) acts by permuting its vertices through \(\sigma_m:S_{m+2}\to\Orth(H)\),
and \(G_m=\sigma_m(A_{m+2})\) is its stabilizer in \(\SO(H)\).

Passing to \(F_m/C_2\) replaces \(P_0\) by the unordered pair
\(\{P_0,-P_0\}\), whose stabilizer in \(\SO(H)\) is
\[
 \widehat G_m=\{\varepsilon\sigma_m(\pi):
     \varepsilon\in\{\pm1\},\ \pi\in S_{m+2},\
     \det(\varepsilon\sigma_m(\pi))=1\}.
\]
Indeed, every symmetry of \(P_0\) permutes its vertices, and every
orthogonal map taking \(P_0\) to \(-P_0\) is the negative of one.
The action of \(\widehat G_m\) on this pair has kernel \(G_m\), so
\begin{equation}
\label{eq:simplex-cover-homogeneous-spaces}
 F_m=\SO(H)/G_m,\qquad
 F_m/C_2=\SO(H)/\widehat G_m,\qquad
 \widehat G_m/G_m\cong C_2.
\end{equation}
The involution \(P\mapsto-P\) is therefore the deck
transformation of this double cover.

The condition \(\det(\varepsilon\sigma_m(\pi))=1\) reads
\(\varepsilon^{m+1}=\operatorname{sgn}(\pi)\), because
\(\det\sigma_m(\pi)=\operatorname{sgn}(\pi)\) and \(\dim H=m+1\).
Hence
\begin{equation}
\label{eq:simplex-signed-stabilizer}
 \widehat G_m=
 \begin{cases}
  \sigma_m(A_{m+2})\times\langle-I_H\rangle,&m\text{ odd},\\
  \{\operatorname{sgn}(\pi)\sigma_m(\pi):\pi\in S_{m+2}\}
       \cong S_{m+2},&m\text{ even}.
 \end{cases}
\end{equation}
The representations in this description are faithful, since a
permutation fixing \(H\) pointwise also fixes \(\mathbb R\mathbf1\),
and \(-I_H\) does not preserve \(P_0\).  Write
\(\vartheta_m:\widehat G_m\to\{\pm1\}\) for the quotient character
with kernel \(G_m\).  This character defines the real line bundle
\(\lambda(F_m)\) associated to the double cover \(F_m\to F_m/C_2\),
whose deck involution is \(P\mapsto-P\).

\paragraph{A direct sum of copies of \(\lambda(F_m)\).}
Put \(N=m+2\).  For \(h\in\widehat G_m\), the map
\(\rho_m(h)=\vartheta_m(h)h\) permutes the simplex vertices:
if \(h=\varepsilon\sigma_m(\pi)\), then \(h\) maps \(P_0\) to
\(\varepsilon P_0\), so \(\vartheta_m(h)=\varepsilon\) and
\(\rho_m(h)=\sigma_m(\pi)\).
The associated rank-\((N-1)\) bundle is
\[
 \xi_m:=\SO(H)\times_{\widehat G_m,\rho_m}H
 \longrightarrow F_m/C_2=\SO(H)/\widehat G_m.
\]
\Cref{lem:frame-bundle-trivialization} with \(\Gamma=\widehat G_m\)
and \(\chi=\vartheta_m\) gives \(\xi_m\cong\lambda(F_m)^{\oplus(N-1)}\).

All cohomology in this subsection has \(\mathbb F_2\)-coefficients.
For a real vector bundle \(\xi\), write
\[
 w(\xi):=1+w_1(\xi)+w_2(\xi)+\cdots
\]
for its total Stiefel--Whitney class.  We use the Whitney product formula
throughout; in particular,
\[
 w(\lambda^{\oplus k})=(1+w_1(\lambda))^k
\]
for a real line bundle \(\lambda\).  See
\cite[Chapters~4 and~10]{milnor1974characteristic} for these conventions.

Since \(u=w_1(\lambda(F_m))\), we obtain
\begin{equation}
\label{eq:binary-associated-bundle-classes}
 w(\xi_m)=(1+u)^{N-1},\qquad
 w_j(\xi_m)=\binom{N-1}{j}u^j
 \quad(0\leq j\leq N-1).
\end{equation}
Thus \(u^j=0\) whenever \(w_j(\xi_m)=0\) and \(\binom{N-1}{j}\) is odd.
By definition, \(\kappa_{\mathrm{bin}}(N)\) is the least \(j\) with
\(N-s_2(N)<j<N\) and \(\binom{N-1}{j}\) odd, where \(s_2(N)\) is the
number of ones in the binary expansion of \(N\).  If there is no such
\(j\), which happens exactly when \(N\) is a power of two, then
\(\kappa_{\mathrm{bin}}(N)=N\).

\begin{proof}[Proof of \Cref{prop:simplex-moduli-binary-height}]
The odd map \(\Sph^{R_m-1}\to F_m\) of
\Cref{thm:simplex-moduli-exact-coindex} gives the lower bound
\(R_m-1\leq\swh(F_m)\), because an odd map from \(\Sph^n\) forces
\(\omega(F_m)^n\ne0\).
For the upper bound, we prove
\(\omega(F_m)^{\kappa_{\mathrm{bin}}(m+2)}=0\).

Write \(\bar F_m:=F_m/C_2=\SO(H)/\widehat G_m\).  We work with the bundle
\(\xi_m\cong\lambda(F_m)^{\oplus(N-1)}\) over \(\bar F_m\), whose
classes are given by
\eqref{eq:binary-associated-bundle-classes}.

\paragraph{Case 1. \(\kappa_{\mathrm{bin}}(N)<N\).}
Choose a Sylow $2$-subgroup $Q\leq \widehat G_m$ and consider the
finite covering
\[
 p_Q:\SO(H)/Q
 \longrightarrow
 \SO(H)/\widehat G_m=\bar F_m.
\]
The covering has odd degree \(d=[\widehat G_m:Q]\), because \(Q\) is a
Sylow \(2\)-subgroup.  With \(\mathbb F_2\)-coefficients, its
transfer therefore satisfies
\[
 \operatorname{tr}_{p_Q}\circ p_Q^*
   =d\,\id=\id
\]
\cite[Section~3.G, p.~321]{hatcher2002algebraic}.
Consequently,
\[
 p_Q^*:H^*(\bar F_m;\mathbb F_2)
      \longrightarrow H^*(\SO(H)/Q;\mathbb F_2)
\]
is injective, and it suffices to prove that \(w_j(p_Q^*\xi_m)=0\) for every \(j>N-s_2(N)\).

Consider the action of $Q$ on $\{1,\ldots,N\}$ through the
coordinate permutations defining $\rho_m|_Q$, and let
$O_1,\ldots,O_t$ be its orbits. By the orbit--stabilizer formula,
each $|O_i|$ is a power of two. Hence
\[
 N=\sum_{i=1}^t |O_i|
 \qquad\Longrightarrow\qquad
 t\geq s_2(N).
\]
Indeed, repeatedly combining two equal powers of two into the next
power converts this sum into the binary expansion of $N$, without
increasing the number of summands.

These orbits determine the vectors fixed by $\rho_m(Q)$: such a
vector has constant coordinates on each
$O_i$. Writing these constants as $c_1,\ldots,c_t$, the condition
that the vector belong to $H$ is the single real linear equation
\[
 \sum_{i=1}^t |O_i|c_i=0.
\]
Thus the fixed subspace
\(W:=H^{\rho_m(Q)}\) has dimension \(t-1\).
The orthogonal splitting \(H=W\oplus W^\perp\) is
\(\rho_m(Q)\)-invariant.  Since \(Q\) acts trivially on \(W\),
the pullback bundle splits as
\[
 p_Q^*\xi_m
 \cong\SO(H)\times_{Q,\rho_m|_Q}(W\oplus W^\perp)
 \cong\underline{\mathbb R}^{\,t-1}\oplus\nu,
\]
where \(\nu:=\SO(H)\times_{Q,\rho_m|_Q}W^\perp\) has rank
\(N-t\leq N-s_2(N)\).  Since the Stiefel--Whitney classes of
\(\nu\) vanish above its rank, the Whitney product formula gives
\[
 w_j(p_Q^*\xi_m)=w_j(\nu)=0
 \qquad\text{for every }j>N-s_2(N).
\]
By naturality and the injectivity of $p_Q^*$, it follows that
\[
 w_j(\xi_m)=0
 \qquad\text{for every }j>N-s_2(N).
\]

In the reduced permutation representation of \(S_N\), indexed by
the partition \((N-1,1)\), the subspace fixed by a Sylow \(2\)-subgroup
has dimension \(s_2(N)-1\) \cite[Section~8, Theorem~8.3]{bhalerao2026stiefel},
by a result of Giannelli and Volpato. Thus the Stiefel--Whitney classes
in degrees \(j>N-s_2(N)\) vanish on restriction to this subgroup.
Its index is odd, so restriction is injective in mod-two cohomology and
these classes vanish on \(BS_N\). The map \(F_m/C_2\to BS_N\) classifies
the \(N\)-sheeted covering whose fiber over \(\{P,-P\}\) consists of the
antipodal pairs \(\{p,-p\}\) with \(p\in P\). Pulling back the bundle
associated to the reduced permutation representation gives \(\xi_m\).

Now put $j=\kappa_{\mathrm{bin}}(N)<N$. By definition,
\[
 j>N-s_2(N),
 \qquad
 \binom{N-1}{j}\equiv1\pmod2.
\]
The first condition gives \(w_j(\xi_m)=0\).  Since
$w_j(\xi_m)=\binom{N-1}{j}u^j$ with an odd coefficient, we obtain
\[
 0=w_j(\xi_m)=u^j.
\]
This proves $u^{\kappa_{\mathrm{bin}}(N)}=0$ in this case.

\paragraph{Case 2. \(N\) is a power of two.}
Here \(s_2(N)=1\), so the preceding
vanishing bound applies only above the rank \(N-1\) of
\(\xi_m\).
We use the cover whose fiber over \(\{P,-P\}\) consists of the choices
of two of its \(N\) antipodal vertex pairs \(\{p,-p\}\), \(p\in P\).
Since \(N=m+2\ge3\) is a power of two, \(N\ge4\) and \(m=N-2\) is
even.

For even \(m\), \eqref{eq:simplex-signed-stabilizer}
gives the identification
\[
 S_N\xrightarrow{\;\cong\;}\widehat G_m,
 \qquad
 \pi\longmapsto\operatorname{sgn}(\pi)\sigma_m(\pi).
\]
Under this identification, \(\rho_m=\sigma_m\) is the reduced
permutation representation of \(S_N\) on \(H\). The character defining
\(\lambda(F_m)\) is the sign character \(\operatorname{sgn}:S_N\to\{\pm1\}\).

Let $K\leq\widehat G_m$ correspond to the
subgroup of $S_N$ preserving the unordered pair $\{1,2\}$. Thus
\[
 K\cong
 S_{\{1,2\}}\times S_{\{3,\ldots,N\}}
 \cong S_2\times S_{N-2}.
\]
Consider the covering
\[
 p_K:\SO(H)/K
 \longrightarrow
 \SO(H)/\widehat G_m=\bar F_m.
\]
Its sheets correspond to the unordered pairs of coordinate indices.

This covering has degree \(\binom N2\), which is even
because \(N\ge4\) is a power of two.
Thus the injectivity argument from Case~1 does not apply.
Instead, a nonzero vector in \(H\) whose coordinates are constant on \(\{1,2\}\) and on \(\{3,\ldots,N\}\) gives \(p_K^*(u^{N-1})=0\).
Under \(\rho_m\), each element of \(K\) acts on the line
\(\R(e_1-e_2)\) by the sign of its permutation of \(\{1,2\}\). The
associated line bundle gives a class \(a\) with \(\operatorname{tr}_{p_K}(a)=u\).
The projection formula then gives \(u^N=0\).

First, we claim that $p_K^*(u^{N-1})=0$. The nonzero vector
\[
 v=(N-2,N-2,-2,\ldots,-2)\in H
\]
is constant on the pair \(\{1,2\}\) and on its complement, so it is
fixed by $\rho_m(K)$. Hence
\[
 gK\longmapsto[g,v]
\]
defines a nowhere-zero section of
\[
 p_K^*\xi_m
 \cong
 \SO(H)\times_{K,\rho_m|_K}H.
\]
This section splits \(p_K^*\xi_m\) as a direct sum of a trivial line
bundle and a bundle of rank \(N-2\). The Whitney product formula gives
\(w_{N-1}(p_K^*\xi_m)=0\). Since \(w_{N-1}(\xi_m)=u^{N-1}\) by
\eqref{eq:binary-associated-bundle-classes}, naturality gives
\[
 p_K^*(u^{N-1})=w_{N-1}(p_K^*\xi_m)=0.
\]

Next, we find a class $a$ with $\operatorname{tr}_{p_K}(a)=u$, where
$\operatorname{tr}_{p_K}:H^1(\SO(H)/K;\mathbb F_2)\rightarrow H^1(\SO(H)/\widehat G_m;\mathbb F_2)$
is the transfer homomorphism \cite[Section~3.G, p.~321]{hatcher2002algebraic}.
The class comes from the line $\mathbb R(e_1-e_2)\subset H$, which is
also invariant under $\rho_m(K)$. Define
\[
 a:=
 w_1\!\left(
   \SO(H)\times_K\mathbb R(e_1-e_2)
 \right)
 \in H^1(\SO(H)/K;\mathbb F_2),
\]
where the $K$-action on the line is induced by $\rho_m$.
An element of $K$ acts by $-1$ on this line (via \(\rho_m\)) exactly when it
interchanges $1$ and $2$, so $a$ is the characteristic class
of the double cover \(\SO(H)/K_0\to\SO(H)/K\) obtained by ordering the pair \(\{1,2\}\), where \(K_0\leq K\) is the index-\(2\) subgroup fixing \(1\) and \(2\) individually.

Degree-one cohomology classes are determined by their values on
loops, so to verify \(\operatorname{tr}_{p_K}(a)=u\) we compare the
values of both classes on a based loop $\gamma$ in $\bar F_m$.
Let $\pi\in S_N$ be the monodromy of $\gamma$ in the covering
$\SO(H)\to\bar F_m$. Label the points in the fiber of \(p_K\) over the basepoint \(I_H\widehat G_m\) by the pairs $\{i,j\}$, with $i<j$, and choose the
increasing ordering $(i,j)$ as the reference point in the double cover \(\SO(H)/K_0\to\SO(H)/K\) over \(\{i,j\}\). Transport along
$\gamma$ sends this ordering to $(\pi(i),\pi(j))$. Relative to
the increasing ordering at the endpoint, it is reversed
exactly when $\pi(i)>\pi(j)$.

The transfer is dual to the chain map that sums all lifts of
a singular simplex \cite[Section~3.G, p.~321]{hatcher2002algebraic}.
The individual lifts of $\gamma$ need not be loops.  They concatenate along each orbit of \(\pi\) on unordered pairs into closed loops in \(\SO(H)/K\); their sum is therefore a cycle.  Around each such loop, the monodromy of the double cover \(\SO(H)/K_0\to\SO(H)/K\) is the parity of the number of reversals along that orbit, so evaluating \(a\) on this cycle counts the reversals found above:
\[
 \bigl\langle\operatorname{tr}_{p_K}(a),[\gamma]\bigr\rangle
 =
 \#\bigl\{(i,j):
       1\leq i<j\leq N,\ \pi(i)>\pi(j)
   \bigr\}
 \pmod2.
\]
The right-hand side is the parity of the number of inversions
of $\pi$.  It equals
$\langle u,[\gamma]\rangle$, because the monodromy of
\(\lambda(F_m)\) around \(\gamma\) is \(\operatorname{sgn}(\pi)\).  Therefore
$\operatorname{tr}_{p_K}(a)=u$.

Finally, the projection formula for transfer gives
\[
 \operatorname{tr}_{p_K}(p_K^*x\smile y)
 =
 x\smile\operatorname{tr}_{p_K}(y).
\]
Applying this with
$x=u^{N-1}$ and $y=a$, and using \(\operatorname{tr}_{p_K}(a)=u\) and
\(p_K^*(u^{N-1})=0\), we conclude that
\[
 \begin{aligned}
 u^N
 &=
 u^{N-1}\smile\operatorname{tr}_{p_K}(a)\\
 &=
 \operatorname{tr}_{p_K}\bigl(p_K^*(u^{N-1})\smile a\bigr)=0.
 \end{aligned}
\]
Since $\kappa_{\mathrm{bin}}(N)=N$ in this case, this is the
required vanishing.

In both cases, \(u^{\kappa_{\mathrm{bin}}(N)}=0\), proving the
upper bound. Finally, \(\kappa_{\mathrm{bin}}(3)=2\),
\(\kappa_{\mathrm{bin}}(5)=4\), and
\(\kappa_{\mathrm{bin}}(9)=8\), so for \(m=1,3,7\) the upper bound
equals the lower bound \(R_m-1\), which is the exact coindex.  This
gives the three stated equalities.
\end{proof}

\subsection{\texorpdfstring{Degree-four homology of \(F_4\)}{Degree-four homology of F4}}
\label{app:frame-four-homology-proof}

\begin{proof}[Proof of \Cref{lem:frame-four-homology}]
We compute \(H_4(F_4;\mathbb Z_{(2)})\) from the universal covering \(\Spin(5)\to F_4\).
Let \(G=\widetilde A_6\) be the inverse image of \(A_6\)
under \(\Spin(5)\to\SO(5)\).
The proof of \Cref{lem:frame-homology}
identifies \(F_4\cong\Spin(5)/G\) and proves
\(H_1(G;\mathbb Z)=0\).
The classifying map \(F_4\to BG\) of this principal \(G\)-cover gives the
homotopy fiber sequence
\[
 \Spin(5)\longrightarrow F_4\longrightarrow BG
\]
\cite[Theorem~8.22 and Lemma~8.23]{kirk2001lecture}.
Its monodromy acts on \(\Spin(5)\) by translations.
Each translation is homotopic to the identity, because
\(\Spin(5)\) is connected.  The action on the integral homology of the
fiber is therefore trivial.

Using \(\Spin(5)\cong\mathrm{Sp}(2)\), the standard homology calculation
gives \(H_i(\Spin(5);\mathbb Z)=0\) for \(i=1,2,4\)
\cite[p.~435]{hatcher2002algebraic}. By the proof of
\Cref{lem:frame-homology}, \(G\) is a nonsplit central double cover of
\(A_6\). Hence \(G\cong 2.A_6\cong\mathrm{SL}_2(9)\)
\cite[p.~4]{conway1985atlas} \cite[pp.~53 and 97--98]{serre2016topics},
and \(H_4(BG;\mathbb Z_{(2)})=0\)
\cite[Corollary~3.3]{hutchinson2013bloch}.

Since \(H_1(BG;\mathbb Z)=0\) and the fiber has vanishing integral
homology in degrees one and two, the Serre exact sequence applies
through degree \(2+3-1=4\) \cite[Theorem~9.15]{kirk2001lecture}.
Localizing at \(2\) preserves exactness and gives
\[
 H_4(\Spin(5);\mathbb Z_{(2)})
 \longrightarrow H_4(F_4;\mathbb Z_{(2)})
 \longrightarrow H_4(BG;\mathbb Z_{(2)}).
\]
Both outer groups vanish, so \(H_4(F_4;\mathbb Z_{(2)})=0\).
\end{proof}

\subsection{\texorpdfstring{Exact Stiefel--Whitney height of \(F_4\)}{Exact Stiefel--Whitney height of F4}}
\label{app:frame-four-height-proof}

\begin{proof}[Proof of \Cref{prop:simplex-moduli-m4-height}]
Use \(\mathbb F_2\)-coefficients and write
\(u=\omega(F_4)\).  \Cref{prop:simplex-moduli-binary-height} gives \(u^5=0\), because
\(\kappa_{\mathrm{bin}}(6)=5\).  It remains to prove \(u^4\ne0\).  We construct a closed connected
\(4\)-manifold \(X\) with a free involution and odd maps
\[
 F_4\xleftarrow{\ f\ }X\xrightarrow{\ g\ }\Sph^4
\]
such that \(\bar g:X/C_2\to\mathbb{RP}^4\) has mod-two degree one.
The two pullbacks \(\bar f^{\,*}\omega(F_4)\) and
\(\bar g^{\,*}\omega(\Sph^4)\) both equal \(\omega(X)\) by naturality. Hence
\[
 \bigl\langle\bar f^{\,*}u^4,[X/C_2]\bigr\rangle
 =\bigl\langle\bar g^{\,*}v^4,[X/C_2]\bigr\rangle
 =\deg_2(\bar g)=1,
\]
where \(v=\omega(\Sph^4)\) and
\(\langle v^4,[\mathbb{RP}^4]\rangle=1\).
Thus \(u^4\ne0\).

Realize the target \(\Sph^4\) as the unit sphere in the
five-dimensional Euclidean space of real symmetric
\(3\times3\) matrices of trace zero, with
\(\langle A,B\rangle=\operatorname{tr}(AB)\).
The spectral theorem writes a matrix on this sphere as
\[
 A=M\operatorname{diag}(c_1,c_2,c_3)M^{\mathsf T},
 \qquad
 c_1+c_2+c_3=0,\qquad c_1^2+c_2^2+c_3^2=1,
\]
with \(M\in\SO(3)\).
The triples \((c_1,c_2,c_3)\) satisfying these two equations form a circle.
A point of \(\SO(3)\times\Sph^1\) specifies an oriented orthonormal
eigenbasis (the columns of \(M\)) and the eigenvalue \(c_i\) assigned to
its \(i\)th vector.

A matrix with distinct eigenvalues has \(24\) representatives in this
parameter space: six orderings of the eigenvalues times four
orientation-preserving sign choices for the eigenvectors.
The \(48\) parameter points over its projective class \([A]\) fall into
three orbits of size \(16\) under the action in Step~3. Step~4 exhibits
a regular value of \(\bar g\) with three preimages, so \(\deg_2(\bar g)=1\).

To carry a family of regular simplices across the same quotient, we
construct in Step~1 a simplex \(P_V\) and a base diagonal matrix \(b_1\)
that transform with the same sign under the symmetries analyzed in
Step~2.

\paragraph{Step 1. A model of $H$ and one regular simplex.}
Let $V$ be the space of trace-zero symmetric $3\times3$ matrices introduced above, and let $\Sph(V)$ be its unit sphere. Then $\dim V=5$, the dimension of
\(H\) for \(m=4\). The group $\SO(3)$ acts
on $V$ by
\[
  \psi(M)A:=MAM^{\mathsf T}\qquad (M\in\SO(3),\ A\in V).
\]
Each $\psi(M)$ is an isometry of $V$, and $\psi(M)\in\SO(V)$
because $\SO(3)$ is connected.  Let $V_{\mathrm{diag}}\subset V$ be the
plane of diagonal matrices; its orthogonal complement $V_{\mathrm{diag}}^{\perp}$
consists of the matrices
in $V$ with zero diagonal. Let $e_1,e_2,e_3$ be the standard basis of $\mathbb R^3$ and $E_{ij}=e_ie_j^{\mathsf T}$ the matrix units, and put
\begin{align*}
  \mathsf D_1&:=E_{22}-E_{33}, & \mathsf D_2&:=E_{33}-E_{11}, & \mathsf D_3&:=E_{11}-E_{22},\\
  \mathsf S_1&:=E_{23}+E_{32}, & \mathsf S_2&:=E_{13}+E_{31}, & \mathsf S_3&:=E_{12}+E_{21}.
\end{align*}
Thus $\mathsf D_i\in V_{\mathrm{diag}}$ and $\mathsf S_i\in V_{\mathrm{diag}}^{\perp}$, and for $i\neq j$ one has
\[
 \langle \mathsf D_i,\mathsf D_i\rangle=\langle \mathsf S_i,\mathsf S_i\rangle=2,\qquad
  \langle \mathsf D_i,\mathsf D_j\rangle=-1,\qquad
  \langle \mathsf S_i,\mathsf S_j\rangle=0 .
\]
Changing the signs of the coordinate axes leaves each
\(\mathsf D_i\) fixed and sends each \(\mathsf S_i\) to either \(\mathsf S_i\) or
\(-\mathsf S_i\).
Including both signs in a pair \(a \mathsf D_i\pm b \mathsf S_i\) therefore
makes the vertex set invariant under these sign changes.
The unit-norm condition and the required inner product
between vertices with different indices are
\[
 2(a^2+b^2)=1,\qquad -a^2=-\frac15.
\]
They give \(a^2=1/5\) and \(b^2=3/10\), and we put
\[
 p_i^{\pm}:=\frac{1}{\sqrt{10}}\bigl(\sqrt{2}\,\mathsf D_i\pm\sqrt{3}\,\mathsf S_i\bigr)
  \quad (i=1,2,3),\qquad
  P_V:=\{p_1^{+},p_1^{-},p_2^{+},p_2^{-},p_3^{+},p_3^{-}\}\subset V .
\]
The relations above give
\begin{gather*}
  \langle p_i^{\pm},p_i^{\pm}\rangle=\frac{4+6}{10}=1,\qquad
  \langle p_i^{+},p_i^{-}\rangle=\frac{4-6}{10}=-\frac15,\\
  \langle p_i^{\epsilon},p_j^{\delta}\rangle=\frac{-2}{10}=-\frac15
  \qquad (i\neq j,\ \epsilon,\delta\in\{+,-\}).
\end{gather*}
Hence $P_V$ consists
of six unit vectors with pairwise inner products $-\tfrac15$, the vertex
set of a regular $5$-simplex inscribed in $\Sph(V)$.

The simplex $P_0\subset \Sph(H)$ of \Cref{app:first-regular-simplex-plateau} also consists of six unit vectors with pairwise inner products $-\tfrac15$.
Write \(\mathbf{1}_5=(1,1,1,1,1)^{\mathsf T}\).
The \(5\times 5\) Gram matrix of any five vertices is
\(\tfrac65 I_5-\tfrac15 \mathbf{1}_5\mathbf{1}_5^{\mathsf T}\), which is positive definite, so any five form a basis. The sixth
vector is minus their sum, because the sum of all six has squared norm
$6-30\cdot\tfrac15=0$. Consequently every bijection $P_V\to P_0$ extends to
a linear isometry $V\to H$. We fix such an isometry and use it to identify
$(H,P_0)$ with $(V,P_V)$. Under this identification, $F_4$ is the space of the
simplices \(gP_V\) with \(g\in\SO(V)\), and its involution is
$P\mapsto -P$. The orbit map \(\SO(V)\to F_4\), \(g\mapsto gP_V\), is continuous.

Finally, put
\[
  b_1:=\tfrac{1}{\sqrt{2}}\,(E_{11}-E_{22}),\qquad
  b_2:=\tfrac{1}{\sqrt{6}}\,(E_{11}+E_{22}-2E_{33}).
\]
These two matrices form an orthonormal basis of $V_{\mathrm{diag}}$.

\paragraph{Step 2. Symmetries of $P_V$ up to sign.}
We obtain the maps \(\tilde f\) and \(\tilde g\) on the parameter space \(Y=\SO(3)\times\Sph^1\) (which then descend to \(f\) and \(g\) on \(X\)) by applying the same rotation in \(\SO(V)\) to \(P_V\) and to \(b_1\).
We therefore need symmetries that send both objects
to themselves with the same possible change of sign.

The matrix \(b_1\) has eigenvalues
\(1/\sqrt2,-1/\sqrt2,0\), with the three coordinate lines
as eigenspaces.
A rotation \(M\) carrying \(b_1\) to \(b_1\) or \(-b_1\) maps each
eigenspace of \(b_1\) onto the eigenspace for the same or the opposite
eigenvalue, so it must
preserve \(\mathbb Re_3\) and either preserve or interchange
\(\mathbb Re_1,\mathbb Re_2\).
These rotations form the group \(D_8\) of eight signed
permutation matrices of determinant one preserving
\(\mathbb Re_3\), isomorphic to the symmetry group of a
square.
Set \(\chi(M)=1\) when the first two coordinate lines are
preserved and \(\chi(M)=-1\) when they are interchanged.
Then \(\chi:D_8\to\{\pm1\}\) is the sign of this
permutation of two lines.

Rotations in the diagonal plane \(V_{\mathrm{diag}}\) parametrize its unit circle.
The half-turn negates every matrix in that plane.  For
$\theta\in\mathbb{R}$ let $r_\theta\in\SO(V)$ be the identity on
$V_{\mathrm{diag}}^{\perp}$ and the rotation by the angle $\theta$ on $V_{\mathrm{diag}}$ such that $r_\theta b_1=\cos\theta\,b_1+\sin\theta\,b_2$. We claim that
for all $M\in D_8$ and all $\theta\in\mathbb{R}$:
\begin{enumerate}
\item[\textup{(a)}] $\psi(M)P_V=\chi(M)P_V$ and $\psi(M)b_1=\chi(M)b_1$;
\item[\textup{(b)}] $r_\pi P_V=-P_V$ and $r_\pi b_1=-b_1$;
\item[\textup{(c)}] $\psi(M)\,r_\theta\,\psi(M)^{-1}=r_{\chi(M)\theta}$.
\end{enumerate}

For \textup{(a)}, note that $ME_{\mu\nu}M^{\mathsf T}=(Me_\mu)(Me_\nu)^{\mathsf T}$. If
$\chi(M)=1$, then $M$ is diagonal, so $\psi(M)$ fixes every matrix in $V_{\mathrm{diag}}$ and maps each $\mathsf S_i$ to $\pm \mathsf S_i$. Hence $\psi(M)p_i^{\pm}\in\{p_i^{+},p_i^{-}\}$
for every $i$. Since $\psi(M)$ is injective, this gives $\psi(M)P_V=P_V$;
moreover $\psi(M)b_1=b_1$. If $\chi(M)=-1$,
then $Me_1=\pm e_2$, $Me_2=\pm e_1$ and $Me_3=\pm e_3$. Thus conjugation by $M$ interchanges $E_{11}$ and $E_{22}$ and fixes $E_{33}$, which gives
\[
 \psi(M)\mathsf D_1=-\mathsf D_2,\qquad \psi(M)\mathsf D_2=-\mathsf D_1,\qquad \psi(M)\mathsf D_3=-\mathsf D_3,
\]
while $\psi(M)\mathsf S_1=\pm \mathsf S_2$, $\psi(M)\mathsf S_2=\pm \mathsf S_1$ and $\psi(M)\mathsf S_3=\pm \mathsf S_3$.
Therefore
\[
  \psi(M)p_1^{\pm}\in\{-p_2^{+},-p_2^{-}\},\qquad
  \psi(M)p_2^{\pm}\in\{-p_1^{+},-p_1^{-}\},\qquad
  \psi(M)p_3^{\pm}\in\{-p_3^{+},-p_3^{-}\}.
\]
As before, this gives $\psi(M)P_V=-P_V$; moreover $\psi(M)b_1=-b_1$.

For \textup{(b)}, the map $r_\pi$ is $-1$ on $V_{\mathrm{diag}}$ and $+1$ on
$V_{\mathrm{diag}}^{\perp}$, so $r_\pi p_i^{\pm}=-p_i^{\mp}$ and $r_\pi b_1=-b_1$.

For \textup{(c)}, the preceding computation shows that $\psi(M)$ preserves
$V_{\mathrm{diag}}$, and hence also $V_{\mathrm{diag}}^{\perp}$. On $V_{\mathrm{diag}}$ it is the identity if
$\chi(M)=1$, and it is the reflection $b_1\mapsto -b_1$, $b_2\mapsto b_2$ if
$\chi(M)=-1$. Conjugating the rotation of a Euclidean plane by the angle
$\theta$ with a reflection gives the rotation by the angle $-\theta$. Since
$r_\theta$ is the identity on $V_{\mathrm{diag}}^{\perp}$, this proves \textup{(c)}.

\paragraph{Step 3. A four-parameter family of simplices.}
The parameter space \(Y=\SO(3)\times\Sph^1\) for these diagonalizations
is a compact connected smooth \(4\)-manifold. Writing a point of its
circle factor as an angle \(\theta\in\mathbb R/2\pi\mathbb Z\), we define
\[
  \Lambda\colon Y\longrightarrow\SO(V),\qquad
  \Lambda(M,\theta):=\psi(M)\,r_\theta .
\]
The identifications of representatives described before Step~1 are
given by the following action of the group
$\Gamma:=D_8\times\mathbb{Z}/2$, of order $16$, on $Y$:
\[
 (U,j)\cdot(M,\theta):=\bigl(MU^{-1},\ \chi(U)\theta+j\pi\bigr).
\]
This is an action because $\chi$ is a homomorphism and
$-j\pi\equiv j\pi \pmod{2\pi}$. It is free: if $(U,j)$ fixes $(M,\theta)$,
then $MU^{-1}=M$ forces $U=I_3$, and then $\theta+j\pi\equiv\theta \pmod{2\pi}$ forces
$j=0$. Consider the homomorphism
\[
 \widehat\chi\colon\Gamma\longrightarrow\{\pm 1\},\qquad
  \widehat\chi(U,j):=(-1)^{j}\chi(U),
\]
and let $\Gamma_0:=\ker\widehat\chi$, a subgroup of index $2$. For
$\gamma=(U,j)\in\Gamma$ and $y=(M,\theta)\in Y$, property~\textup{(c)} gives
\[
 \Lambda(\gamma\cdot y)
  =\psi(M)\,\psi(U)^{-1}\,r_{\chi(U)\theta}\,r_\pi^{\,j}
  =\psi(M)\,r_\theta\,\psi(U)^{-1}\,r_\pi^{\,j}
  =\Lambda(y)\,\psi(U)^{-1}r_\pi^{\,j} .
\]
By \textup{(a)} and \textup{(b)}, the isometry $\psi(U)^{-1}r_\pi^{\,j}$ maps
$P_V$ to $\widehat\chi(\gamma)P_V$ and $b_1$ to $\widehat\chi(\gamma)b_1$.
Hence the continuous maps
\[
  \tilde f\colon Y\to F_4,\quad \tilde f(y):=\Lambda(y)P_V,
  \qquad\qquad
  \tilde g\colon Y\to \Sph(V),\quad \tilde g(y):=\Lambda(y)b_1,
\]
satisfy
\begin{equation}\label{eq:prop84-equivariance}
  \tilde f(\gamma\cdot y)=\widehat\chi(\gamma)\,\tilde f(y),\qquad
  \tilde g(\gamma\cdot y)=\widehat\chi(\gamma)\,\tilde g(y)
  \qquad(\gamma\in\Gamma,\ y\in Y).
\end{equation}

Equation~\eqref{eq:prop84-equivariance} shows that every
element of \(\Gamma_0\) fixes the values of both maps,
while every element of the other coset negates both
values.
Both maps therefore descend to the quotient
\[
 X:=Y/\Gamma_0.
\]
The residual group \(\Gamma/\Gamma_0\cong C_2\) acts
freely on \(X\): if an element outside \(\Gamma_0\)
carried a point of \(Y\) into its \(\Gamma_0\)-orbit,
some nonidentity element of \(\Gamma\) would fix that
point, contradicting freeness of the action on \(Y\).
Its orbit space is
\[
 X/C_2\cong Y/\Gamma.
\]
Both quotients are closed connected smooth
\(4\)-manifolds, because the corresponding finite groups
act freely and smoothly on \(Y\).
The projection \(Y\to X/C_2\) is a covering map.
The descended maps are
\[
 f:X\longrightarrow F_4,\qquad
 g:X\longrightarrow\Sph(V)\cong\Sph^4,
\]
and they are odd, because the other coset negates both values.

The odd map $g$ induces $\bar g:X/C_2\longrightarrow\mathbb{P}(V)\cong\mathbb{RP}^4$, where $\mathbb P(V)=\Sph(V)/\{\pm1\}$ is the space of lines in $V$. It remains to prove that $\bar{g}_*[X/C_2]=[\mathbb{RP}^4]$, that is, that $\bar g$ has mod-two degree one.

\paragraph{Step 4. $\bar g_{*}[X/C_2]=[\mathbb{P}(V)]$.}
Explicitly,
\[
  \tilde g(M,\theta)=\Lambda(M,\theta)b_1=M\,\beta(\theta)\,M^{\mathsf T},\qquad\text{where }
  \beta(\theta):=r_\theta b_1=\cos\theta\,b_1+\sin\theta\,b_2 ,
\]
and $\theta\mapsto\beta(\theta)$ is a bijection from
$\Sph^1$ onto the unit circle of $V_{\mathrm{diag}}$. Let
$y_0:=[b_1]\in\mathbb{P}(V)$. A point $(M,\theta)\in Y$ lies in
$\tilde g^{-1}(\{b_1,-b_1\})$ if and only if
$\beta(\theta)=\pm M^{\mathsf T}b_1M$. Since $\beta(\theta)$ is diagonal,
this requires $M^{\mathsf T}b_1M$ to be diagonal. The symmetric matrix
$M^{\mathsf T}b_1M$ has
the three distinct eigenvalues $\tfrac{1}{\sqrt2}$, $-\tfrac{1}{\sqrt2}$,
$0$, with eigenvectors the columns of $M^{\mathsf T}$.  It is diagonal precisely
when these eigenvectors are, up to sign, standard basis vectors, that is, when $M$ is a signed permutation matrix. There are $24$ such matrices in
$\SO(3)$, and for each of them exactly two values of $\theta$,
differing by $\pi$, satisfy $\beta(\theta)=\pm M^{\mathsf T}b_1M$. Thus
$\tilde g^{-1}(\{b_1,-b_1\})$ has $48$ elements. By
\eqref{eq:prop84-equivariance}, this set is a union of free $\Gamma$-orbits.
Since $X/C_2\cong Y/\Gamma$,
\[
  (\bar g)^{-1}(y_0)=\{x_1,x_2,x_3\}
\]
consists of exactly $48/16=3$ points.

We next check that \(y_0\) is a regular value of \(\bar g\), so
that these three points determine the mod-two degree.
Let \((M,\theta)\in\tilde g^{-1}(\{b_1,-b_1\})\), and
write \(\beta(\theta)=\operatorname{diag}(c_1,c_2,c_3)\).
The three numbers \(c_i\) are distinct, because
\(\beta(\theta)=\pm M^{\mathsf T}b_1M\) has the eigenvalues of
\(\pm b_1\).
Varying \(M\) changes the eigenvectors, while varying
\(\theta\) changes the eigenvalues along the unit circle
in \(V_{\mathrm{diag}}\).

For a skew-symmetric matrix \(Z\in\mathfrak{so}(3)\) and \(t\in\mathbb R\),
differentiate along \((Me^{sZ},\theta+st)\).  This gives
\[
 d\tilde g_{(M,\theta)}(MZ,t)
 =M\bigl(Z\beta(\theta)-\beta(\theta)Z
                  +t\beta'(\theta)\bigr)M^{\mathsf T}.
\]
The commutator has zero diagonal, and its off-diagonal
entries are
\[
 \bigl(Z\beta(\theta)-\beta(\theta)Z\bigr)_{\mu\nu}
   =Z_{\mu\nu}(c_\nu-c_\mu).
\]
Since the eigenvalues are distinct,
\(Z\mapsto Z\beta(\theta)-\beta(\theta)Z\) is an
isomorphism from \(\mathfrak{so}(3)\) onto
\(V_{\mathrm{diag}}^\perp\).
Meanwhile, \(\beta'(\theta)\) spans
\(V_{\mathrm{diag}}\cap\beta(\theta)^\perp\).
These are complementary subspaces of the tangent space:
\[
 T_{\beta(\theta)}\Sph(V)
 =V_{\mathrm{diag}}^\perp\oplus
   \bigl(V_{\mathrm{diag}}\cap\beta(\theta)^\perp\bigr).
\]
Thus \(d\tilde g_{(M,\theta)}\) is an isomorphism.
The projections \(Y\to X/C_2\) and \(\Sph(V)\to\mathbb P(V)\)
are local diffeomorphisms, since they are quotients by free smooth
actions of finite groups. It follows that
\(\bar g\) is a local diffeomorphism at each of the
three points over \(y_0\).

By excision, the fundamental class of \(X/C_2\) restricts
to \((1,1,1)\) in the local homology at the three preimages of
\(y_0\); see \cite[Theorem~3.26]{hatcher2002algebraic}.
Each local diffeomorphism sends its local generator to the generator
at \(y_0\).  Their contributions sum to \(1+1+1=1\) in
\(\mathbb F_2\), so \(\deg_2(\bar g)=1\), as required.
\end{proof}

\section{\texorpdfstring{Finite Vietoris--Rips complexes, suspensions, and box complexes}{Finite Vietoris-Rips complexes, suspensions, and box complexes}}
\label{app:further-applications}

In this appendix we explain how to check the hypotheses of
\Cref{cor:c-certificates}. We then apply \Cref{thm:homological-coindex}
to suspensions and use the equivariant homotopy equivalence
\(B_0(G)\simeq_{C_2}\Sigma B(G)\) for graphs with an edge to prove
\Cref{cor:suspensions-box}.

\subsection{Checking simple connectivity and mod-two homology}
\label{app:finite-certificates}

Let \(L\) be the abstract Vietoris--Rips complex on \(A\) at scale \(r\).
Its geometric realization \(|L|\) is homeomorphic to the metric thickening
\(K=\VRm(A;r)\). We use this triangulation of \(K\) to check the two
hypotheses of \Cref{cor:c-certificates}.
To verify simple connectivity, one checks that the one-skeleton of \(L\) is connected, fixes a base vertex and a spanning tree, and chooses an orientation for each edge outside the tree.  Each such oriented edge defines a based loop by following the unique path in the tree from the base vertex to the initial vertex of the edge, traversing the edge, and returning along the tree; these loops generate \(\pi_1(K)\).  Providing, for each generating loop, a simplicial map from a triangulated \(2\)-disk into \(L\) whose boundary (with subdivisions if needed) traces out that loop proves that every generator is trivial in \(\pi_1(K)\).

The homology conditions reduce to the ranks of the simplicial boundary
maps \(\partial_i:C_i(L;\mathbb F_2)\to C_{i-1}(L;\mathbb F_2)\).
For \(1\le i<n\),
\[
 H_i(K;\mathbb F_2)=0
 \quad\Longleftrightarrow\quad
 \operatorname{rank}\partial_i+
 \operatorname{rank}\partial_{i+1}
 =\dim C_i(L;\mathbb F_2).
\]

\subsection{Suspensions and box complexes}
\label{app:suspensions-box}

In this subsection we do not distinguish a finite simplicial complex from its
geometric realization.

With the suspension and box-complex conventions of
\Cref{sec:further-applications}, there is an odd homeomorphism
\(\Sigma\Sph^n\cong\Sph^{n+1}\).
For a finite graph \(G\) with an edge, the subcomplex
\(B(G)\subseteq B_0(G)\) consists of the simplices \(U^+\sqcup W^-\)
for which the vertices of \(U\) have a
common neighbor and the vertices of \(W\) have a common neighbor.
These two neighbors may differ.

\begin{proof}[Proof of \Cref{cor:suspensions-box}]
First suppose that \(K\) is nonempty and connected.  Then \(\Sigma K\) is
simply connected and has finite CW type, so the inequality is the
last assertion of \Cref{thm:homological-coindex}.

If \(K\) is nonempty and disconnected, suspension shifts reduced homology:
\[
 \widetilde H_1(\Sigma K;\mathbb F_2)
 \cong \widetilde H_0(K;\mathbb F_2)\ne0.
\]
Since \(\Sigma K\) is connected, this gives
\(\conn_{\mathbb F_2}(\Sigma K)=0\).  The inequality therefore asks for
\(\coind(\Sigma K)\ge1\).  A point of \(K\) and its image under
\(\tau\) give an odd map \(\Sph^0\to K\); suspending it gives an odd map
\(\Sph^1\to\Sigma K\).  Hence \(\coind(\Sigma K)\ge1\), as required.  The
empty case follows from the conventions
\(\conn_{\mathbb F_2}(\varnothing)=-2\) and \(\coind(\varnothing)=-1\).

Now let \(G\) be a finite loopless graph with at least one edge.  The
subcomplex \(B(G)\) is a nonempty finite free \(C_2\)-complex.
By \cite[Theorem~3.1]{daneshpajouh2025box}, there is an equivariant
homotopy equivalence
\[
 B_0(G)\simeq_{C_2}\Sigma B(G).
\]
Both \(\coind\) and
\(\conn_{\mathbb F_2}\) are invariant under \(C_2\)-equivariant homotopy
equivalence, so the graph inequality follows from the first part.
If \(G\) has vertices but no edges, \(B_0(G)\) is the disjoint union of two
simplices exchanged by \(C_2\).  Here \(\conn_{\mathbb F_2}(B_0(G))=-1\),
so the inequality asks for an odd map from \(\Sph^0\); an orbit gives
such a map, so \(\coind(B_0(G))\ge0\).  If \(G\)
has no vertices, \(B_0(G)\) is empty, and the inequality follows from
the conventions for the empty set.
\end{proof}

\bibliographystyle{alpha}
\bibliography{paper_A_geo_integrated}

\end{document}